\documentclass{amsart}

\usepackage{amssymb,amsthm}
\usepackage{url} 
\newtheorem{theorem}{Theorem}[section]
\newtheorem{proposition}[theorem]{Proposition}
\newtheorem{lemma}[theorem]{Lemma}
\theoremstyle{definition}
\newtheorem{remark}[theorem]{Remark}

\numberwithin{equation}{section}

\newcommand{\R}{\mathbf R}
\newcommand{\eps}{\varepsilon}
\newcommand{\cD}{\mathcal D}
\newcommand{\cF}{\mathcal F}
\newcommand{\cK}{\mathcal K}
\newcommand{\cM}{\mathcal M}
\newcommand{\cL}{\mathcal{L}}
\newcommand{\cR}{\mathcal{R}}
\newcommand{\tref}{t_{\rm ref}}
\newcommand{\tauref}{\tau_{\rm ref}}
\newcommand{\uODE}{u_{\rm ODE}}
\newcommand{\loc}{{\rm loc}}
\DeclareMathOperator{\supp}{\operatorname{supp}}

\begin{document}

\title[Type I blow-up and energy collapsing]{Type I blow-up and energy collapsing  
for the energy-critical nonlinear heat equation\\
in higher dimensions}

\author[H. Miura]{Hideyuki Miura}
\address{Department of Mathematics, 
Institute of Science Tokyo, 
2-12-1 Ookayama, Meguro-ku, Japan}
\email{miura.h.3f2c@m.isct.ac.jp}

\author[J. Takahashi]{Jin Takahashi}
\address{Department of Mathematical and Computing Science, 
Institute of Science Tokyo, 
2-12-1 Ookayama, Meguro-ku, Japan}
\email{takahashi.j.cf61@m.isct.ac.jp}

\author[Y. Zhou]{Yifu Zhou}
\address{School of Mathematics and Statistics, Wuhan University, Wuhan 430072, China}
\email{yifuzhou@whu.edu.cn}


\begin{abstract}
We study finite-time blow-up for the energy-critical nonlinear
heat equation $u_t-\Delta u=|u|^{4/(n-2)}u$ in the whole space $\R^n$. 
For $n\geq7$, the first result shows that all finite-time blow-ups are of type I
with no assumption on the sign, symmetry or energy of solutions.
For $n\geq6$ and initial data in the energy class $\dot H^1(\R^n)$, 
the second result shows that the energy of blow-up solutions 
always tends to $-\infty$ 
at the blow-up time. 
Both dimension thresholds are optimal 
due to earlier constructions of type II blow-up solutions. 
\end{abstract}

\maketitle

\tableofcontents

\section{Introduction}
We study blow-up solutions of the 
energy-critical nonlinear heat equation
\begin{equation}\label{eq:fujita}
	u_t -\Delta u =|u|^{p-1}u
	\quad \mbox{ in }\R^n\times (0,T), 
\end{equation}
where $n\geq3$, $p=p_S:=(n+2)/(n-2)$ and $T>0$. 
By a solution of \eqref{eq:fujita}, we mean a classical solution
$u\in C^{2,1}(\R^n\times(0,T))$ satisfying
$\sup_{t\in I}\|u(\cdot,t)\|_{L^\infty(\R^n)}<\infty$
for every compact interval $I\subset(0,T)$. 
Finite-time blow-up at $t=T<\infty$ refers to  
$\limsup_{t\to T} \| u(\cdot,t)\|_{L^\infty(\R^n)} = \infty$.

The nonlinear heat equation is one of the simplest models 
for studying singularity formation in scaling invariant nonlinear PDEs. 
If the blow-up rate is consistent with the natural scaling 
$u_\lambda(x,t):=\lambda^{2/(p-1)} u(\lambda x, \lambda^2 t)$ 
of \eqref{eq:fujita}, that is, if 
\[
	\limsup_{t\to T} (T-t)^\frac{1}{p-1} \|u(\cdot,t)\|_{L^\infty(\R^n)}
	< \infty, 
\]
then the blow-up is said to be of type I. 
Otherwise, it is said to be of type II. 
The classification of blow-up into type I and type II is a fundamental issue in the study of singularity formation. 
It has been extensively studied for geometric flows \cite{Ha95,AV97,RS13,DPW20}
as well as the Navier--Stokes equations \cite{CSTY08,CSTY09,KNSS09,AB19}, 
 dispersive equations \cite{KM06,MRR15,Sc26} and 
hyperbolic equations \cite{KST09,HR12,DKM13}.

For the nonlinear heat equation \eqref{eq:fujita}, 
Giga--Kohn \cite{GK87} proved 
that all nonnegative blow-up solutions are of type I 
in the subcritical range $p<p_S$. 
Giga--Matsui--Sasayama \cite{GMS04} 
removed the nonnegativity assumption. 
Type II blow-up solutions were first constructed by 
Herrero--Vel\'azquez \cite{HV94,HV94pre} 
for $p>p_{JL}$, where $p_{JL}$ 
is an exponent larger than $p_S$.  For further results on type II blow-up 
in the supercritical range $p>p_S$,
see \cite{MM04,Mi04,Co17,Se18,DPMW21,CMR20} and the references therein.
Recently, Quittner--Souplet \cite{QS26} constructed  solutions that exhibit type II blow-up at spatial infinity for all $p>p_S$.

In the energy-critical case $p=p_S$, 
Filippas--Herrero--Vel\'azquez \cite{FHV00} 
predicted the occurrence of type II blow-up 
for sign-changing radial solutions in $3\leq n\leq6$ 
and formally derived possible blow-up rates. 
The first rigorous construction was given by Schweyer \cite{Sc12} for $n=4$. 
Subsequently, type II blow-ups were constructed 
in \cite{DPMWZZ20} for $n=3$, 
in \cite{DPMW19} for $n=5$ 
and in \cite{Ha20b} for $n=6$.
As for results excluding type II blow-up,  
Matano--Merle \cite{MM04} proved that 
all nonnegative radial blow-up solutions are of type I for $n\geq3$. 
For $n\geq7$, 
Collot--Merle--Rapha\"el \cite{CMR17b} 
classified the dynamics near the ground state in $\dot H^1(\R^n)$, 
thereby excluding type II blow-up. 
When $n=6$, Harada \cite{Ha26} obtained an analogous classification 
for $H^1(\R^n)$ initial data, 
which fails for $\dot{H}^1(\R^n)$ initial data as shown in \cite{Ha26b}. 
By a striking result of Wang--Wei \cite{WW21}, 
all nonnegative blow-up solutions are of type I 
for $n\geq7$. 

Our first result shows that for $n\geq7$, 
all blow-ups are of type I 
with no assumption on the sign, symmetry 
or class of initial data.

\begin{theorem}\label{th:typeI}
For $n\geq7$ and $p=p_S$, 
all blow-up solutions $u$ of \eqref{eq:fujita} satisfy 
\begin{equation}\label{eq:typeI}
	\sup_{\tref \leq t <T} (T-t)^\frac{1}{p-1} 
	\| u(\cdot,t)\|_{L^\infty(\R^n)} < \infty 
	\quad \mbox{ for any }0<\tref<T. 
\end{equation}
\end{theorem}

The aforementioned constructions of type II blow-ups for $3\leq n\leq 6$ 
show that the dimension threshold in Theorem \ref{th:typeI} is optimal. 
Moreover, Theorem \ref{th:typeI} resolves a question recorded 
by Wei, Zhang and the third author \cite[p.~3, Conjecture 2]{WZZ23}
and addresses a related question raised 
by Ishiwata \cite[Open problem 5.7]{Is18}.

Let us next consider the initial value problem 
\begin{equation}\label{eq:ivp}
	\left\{ 
	\begin{aligned}
	&u_t -\Delta u =|u|^{p-1}u
	&&\mbox{ in }\R^n\times (0,T), \\
	&u(\cdot,0)=u_0
	&&\mbox{ in }\R^n, 
	\end{aligned}
	\right.
\end{equation}
where $p=p_S$ and $u_0\in \dot{H}^1(\R^n)$. 
By standard well-posedness theory, 
there exists a unique mild solution 
$u\in C([0,T_*); \dot{H}^1(\R^n))$ 
with maximal existence time $0<T_*\leq \infty$. 
The solution $u$ belongs to 
$C^{2,1}(\R^n\times(0,T_*)) 
\cap L^\infty_\loc( (0,T_*); L^\infty(\R^n))$, 
and if $T_*<\infty$, then 
$\limsup_{t\to T_*} \| u(\cdot,t)\|_{L^\infty(\R^n)} = \infty$. 
For references, see Lemma \ref{lem:wellposed} below. 
Define the energy of $u$ by 
\begin{equation}\label{eq:energy}
	E(t)=E[u](t):= \int_{\R^n} \left( 
	\frac{|\nabla u(x,t)|^2}{2} 
	- \frac{|u(x,t)|^{p+1}}{p+1} \right) dx. 
\end{equation}
We say that the energy collapses if $E(t)\to-\infty$ as $t\to T_*$.

Type I blow-up implies energy collapsing 
for the homogeneous Dirichlet problem in a bounded convex domain
as proved by Du \cite{Du19,Du19e}. 
For $n\geq7$, 
the argument of Wang--Wei \cite[Corollary 1.3]{WW21} 
also yields energy collapsing for nonnegative blow-up solutions 
in $\R^n$. 
Combining the type I estimate \eqref{eq:typeI}
with an adaptation of Du's argument to the whole space, 
we obtain energy collapsing for $n\geq7$ without 
any sign assumption. 
When $n=6$, Harada's radial sign-changing solution \cite{Ha20b} 
develops a bubble on a scale much smaller than 
the self-similar scale $\sqrt{T-t}$, 
while a type I profile is present at the scale $\sqrt{T-t}$. 
Therefore, its blow-up is of type II 
yet its localized energy tends to $-\infty$. 
On the other hand, 
type II blow-up solutions with bounded energy have been constructed 
in \cite{DPMWZZ20,Sc12,DPMW19} for $n=3,4,5$.  
These examples suggest that, instead of the type I threshold $n=7$, 
the threshold dimension for energy collapsing is $n=6$.

Our next theorem shows that in the optimal range of dimensions $n\geq6$, 
energy collapsing always occurs 
without any assumption on the blow-up rate.

\begin{theorem}\label{th:energy6}
Let $n\geq 6$, $p=p_S$, $u_0\in\dot{H}^1(\R^n)$ and 
$u$ be a solution of \eqref{eq:ivp}. 
If its maximal existence time $T_*$ is finite, then
\[
	\lim_{t\to T_*} E(t)=-\infty,
	\quad
	\lim_{t\to T_*}\int_{\R^n}|u|^{p+1} dx=\infty,
	\quad
	\lim_{t\to T_*}\int_{\R^n}|\nabla u|^2 dx=\infty.
\]
Moreover, 
$\lim_{t\to T_*}\int_{\R^n}|u|^{p+1} dx=\infty$ is still valid 
under $u_0\in L^{p+1}(\R^n)$.
\end{theorem}

The $L^{p+1}(\R^n)$ norm coincides with the scaling invariant 
$L^{n(p-1)/2}(\R^n)$ norm when $p=p_S$. 
Blow-up of the scaling invariant norm is called 
critical norm blow-up. 
Mizoguchi--Souplet \cite{MS19} proved that 
type I blow-up implies critical norm blow-up. 
Since all blow-ups are of type I for $p<p_S$ 
by Giga--Matsui--Sasayama \cite{GMS04}, 
critical norm blow-up occurs in the subcritical range. 
Although type II blow-ups exist for $p>p_S$ 
by Quittner--Souplet \cite{QS26}, 
the first and second authors \cite{MT26ap} proved that 
critical norm blow-up always occurs in the supercritical range. 
See also \cite{MT26,BMT26}. 
In the energy-critical case $p=p_S$, 
the type II blow-ups constructed 
in \cite{DPMWZZ20,Sc12,DPMW19} for $n=3,4,5$ 
have bounded critical norm. 
Therefore, Theorem \ref{th:energy6} completes the picture 
of critical norm blow-up in the whole space. 
Moreover, for $n\geq6$, it answers questions raised by 
Ishiwata \cite[Open problems 5.5, 5.6]{Is18}.

Theorem \ref{th:energy6} also yields 
the following global-in-time existence criterion 
for $u_0\in \dot{H}^1(\R^n)$ with $n\geq6$: 
\[
	\mbox{ If $\displaystyle \inf_{0<t<T_*}E(t)>-\infty$, then $T_*=\infty$}.
\]
For solutions uniformly bounded in $\dot H^1(\R^n)$ 
without assuming symmetry, 
Aryan \cite{Ar26a} established continuous-in-time bubbling. 
The above criterion rules out the finite-time case of this result 
for $n\geq6$. 
In particular, finite-time $W$-bubbling in the sense of 
Kim--Merle \cite[Remark 1.2]{KM26} is excluded. 
Indeed, the $\dot{H}^1$ norm of a finite sum of bubbles remains 
bounded even when their centers collide. 
See also \cite[Remark 1.15]{KM26} in the non-colliding case for $n\geq7$. 
For related results on the dynamics of radial solutions 
with uniformly bounded $\dot{H}^1$ norm, 
see \cite{KM25,JK26,TK26,Ar26b}.

In the rest of this section, we outline the proofs of 
Theorems \ref{th:typeI} and \ref{th:energy6}. 
For $p=p_S$, Caffarelli--Gidas--Spruck \cite{CGS89} classified the
positive solutions of 
\begin{equation}\label{eq:Yamabe}
	-\Delta U=|U|^{p-1}U \quad \mbox{ in } \R^n.
\end{equation}
They are all translations and rescalings of 
the Aubin--Talenti function $U_0(x):=(1+|x|^2/(n(n-2)))^{-2/(p-1)}$. 
This classification was employed 
in the bubbling analysis of Wang--Wei \cite{WW21}. 
In the sign-changing case, 
the family of solutions of \eqref{eq:Yamabe} is much richer 
and a complete classification is far from being achieved.  
For instance, Ding \cite{Di86} constructed 
infinitely many distinct sign-changing solutions with finite energy, 
see also del Pino--Musso--Pacard--Pistoia \cite{DPMPP11} 
and the references therein. 
The wide range of possible bubble profiles 
makes the bubbling analysis of the time-dependent 
problem \eqref{eq:fujita} very challenging.

Instead of the bubbling analysis, 
we use a localized second moment to rule out type II concentration 
without classifying the individual bubbles 
or estimating their interactions. 
The use of the second moment of the energy density is inspired 
by Waldron \cite[(2.12), Subsection 2.1]{Wa19} 
for the Yang--Mills heat flow. 
A difficulty in adapting this approach to 
the nonlinear heat equation is that 
the energy density $|\nabla u|^2/2-|u|^{p+1}/(p+1)$ 
is not necessarily nonnegative. 
A key ingredient of our argument is the introduction of 
the correction term $-|u(x,t)|^2/(p-1)$
in the definition of the localized moment 
\[
	\cM_\phi(t):= 
	\int_{\R^n} \left( \frac{|x|^2}{4} |\nabla u(x,t)|^2 
	- \frac{|x|^2 |u(x,t)|^{p+1}}{2(p+1)} 
	-\frac{|u(x,t)|^2}{p-1} \right) \phi(x,t) dx, 
\]
where $\phi$ is a cut-off function, 
see \eqref{eq:defMphi} below. 
This allows us to prove the quasi-monotonicity of the moment 
and to estimate the concentration of $|\nabla u|^2+|u|^{p+1}$. 
For a related Pohozaev identity, 
see Giga--Kohn \cite[Proposition~2]{GK85}. 

We begin with Theorem \ref{th:typeI}. 
In Section \ref{sec:pre}, 
we derive uniform bounds by using 
the Giga--Kohn energy \cite{GK87} 
\[
	\cF_{(\tilde x,\tilde t)}(\tau)
	:= \int_{\R^n} \left( \frac{|\nabla u(x,t)|^2}{2} 
	-\frac{|u(x,t)|^{p+1}}{p+1} 
	+ \frac{|u(x,t)|^2}{2(p-1)(\tilde t-t)} \right) 
	e^{-\frac{|x-\tilde x|^2}{4(\tilde t-t)}} dx
\]
centered at $(\tilde x, \tilde t)$, 
where $\tau=-\log(\tilde t-t)$ is the backward similarity time variable. 
Then, we perform the tangent flow analysis 
based on Wang--Wei \cite{WW21}. 
For fixed $\tilde x\in \R^n$, we consider the rescalings 
$u_\ell(y,s):= \ell^{2/(p-1)} u(\tilde x+\ell y, T+\ell^2 s)$ for $\ell>0$. 
Proposition \ref{pro:tflow} shows that 
along a subsequence as $\ell\to 0$, 
\[
\begin{aligned}
	&|\nabla u_\ell|^2 dyds \to \Lambda\delta_0\otimes ds 
	\quad \mbox{ weakly in the sense of measures on } 
	\R^n\times(-\infty,0)
\end{aligned}
\]
for some $\Lambda\geq0$.  
The same atomic defect occurs in the limit of $|u_\ell|^{p+1} dyds$.
Moreover, the terminal Giga--Kohn energy is given by 
\[
	\lim_{\tau\to \infty}\cF_{(\tilde x,T)}(\tau)
	=\cF[\kappa] +\frac{\Lambda}{n}, \quad 
	\cF[\kappa]:= \int_{\R^n} \left( 
	\frac{|\kappa|^2}{2(p-1)} -\frac{|\kappa|^{p+1}}{p+1} 
	 \right) e^{-\frac{|\eta|^2}{4}}  d\eta, 
\]
where $\tau=-\log(T-t)$, 
$\kappa\in\{0,\pm\kappa_*\}$ and $\kappa_*:= (p-1)^{-1/(p-1)}$. 
Our main objective is to exclude atomic defects, that is, 
to prove that $\Lambda=0$.

Let $n\geq7$ and translate $(\tilde x,T)$ to $(0,0)$. 
In Section \ref{sec:scale}, for suitably chosen $\eps,\omega>0$, 
we define the concentration scale $\lambda(t)$ by 
\[
	\lambda(t) :=
	\sup ( \{ 
	r>0; \; 
	\mbox{$r\leq \omega\sqrt{-s}$ and $P(r,s)\geq\eps$ 
	hold for some $s\in [t,0)$}
	\} \cup \{0\} ),
\]
where $P(r,t)$ is the scaling invariant space-time integral 
over $A_r\times (t-r^2,t)$ given in \eqref{eq:Pdef} 
with $A_r:= \{ x\in \R^n; r/2 \leq |x| \leq r\}$. 
By definition, $\lambda(t)$ is nonincreasing in $t$ 
and $P(r,s)<\eps$ whenever $t\leq s<0$ and $\lambda(t)<r\leq \omega\sqrt{-s}$. 
The definition of $\lambda(t)$ is inspired by 
the curvature scale in 
Waldron \cite[Definition 6.1]{Wa19} for the Yang--Mills heat flow. 
A difficulty in our setting is the lack of a uniform a priori 
bound on the spatial integral of $|\nabla u|^2 + |u|^{p+1}$, 
and so we use a space-time integral to detect concentration. 
Moreover, to control the contribution 
from possible nontrivial ODE profiles, 
we restrict our attention to $r\leq \omega\sqrt{-s}$. 
If $\Lambda>0$, then we can show that 
$\lambda(t)>0$ and $\lambda(t)=o(\sqrt{-t})$ as $t\uparrow0$. 
These imply that the concentration scales decrease slowly. 
More precisely, we can find times $t_{g,k}<t_{0,k}<t_{e,k}$ 
tending to zero and radii $r_{0,k}\downarrow 0$ 
such that, with $\lambda_k:= \lambda(t_{g,k})$, 
\[
	\frac{\lambda_k}{2}<r_{0,k}\leq\lambda_k,
	\quad
	P(r_{0,k},t_{0,k})\geq\eps,
	\quad
	\frac{t_{0,k}-t_{g,k}}{\lambda_k^2}\to\infty.
\]
At the later time $t_{e,k}$, the localized second moment of
$|\nabla u|^2$ is $o(\lambda_k^2)$ as $k\to\infty$, 
see Proposition~\ref{pro:slowdecscale} for details.

In Section \ref{sec:mom}, we exclude atomic defects 
by means of the localized moment $\cM_\phi$. 
Here, $\phi$ cuts off the integral at a time-dependent radius in the
neck between the concentration scale and the parabolic scale. 
By Lemma \ref{lem:lowercM}, the bound $P(r_{0,k},t_{0,k})\geq\eps$
yields a lower bound on the time average of $\cM_\phi$ over
$[t_{0,k}-r_{0,k}^2,t_{0,k}]$. 
To obtain an upper bound, 
we integrate the evolution identity for $\cM_\phi$ 
in Lemma \ref{lem:quasimono} 
backwards from $t_{e,k}$. 
The main difficulty is to estimate 
the time integral of the weighted dissipation $\int_{\R^n} |x|^2|u_t|^2\phi dx$.
Inside the ball $B_{2K\lambda_k}(0)$, 
we use the vanishing of the local dissipation in \eqref{eq:locdisvanish} 
for fixed large $K$. 
In the neck, we test the equation for $u_t$ by $|x|^4u_t\psi$, 
where $\psi$ is a moving cut-off function. 
Then we apply the weighted Hardy inequality 
with the optimal constant 
to derive the desired upper bound. 
Combining the upper and lower bounds on the moment, we obtain 
\[
	\eps\leq\limsup_{k\to\infty}P(r_{0,k},t_{0,k})\leq C K^{2-2\alpha}, 
\]
where $2<\alpha<(n-2)/2$ is the decay exponent in the neck estimate 
of Lemma \ref{lem:decayneck} 
and $C>0$ is independent of $K$. 
Letting $K\to\infty$ gives a contradiction, and thus $\Lambda=0$. 
Here, $n\geq7$ plays two essential roles. 
First, it allows us to choose $\alpha$ in the above range, which 
provides sufficient decay in the neck 
to control the errors arising from the moving cutoff. 
Second, it enables us to 
absorb the potential term in the weighted estimate for $u_t$, 
since the coefficient $(n+2)(n-6)/4$ 
coming from the weighted Hardy inequality is positive. 
See also Remark \ref{rem:a2}. 

In Section \ref{sec:global-typeI},
we complete the proof of Theorem \ref{th:typeI}.
Following Wang--Wei \cite[(29.1), Section 32.1]{WW21},
we use the energy gap between the Aubin--Talenti bubble
and the ODE profile to deduce the type I estimate
from the tangent flow analysis.
Suppose, for contradiction, that there exists
a type II blow-up solution $u$. 
Two successive rescalings yield a solution 
$U\in\dot H^1(\R^n)$ of \eqref{eq:Yamabe} 
satisfying $U(0)\neq0$. 
By using the optimal constant in the Sobolev inequality \cite{Ta76} 
and computing $E[U_0]$ and $\cF[\kappa_*]$ directly, 
we observe that 
\[
	E[U]\geq E[U_0] = \frac{(\pi n(n-2))^\frac{n}{2} \Gamma(n/2)}{n\Gamma(n)}
	> \frac{(\pi (n-2))^\frac{n}{2}}{n} 
	=\cF[\kappa_*], 
\]
where $\Gamma$ is the gamma function. 
We scale back to the original variables 
and obtain a limit $v$ of spatial translates of $u$. 
By monotonicity, the terminal Giga--Kohn energy 
of $v$ at $(0,T)$ is strictly larger than $\cF[\kappa_*]$. 
Combining this with the exclusion of atomic defects, 
we obtain 
\[
	\cF[\kappa_*]<\lim_{\tau\to\infty}\cF_{(0,T)}[v](\tau)= 
	\cF[\kappa] + \frac{\Lambda}{n} = \cF[\kappa] \leq \cF[\kappa_*], 
\]
a contradiction. Hence all blow-ups are of type I for $n\geq7$.

In Section \ref{sec:energy-collapsing}, 
we prove Theorem \ref{th:energy6}. 
Since the case $n\geq7$ follows from 
an adaptation of Du's argument \cite{Du19,Du19e}, 
the result of Mizoguchi--Souplet \cite{MS19} 
and the type I estimate in Theorem \ref{th:typeI}, 
we focus on $n=6$. 
To obtain a contradiction, suppose that 
the energy is bounded from below. 
Then, the energy identity yields the finiteness of the dissipation
\[
	\int_{\tref}^{T_*} \int_{\R^n} |u_t|^2 dxdt <\infty. 
\]
This immediately excludes nontrivial ODE profiles 
in Proposition \ref{pro:tflow}, and thus $\kappa=0$. 
Our main objective is still to exclude atomic defects, 
that is, to prove $\Lambda=0$. 
In adapting the arguments of Sections \ref{sec:scale} and \ref{sec:mom} 
to $n=6$, 
we face difficulties at the two points where 
$n\geq7$ played an essential role.

First, we can no longer choose $2<\alpha<(n-2)/2$. 
To overcome this difficulty, 
we derive refined pointwise estimates in Lemma \ref{lem:anncompare6}, 
which is a $6$-dimensional counterpart of Lemma \ref{lem:decayneck}. 
While we use $|x|^{-((n-2)/2)\pm \alpha}$ for comparison when $n\geq7$, 
we use the Aubin--Talenti function at two different scales when $n=6$. 
Moreover, for fixed large $K>0$, we choose $t_{0,k}$ 
to be the last time at which $\lambda(t)\geq K^{-k}$. 
Then the finiteness of the dissipation guarantees that 
along a suitable subsequence, 
\[
	\int_{t_{0,k}}^{t_{0,k+1}} \int_{\R^n} |u_t|^2 dx dt 
	= o(k^{-1}) \quad \mbox{ as }k\to\infty. 
\]
These estimates enable us to control the localization errors. 
Second, the coefficient $(n+2)(n-6)/4$ coming  
from the weighted Hardy inequality vanishes when $n=6$. 
We overcome this difficulty 
by introducing a logarithmic correction 
to the moving cut-off function $\psi$ 
used in the weighted estimate for $u_t$. 
The correction involves $\log(1/|y|)$, 
where $y$ is the rescaled spatial variable. 
The identity $|y|^4 \Delta (\log(1/|y|))=-(n-2)|y|^2$ 
allows us to recover the weight $|y|^2$ 
needed to control the weighted dissipation. 
For fixed $K$, the resulting logarithmic loss of $O(k)$ 
is offset by the $o(k^{-1})$ bound on the dissipation. 
With these modifications, 
we obtain incompatible upper and lower bounds 
on the localized moment
and conclude that $\Lambda=0$.

Applying the conclusion $\kappa=\Lambda=0$ 
to a limit of spatial translates of $u$, 
we obtain a contradiction 
to the positive lower bound guaranteed by 
the contrapositive of 
the one-scale $\eps$-regularity estimate in Proposition \ref{pro:back6}. 
This proves energy collapsing. 
For initial data in $L^{p+1}(\R^n)$, 
we assume that critical norm blow-up fails 
and derive the finiteness of the local dissipation 
by using the monotonicity formula for the Giga--Kohn energy. 
Since the argument for proving $\kappa=\Lambda=0$ 
is local, the same reasoning yields critical norm blow-up.

Following the structure outlined above, 
in the rest of this paper, 
we present the proofs of 
Theorems \ref{th:typeI} and \ref{th:energy6} in detail.

\section{Preliminaries}\label{sec:pre}
Let $n\geq3$, $p=p_S$ and $u\in C^{2,1}(\R^n\times(0,T))$ 
be a solution of \eqref{eq:fujita} 
satisfying 
\begin{equation}\label{eq:bddu}
	\sup_{t\in I}\| u(\cdot,t)\|_{L^\infty(\R^n)}<\infty
	\quad \mbox{ for all compact intervals } I \subset (0,T).
\end{equation}
In this section, 
we prepare uniform estimates in Subsection \ref{sec:gk}, 
give $\eps$-regularity estimates in Subsection \ref{sec:one-scale} 
and perform a tangent flow analysis in Subsection \ref{sec:tangent}. 
The exclusion of the possibility of atomic defects 
arising in Subsection \ref{sec:tangent} 
is the main objective of the subsequent sections.

\subsection{Uniform estimates via Giga--Kohn energy}\label{sec:gk}
We recall the definition of the Giga--Kohn energy \cite{GK87}
and derive basic estimates. 
Fix a reference time $0<\tref<T$. 
For $\tilde x\in \R^n$ and $\tref <\tilde t\leq T$, 
the backward rescaled solution $w_{(\tilde x,\tilde t)}(\eta,\tau)$ in
the backward similarity variables $(\eta,\tau)$ 
is given by 
\begin{equation}\label{eq:wdef}
	w_{(\tilde x,\tilde t)}(\eta,\tau):= (\tilde t-t)^\frac{1}{p-1} u(x,t), \quad 
	\eta= \frac{x-\tilde x}{\sqrt{\tilde t-t}}, \quad 
	\tau=-\log(\tilde t-t). 
\end{equation}
Set $\tauref:= -\log(\tilde t-\tref)$. 
Then, $w=w_{(\tilde x,\tilde t)}$ satisfies 
\begin{equation}\label{eq:weq}
	w_\tau = \Delta w -\frac{\eta}{2} \cdot \nabla w
	-\frac{w}{p-1} + |w|^{p-1} w
	\quad \mbox{ in }\R^n\times (\tauref,\infty). 
\end{equation}
Here and below, we abbreviate the center of the scaling 
$(\tilde x,\tilde t)$ when no confusion can arise. 
The Giga--Kohn energy is defined by 
\[
	\cF(\tau)=\cF_{(\tilde x,\tilde t)}(\tau)
	:= \int_{\R^n} \left( \frac{|\nabla w|^2}{2} 
	-\frac{|w|^{p+1}}{p+1} 
	+ \frac{|w|^2}{2(p-1)} \right) \rho(\eta) d\eta, 
	\quad \tau\geq \tauref, 
\]
where $\rho(\eta):= e^{-|\eta|^2/4}$. 
In the original variables, since $p=p_S$, we have 
\begin{equation}\label{eq:GKdef}
	\cF_{(\tilde x,\tilde t)}(\tau)
	= \int_{\R^n} \left( \frac{|\nabla u(x,t)|^2}{2} 
	-\frac{|u(x,t)|^{p+1}}{p+1} 
	+ \frac{|u(x,t)|^2}{2(p-1)(\tilde t-t)} \right) 
	e^{-\frac{|x-\tilde x|^2}{4(\tilde t-t)}} dx. 
\end{equation}
Then by \eqref{eq:bddu} and parabolic regularity, 
we can check that $\cF$ is well-defined.

We summarize basic estimates. 
It is well-known \cite[Proposition 2.1]{GK87} that 
\begin{align}
	&\label{eq:gkmono}
	\frac{d \cF_{(\tilde x,\tilde t)}}{d\tau}(\tau)
	= -\int_{\R^n} |w_\tau|^2 \rho d\eta, \\
	&\label{eq:gkid}
	\frac{d}{d\tau} \int_{\R^n} |w|^2 \rho d\eta 
	= -4\cF_{(\tilde x,\tilde t)}(\tau) 
	+ \frac{2(p-1)}{p+1} \int_{\R^n} |w|^{p+1} \rho d\eta
\end{align}
for $\tilde x\in \R^n$, $\tref<\tilde t\leq T$ and 
$\tau \geq \tauref$. 
These identities together with the argument of \cite[Proposition 23.8]{QS19} 
deduce the following basic estimates: 
Let 
\begin{equation}\label{eq:Adef}
	A:= 1 + (4\pi)^\frac{n}{2} 
	\left( \frac{(T-\tref)^\frac{n}{2} 
	\| \nabla u(\cdot,\tref)\|_{\infty}^2}{2}  
	+ \frac{(T-\tref)^{\frac{n}{2}-1} 
	\|u(\cdot,\tref)\|_\infty^2}{2(p-1)} \right). 
\end{equation}
Then there exists $C_n>0$ depending only on $n$ such that 
for $\tilde x\in \R^n$, $\tref<\tilde t\leq T$, 
\begin{align}
	&\label{eq:nonnegbdd}
	0\leq \cF_{(\tilde x,\tilde t)}(\tau) \leq A
	\quad \mbox{ for }\tau \geq \tauref,  \\
	&\label{eq:L2w}
	\int_{\R^n} |w(\eta,\tau)|^2 \rho d\eta \leq C_n 
	(\cF_{(\tilde x,\tilde t)}(\tau))^\frac{2}{p+1}
	\quad \mbox{ for }\tau \geq \tauref, \\
	&\label{eq:dissiw}
	\int_{\tauref}^\infty 
	\int_{\R^n} |\partial_\tau w(\eta,\tau)|^2 \rho d\eta d\tau \leq A. 
\end{align}

Since \eqref{eq:gkid} can be written as 
\[
	\int_{\R^n} |w|^{p+1} \rho d\eta
	= \frac{2(p+1)}{p-1} \cF_{(\tilde x,\tilde t)}(\tau) 
	+ \frac{p+1}{p-1} \int_{\R^n} w w_\tau \rho d\eta, 
\]
we see from \eqref{eq:nonnegbdd}, \eqref{eq:L2w} 
and the definition of $\cF$ that 
\begin{equation}\label{eq:wnab2wp1}
	\int_{\R^n}
	( |\nabla w|^2  + |w|^{p+1} ) \rho d\eta 
	\leq C_A \left( 1 + \left( 
	\int_{\R^n} |w_\tau|^2 \rho d\eta 
	\right)^\frac{1}{2}  \right) 
\end{equation}
for $\tilde x\in \R^n$, $\tref<\tilde t\leq T$ and 
$\tau \geq \tauref$. 
Here and below, $C_A>0$ depends only on $n$ and $A$. 
By integrating \eqref{eq:gkid} 
and again by \eqref{eq:nonnegbdd}, \eqref{eq:L2w} and the definition of $\cF$, 
\begin{equation}\label{eq:wnab2wp1int}
	\int_{\tau_1}^{\tau_2} \int_{\R^n} 
	( |\nabla w|^2 + |w|^{p+1} ) \rho d\eta d\tau 
	\leq C_n (A(\tau_2-\tau_1) + A^\frac{2}{p+1}) 
\end{equation}
for $\tilde x\in \R^n$, $\tref<\tilde t\leq T$ 
and $\tauref \leq \tau_1 < \tau_2<\infty$. 
In addition,  \eqref{eq:dissiw} gives 
\begin{equation}\label{eq:dissiu}
\begin{aligned}
	&\int_{-\log(\tilde t-s_1)}^{-\log(\tilde t-s_2)}
	\int_{\R^n} |w_\tau|^2 \rho d\eta d\tau \\
	&= 
	\int_{s_1}^{s_2} \int_{\R^n} 
	\left| u_t - \frac{x-\tilde x}{2(\tilde t-s)} \cdot \nabla u
	- \frac{u}{(p-1)(\tilde t-s)} \right|^2 
	e^{-\frac{|x-\tilde x|^2}{4(\tilde t-s)}} dxds \leq A 
\end{aligned}
\end{equation}
for $\tilde x\in \R^n$, $\tref<\tilde t\leq T$ 
and $\tref \leq s_1 < s_2<\tilde t$, 
where $u$ on the right-hand side is evaluated at $(x,s)$.

\begin{remark}\label{rem:Ainv}
The constant $A$ in \eqref{eq:Adef} 
is invariant under spatial translation. 
We can check from $2/(p-1)=(n-2)/2$ by $p=p_S$ that 
$A$ is also invariant under the scaling 
$u(x,t)\mapsto \lambda^{2/(p-1)}u(\lambda x,\lambda^2 t)$ for $\lambda>0$. 
\end{remark}

We give a local Morrey type bound. 
For $\tilde x\in \R^n$, $\tilde t\in \R$ and $r>0$, define 
a backward parabolic cylinder by 
$Q_r(\tilde x,\tilde t):= B_r(\tilde x)\times (\tilde t-r^2,\tilde t)$. 

\begin{lemma}\label{lem:locMorrey}
For $\tilde x\in\R^n$, $\tref < \tilde t <T$ and $r>0$ 
with $\tilde t-r^2 > \tref$ and $\tilde t+r^2\leq T$, 
\[
	r^{-2}  \iint_{Q_r(\tilde x,\tilde t)} 
	(|\nabla u|^2 + |u|^{p+1}) dxdt
	+  \iint_{Q_r(\tilde x,\tilde t)}  
	|u_t|^2  dxdt \leq C_A. 
\]
\end{lemma}

\begin{proof}
Let $\tref < \tilde t <T$ and $r>0$ 
satisfy $\tilde t -r^2 > \tref$ and $\tilde t+r^2\leq T$. 
Then by the change of variables, $p=p_S$ and \eqref{eq:wnab2wp1int},  
\[
\begin{aligned}
	&r^{-2} \iint_{Q_r(\tilde x,\tilde t)} 
	|u|^{p+1} dxdt
	\leq 
	2e^\frac{1}{4}\int_{\tilde t-r^2}^{\tilde t} (\tilde t+r^2 - t)^{-1} \int_{\R^n} 
	|u|^{p+1} e^{-\frac{|x-\tilde x|^2}{4(\tilde t+r^2 -t)}} dxdt \\
	&= 
	2e^\frac{1}{4}\int_{-\log(2r^2)}^{-\log r^2} \int_{\R^n} 
	|w_{(\tilde x, \tilde t+r^2)}(\eta,\tau)|^{p+1} 
	\rho(\eta) d\eta d\tau \leq C_A. 
\end{aligned}
\]
The integral of $|\nabla u|^2$ can be estimated in the same way. 
The estimate for $u_t$ follows from 
\eqref{eq:dissiu} and the estimates for $\nabla u$ and $|u|^{p+1}$ 
with H\"older's inequality. 
\end{proof}

We also show the vanishing of the local dissipation. 
The subscripts $g$ and $e$ in $t_g$ and $t_e$ below stand for 
good time and end time, respectively. 
These times will be chosen in Sections \ref{sec:scale} and \ref{sec:mom}, 
see Proposition \ref{pro:slowdecscale} and \eqref{eq:locdisvanish} below. 

\begin{lemma}\label{lem:locdissi}
Let $\tilde x\in \R^n$. Then, 
as $t_g\uparrow T$, $t_e\uparrow T$ and $r\downarrow0$ 
satisfying $t_g < t_e <T$, $r^2\leq T-t_e$ and $r^2/(T-t_e)\to0$, 
\[
	\int_{t_g}^{t_e} \int_{B_r(\tilde x)} 
	|u_t|^2 dxdt 
	\to 0. 
\]
\end{lemma}

\begin{proof}
Let $\tilde x\in\R^n$, $\tref <t_g < t_e <T$ and $r>0$ 
satisfy $r^2\leq T-t_e$. 
By \eqref{eq:dissiu}, 
\[
\begin{aligned}
	&\int_{t_g}^{t_e} \int_{B_r(\tilde x)} | u_t(x,t) |^2  dxdt 
	\leq 
	e^\frac{1}{4} \int_{t_g}^{t_e} \int_{B_r(\tilde x)} | u_t(x,s) |^2 
	e^{-\frac{|x-\tilde x|^2}{4(T-s)}} dxds \\
	&\leq 
	2e^\frac{1}{4} \int_{-\log(T-t_g)}^{-\log(T-t_e)}
	\int_{\R^n} |w_\tau|^2 \rho d\eta d\tau \\
	&\quad 
	+ 2e^\frac{1}{4} \int_{t_g}^{t_e} \int_{B_r(\tilde x)} 
	\left| \frac{x-\tilde x}{2(T-s)} \cdot \nabla u
	+ \frac{u}{(p-1)(T-s)} \right|^2 
	e^{-\frac{|x-\tilde x|^2}{4(T-s)}} dxds. 
\end{aligned}
\]
Then by \eqref{eq:gkmono}, the first integral on the right-hand side 
is equal to 
\[
	2e^\frac{1}{4} ( \cF_{(\tilde x,T)}(-\log(T-t_g)) 
	- \cF_{(\tilde x,T)}(-\log(T-t_e)) ). 
\]
By $|x-\tilde x|\leq r$ for $x\in B_r(\tilde x)$, 
and then by H\"older's inequality with $p=p_S$, 
the second integral is estimated by 
\[
\begin{aligned}
	&C_n \int_{t_g}^{t_e} \int_{B_r(\tilde x)} 
	\frac{r^2 |\nabla u|^2}{(T-s)^2} 
	e^{-\frac{|x-\tilde x|^2}{4(T-s)}} dxds \\
	&\quad 
	+ C_n \int_{t_g}^{t_e} \left( 
	\int_{B_r(\tilde x)} 
	|u|^{p+1} e^{-\frac{|x-\tilde x|^2}{4(T-s)}} dx 
	\right)^\frac{2}{p+1} \left( 
	\int_{B_r(\tilde x)} e^{-\frac{|x-\tilde x|^2}{4(T-s)}} dx
	\right)^\frac{p-1}{p+1}  \frac{ds}{(T-s)^2} \\
	&\leq 
	C_n r^2 \int_{\tau_g}^{\tau_e} \int_{\R^n} 
	|\nabla w|^2 e^\tau 
	\rho d\eta d\tau 
	+ C_n r^2 \int_{\tau_g}^{\tau_e} \left( 
	\int_{\R^n} 
	|w|^{p+1} \rho d\eta  
	\right)^\frac{2}{p+1}   e^\tau d\tau 
\end{aligned}
\]
with $\tau_g:=-\log(T-t_g)$ and $\tau_e:=-\log(T-t_e)$. 
We see from \eqref{eq:wnab2wp1}, H\"older's inequality and \eqref{eq:dissiw} that 
the right-hand side is further estimated by 
\[
\begin{aligned}
	C_A r^2 \int_{\tau_g}^{\tau_e} e^\tau d\tau 
	+ C_A r^2 \left( \int_{\tau_g}^{\tau_e} e^{2\tau} d\tau \right)^\frac{1}{2}
	+ C_A r^2 \left( \int_{\tau_g}^{\tau_e} e^{\frac{p+1}{p}\tau} 
	d\tau \right)^\frac{p}{p+1} 
	\leq 
	C_A r^2 e^{\tau_e}. 
\end{aligned}
\]
Hence we obtain 
\[
	\int_{t_g}^{t_e} \int_{B_r(\tilde x)} 
	|u_t|^2 dxdt 
	\leq 2e^\frac{1}{4} ( \cF_{(\tilde x,T)}(-\log(T-t_g)) 
	- \cF_{(\tilde x,T)}(-\log(T-t_e)) )
	+ \frac{ C_A r^2 }{T-t_e}
\]
for $\tref <t_g < t_e <T$ and $r>0$ 
with $r^2\leq T-t_e$. 
Since $\cF(\tau)$ is nonnegative and nonincreasing 
by \eqref{eq:gkmono} and \eqref{eq:nonnegbdd}, 
$\cF(\tau)$ admits a limit as $\tau\to\infty$. 
Then, the desired convergence property follows. 
\end{proof}

\subsection{One-scale $\eps$-regularity}\label{sec:one-scale}
We give two one-scale $\eps$-regularity estimates 
based on the argument of Chou--Du--Zheng \cite[Section 3]{CDZ07} 
(see also \cite[Theorem 3.9]{WW21} and \cite[Theorem 4.1]{MT26ap}). 
This argument originates with Struwe \cite[Section 5]{St88} 
on the harmonic map heat flow. 
Propositions \ref{pro:onescale} and \ref{pro:back6} 
both hold for all $n\geq3$ and 
will be used for $n\geq7$ and $n=6$, respectively. 
We continue to use the notation 
$Q_r(\tilde x,\tilde t)= B_r(\tilde x)\times (\tilde t-r^2,\tilde t)$.

\begin{proposition}\label{pro:onescale}
For any $\delta>0$, there exists $0<\eps_0<1$ 
depending only on $n$, $A$ and $\delta$
such that the following holds: If 
\[
\left\{
\begin{aligned}
	&\mbox{$\displaystyle 
	r^{-2} \iint_{Q_r(\tilde x,\tilde t)} 
	(|\nabla u|^2 + |u|^{p+1}) dxdt 
	\leq \eps_0$ holds}  \\
	&\mbox{for some $\tilde x\in \R^n$, $r>0$ and $\tilde t$ 
	with $\tilde t-4r^2>\tref$ and $\tilde t+4r^2<T$}, 
\end{aligned}
\right.
\]
then $r^{2/(p-1)} |u(\tilde x,\tilde t)|\leq \delta$.
\end{proposition}

\begin{proof}
Fix $\delta>0$. 
Let $(\tilde x,\tilde t)$ and $r>0$ 
satisfy the assumption. 
We note that the solution is bounded 
for $\tilde t-4r^2\leq t \leq \tilde t+4r^2$, 
since $\tilde t-4r^2>\tref$ and $\tilde t+4r^2<T$. 
Then by translation and scaling, 
it suffices to prove the case $(\tilde x,\tilde t)=(0,0)$ and $r=1$, 
where we denote the resultant reference time and final time 
by $\tref<-4$ and $T>4$, respectively. 
We remark that the resultant solution is also bounded 
for $-4\leq t \leq 4$. 
Here, we note from Remark \ref{rem:Ainv} that 
$A$ is invariant under the translation and scaling. 
Thus, it suffices to prove $|u(0,0)|\leq \delta$ under 
\begin{equation}\label{eq:ascaledeps}
	\iint_{Q_1(0,0)} 
	(|\nabla u|^2 + |u|^{p+1}) dxdt 
	\leq \eps_0, 
\end{equation}
where $0<\eps_0< 1$ is a constant specified later.

Define $d(x,t):= \min\{ (1/2)-|x|, \sqrt{t+(1/4)} \}$. 
Then there exists $(x_*,t_*)\in \overline{Q_{1/2}(0,0)}$ 
such that 
\begin{equation}\label{eq:dmaxdef}
	\max_{(x,t)\in \overline{Q_{1/2}(0,0)}}
	d(x,t) |u(x,t)|^\frac{p-1}{2} 
	= d(x_*,t_*) |u(x_*,t_*)|^\frac{p-1}{2}. 
\end{equation}
If the right-hand side is $0$, 
then $d(0,0) |u(0,0)|^{(p-1)/2}=0$ follows, and so $|u(0,0)|=0$. 
Therefore, we assume that the right-hand side is positive. 
This implies that $|u(x_*,t_*)|>0$ 
and that both $|x_*|<1/2$ and $-1/4<t_*\leq 0$ hold.

Let $0<h<1/64$ be a constant yet to be chosen. 
We will give lower and upper bounds for the time average 
of the Giga--Kohn energy centered at $(x_*,t_*)$. 
For upper bounds, by \eqref{eq:GKdef}, we see that 
\[
\begin{aligned}
	&\frac{1}{h}\int_{t_*-2h}^{t_*-h} \cF_{(x_*,t_*)}(-\log(t_*-t)) dt \\
	&\leq 
	\frac{1}{h}\int_{t_*-2h}^{t_*-h}\int_{\R^n} 
	\left( \frac{|\nabla u|^2}{2} 
	+ \frac{|u|^2}{2(p-1)(t_*-t)} \right) 
	e^{-\frac{|x-x_*|^2}{4(t_*-t)}} dxdt \\
	&= 
	\frac{1}{h}\int_{t_*-2h}^{t_*-h}
	\int_{B_1(0)} (\cdots) dx dt
	+ \frac{1}{h} \int_{t_*-2h}^{t_*-h} 
	\int_{\R^n\setminus B_1(0)} (\cdots) dx dt =: I_1 + I_2. 
\end{aligned}
\]
For $I_1$, from \eqref{eq:ascaledeps} 
and H\"older's inequality for $|u|^2$, it follows that 
\[
	I_1\leq \frac{C_n}{h} \int_{t_*-2h}^{t_*-h}\int_{B_1(0)} 
	\left( |\nabla u|^2 
	+ \frac{|u|^2}{t_*-t} \right)  dxdt 
	\leq 
	\frac{C_n \eps_0}{h} + \frac{C_n \eps_0^\frac{2}{p+1}}{h^2} 
	\leq 
	C_n  h^{-2} \eps_0^\frac{2}{p+1}, 
\]
where $C_n>0$ depends only on $n$ 
and we used $0<\eps_0, h<1$.

As for $I_2$, we observe from $|x_*|\leq 1/2$ and $-1/4<t_*\leq 0$ 
that for $|x|\geq 1$ and $t_*-2h\leq t\leq t_*-h$, we have 
$|x-x_*| \geq |x|/2$ and $64 h <1<4(1-t)$. 
Thus, for $|x|\geq 1$ and $t_*-2h\leq t\leq t_*-h$, 
\[
	\frac{|x-x_*|^2}{4(t_*-t)}
	\geq 
	\frac{|x|^2}{32h} 
	\geq 
	\frac{1}{64h} + \frac{|x|^2}{64h} 
	\geq 
	\frac{1}{64h} + \frac{|x|^2}{4(1-t)}. 
\]
This implies that 
\[
\begin{aligned}
	I_2 &\leq 
	\frac{C_n}{h} e^{-\frac{1}{64h}} \int_{t_*-2h}^{t_*-h}\int_{\R^n\setminus B_1(0)} 
	\left( |\nabla u|^2 
	+ \frac{|u|^2}{h} \right) 
	e^{- \frac{|x|^2}{4(1-t)}} dxdt \\
	&\leq 
	\frac{C_n}{h} e^{-\frac{1}{64h}} \int_{-1}^0\int_{\R^n} 
	\left( |\nabla u|^2 
	+ \frac{|u|^2}{h} \right) 
	e^{- \frac{|x|^2}{4(1-t)}} dxdt. 
\end{aligned}
\]
Recall that $\tref < -4$ and $T>4$ 
after the translation and scaling in the first part of this proof. 
In particular, $\tref < 1 < T$ and 
$\tauref:= -\log (1-\tref) < -\log 5$, 
and so we can apply \eqref{eq:wnab2wp1int} to $w_{(0,1)}$, 
where 
$w_{(0, 1)}(\eta,\tau)= (1-t)^{1/(p-1)} u(x,t)$, 
$\eta= x/\sqrt{1-t}$ and $\tau=-\log(1-t)$ 
are as in \eqref{eq:wdef}. Then, 
\[
\begin{aligned}
	I_2 &\leq 
	\frac{C_n}{h} e^{-\frac{1}{64h}} \int_{-\log 2}^0 \int_{\R^n} 
	\left( (1-t) |\nabla w_{(0,1)}|^2 
	+ \frac{(1-t)^2 |w_{(0,1)}|^2}{h} \right) 
	\rho d\eta d\tau \\
	&\leq 
	C_A(h^{-1} + h^{-2}) e^{-\frac{1}{64h}} 
	\leq 
	C_A h^{-2} e^{-\frac{1}{64h}}, 
\end{aligned}
\]
where $C_A>0$ depends only on $n$ and $A$. Therefore, 
\begin{equation}\label{eq:aveupper}
	\frac{1}{h}\int_{t_*-2h}^{t_*-h} \cF_{(x_*,t_*)}(-\log(t_*-t)) dt 
	\leq C_A  h^{-2}  \eps_0^\frac{2}{p+1} 
	+ C_A  h^{-2}  e^{-\frac{1}{64h}}. 
\end{equation}

We consider lower bounds for the time average 
of the Giga--Kohn energy centered at $(x_*,t_*)$. 
By \eqref{eq:L2w}, 
there exists $C_n>1$ depending only on $n$ such that 
\begin{equation}\label{eq:cFw2below}
	\cF_{(x_*, t_*)}(\tau) 
	\geq \frac{1}{C_n}
	\left( \int_{\R^n} 
	|w(\eta,\tau)|^2 \rho d\eta \right)^\frac{p+1}{2}, 
\end{equation}
where $w=w_{(x_*, t_*)}(\eta,\tau)$ as in \eqref{eq:wdef}
with $w_{(x_*, t_*)}(\eta,\tau)= (t_*-t)^{1/(p-1)} u(x,t)$, 
$\eta= (x-x_*)/\sqrt{t_*-t}$ and $\tau=-\log(t_*-t)$. 
To give a lower bound of $|w|$, we estimate $|u|$ from below. 
Let 
\begin{equation}\label{eq:r*def}
	r_*:= \min\left\{ 
	\sqrt{h} d(x_*,t_*), \sqrt{h} |u(x_*,t_*)|^{-\frac{p-1}{2}}
	\right\}. 
\end{equation}
We claim that 
\[
	|u(x,t)| \leq 2^\frac{2}{p-1}  |u(x_*,t_*)|
	\quad \mbox{ for }(x,t)\in Q_{2 r_*}(x_*,t_*). 
\]
Indeed, for $(x,t)\in Q_{2 r_*}(x_*,t_*)$, 
we can check that $(1/2)-|x| \geq (3/4)d(x_*,t_*)$ 
and $t+(1/4) \geq (15/16) d(x_*,t_*)^2$ by $r_* \leq d(x_*,t_*)/8$. 
Thus, $d(x,t) \geq d(x_*,t_*)/2$. 
This together with \eqref{eq:dmaxdef} shows the claim. 
We define a normalized solution by 
\[
	v(y,s):= |u(x_*,t_*)|^{-1} 
	u(x_* + r_* y, t_* + r_*^2 s), \quad (y,s)\in Q_2(0,0). 
\]
Then, $|v(0,0)|=1$ and the claim guarantees that 
$|v| \leq 2^{2/(p-1)}$ in $Q_2(0,0)$.

We observe that $v$ satisfies 
\[
	v_s -\Delta v 
	= r_*^2 |u(x_* + r_* y, t_* + r_*^2 s)|^{p-1} v 
	\mbox{ in }Q_2(0,0). 
\]
The right-hand side can be bounded by 
\[
\begin{aligned}
	&r_*^2 |u(x_* + r_* y, t_* + r_*^2 s)|^{p-1} |v|
	= r_*^2 |u(x_*,t_*)|^{p-1}  |v|^p  \\
	&\quad 
	\leq 2^\frac{2p}{p-1}  \min\{ h d(x_*,t_*)^2 |u(x_*,t_*)|^{p-1}, h\}
	\leq 2^\frac{2p}{p-1}. 
\end{aligned}
\]
From this, $|v| \leq 2^{2/(p-1)}$, 
the interior parabolic $L^q$-estimate 
\cite[Theorem 48.1 (i)]{QS19} 
and the parabolic Sobolev embedding, it follows that 
\[
	|v(y,s) - v(0,0)| \leq C_n 2^\frac{2p}{p-1} (|y|+\sqrt{-s}), 
	\quad (y,s)\in \overline{Q_1(0,0)}. 
\]
This together with the definition of $v$ and $|v(0,0)|= 1$ 
shows that, by choosing $0<c<1/2$ small enough depending only on 
$C_n 2^{2p/(p-1)}$,  we have 
\[
	1- \frac{|u(x_* + r_* y, t_* + r_*^2 s)|}{|u(x_*,t_*)|} 
	\leq \frac{1}{2}
	\quad \mbox{ for }(y,s)\in \overline{Q_c(0,0)}. 
\]
Hence we obtain a lower bound 
\[
	|u(x,t)| \geq \frac{1}{2} |u(x_*,t_*)| 
	\quad \mbox{ for }(x,t) \in Q_{c r_*}(x_*,t_*). 
\]

At $t':=t_*-c^2 r_*^2/2$ ($>t_*-c^2 r_*^2$), we have 
$|\eta|=|x-x_*|/\sqrt{t_*-t'}<\sqrt{2}$ for $|x-x_*|<cr_*$. 
Thus, the above lower bound for $|u|$ gives 
\[
	|w_{(x_*, t_*)}(\eta,\tau')|
	= (t_*-t')^\frac{1}{p-1} |u(x,t')| 
	\geq 
	\frac{1}{C_n} r_*^\frac{2}{p-1} |u(x_*,t_*)| 
	\quad \mbox{ for }|\eta|<\sqrt{2}, 
\]
where $\tau':=-\log(t_*-t')=-\log(c^2 r_*^2/2)$. 
This together with \eqref{eq:cFw2below} yields 
\[
	\cF_{(x_*, t_*)}(\tau') 
	\geq \frac{1}{C_n}
	\left( e^{-\frac{1}{2}} 
	\int_{B_{\sqrt{2}}(0)} |w(\eta,\tau')|^2 d\eta \right)^\frac{p+1}{2} 
	\geq 
	\frac{1}{C_n} r_*^\frac{2(p+1)}{p-1} |u(x_*,t_*)|^{p+1}. 
\]
Since \eqref{eq:r*def} 
and $d(x_*,t_*)\leq 1/2$ by the definition of $d$, 
we have $r_*^2 \leq h/4$. 
Thus, 
$t_*-t' = c^2 r_*^2/2 \leq c^2 h/8 \leq t_*- t$ 
for $t_*-2h \leq t \leq t_*-h$, and so 
the monotonicity of $\cF_{(x_*, t_*)}$ and \eqref{eq:dmaxdef} yield 
the desired lower bound 
\[
\begin{aligned}
	&\frac{1}{h}\int_{t_*-2h}^{t_*-h} \cF_{(x_*,t_*)}(-\log(t_*-t)) dt
	\geq 
	\frac{1}{C_n} r_*^\frac{2(p+1)}{p-1} |u(x_*,t_*)|^{p+1} \\
	&= 
	\frac{h^\frac{p+1}{p-1}}{C_n} \min\left\{ 
	\left( 
	d(x_*,t_*)|u(x_*,t_*)|^\frac{p-1}{2} 
	\right)^\frac{2(p+1)}{p-1}, 1 
	\right\}  \\
	&\geq 
	\frac{h^\frac{p+1}{p-1} }{C_n} \min\left\{ 
	\left( 
	d(0,0)|u(0,0)|^\frac{p-1}{2} 
	\right)^\frac{2(p+1)}{p-1}, 1
	\right\} 
	= 
	\frac{h^\frac{p+1}{p-1} }{C_n} \min\left\{ 
	\frac{|u(0,0)|^{p+1}}{2^{2(p+1)/(p-1)}}, 1 \right\}. 
\end{aligned}
\]

From the above upper bound (see \eqref{eq:aveupper}) 
and the lower bound, it follows that 
\[
	\min\left\{ 
	|u(0,0)|^{p+1}, 2^\frac{2(p+1)}{p-1} \right\}
	\leq 
	C_A  h^{-2-\frac{p+1}{p-1}}  \eps_0^\frac{2}{p+1} 
	+ C_A  h^{-2-\frac{p+1}{p-1}}  e^{-\frac{1}{64h}}. 
\]
By choosing $0<h<1/64$ sufficiently small 
depending only on $n$, $A$ and $\delta$, 
and then by choosing $0<\eps_0<1$ sufficiently small 
depending only on $n$, $A$, $\delta$ and $h$,  
we obtain $|u(0,0)| \leq \delta$. 
The proof is complete. 
\end{proof}

We also give a modified version of Proposition \ref{pro:onescale} 
for use in the case $n=6$. 

\begin{proposition}\label{pro:back6}
For any $\delta>0$, there exist 
$0<h<1/64$ and $0<\eps_1<1$ depending only on $n$, $A$ and $\delta$ 
such that the following holds: If 
\[
\left\{
\begin{aligned}
	&\mbox{$\displaystyle 
	r^{-2} \int_{\tilde t-r^2}^{\tilde t- h r^2} 
	\int_{B_r(\tilde x)} 
	(|\nabla u|^2 + |u|^{p+1}) dxdt 
	\leq \eps_1$ holds}  \\
	&\mbox{for some $\tilde x\in \R^n$, $r>0$ and $\tilde t$ 
	with $\tref + 4r^2 <\tilde t<T$}, 
\end{aligned}
\right.
\]
then $r^{2/(p-1)} |u(\tilde x,\tilde t)|\leq \delta$.
\end{proposition}

\begin{proof}
We only give an outline, since the proof 
is almost the same as that of Proposition \ref{pro:onescale}. 
It suffices to consider the case $(\tilde x,\tilde t)=(0,0)$ 
and $r=1$. 
We take $(x_*,t_*)$ as in \eqref{eq:dmaxdef}. 
Since $-1<t_*-2h<t_*-h\leq -h$, 
the same estimate for $I_1$ holds with $\eps_0$ replaced by $\eps_1$. 
As for $I_2$, by $|x-x_*|\geq |x|/2$ for $|x|\geq 1$, 
we can derive 
\[
	I_2 \leq \frac{C_n}{h} e^{-\frac{1}{64h}}
	\int_{t_*-2h}^{t_*-h}\int_{\R^n}
	\left( |\nabla u(x,t)|^2 + \frac{|u(x,t)|^2}{h} \right)
	e^{-\frac{|x|^2}{64h}} dxdt.
\]
We now proceed differently. 
Let $G(x,t):=(4\pi t)^{-n/2} e^{-|x|^2/(4t)}$. 
From the semigroup property, it follows that 
\[
\begin{aligned}
	&I_2 \leq 
	\frac{C_n (4\pi (16h))^\frac{n}{2}}{h e^\frac{1}{64h}}  
	\int_{t_*-2h}^{t_*-h}\int_{\R^n}
	\left( |\nabla u|^2 + \frac{|u|^2}{h} \right) 
	\int_{\R^n} G(x-y,h) G(y,15h) dy dxdt  \\
	&= 
	\frac{C_n (4\pi (16h))^\frac{n}{2}}{e^\frac{1}{64h} 
	(4\pi h)^\frac{n}{2} }  
	\int_{\R^n} G(y,15h) \left( 
	\frac{1}{h} 
	\int_{t_*-2h}^{t_*-h}\int_{\R^n}
	\left( |\nabla u|^2 + \frac{|u|^2}{h} \right) 
	e^{-\frac{|x-y|^2}{4h}} dxdt \right) dy. 
\end{aligned}
\]
Applying \eqref{eq:wnab2wp1int} 
to $w_{(y,t_*)}$ for $y\in \R^n$ on $[-\log(2h), -\log h]$, 
scaling back to the original variables 
and using H\"older's inequality, 
we see that the quantity in parentheses 
is bounded by $C_A$ uniformly in $y\in\R^n$. 
Therefore, 
\[
\begin{aligned}
	I_2 
	\leq  
	\frac{C_n (4\pi (16h))^\frac{n}{2}}{e^\frac{1}{64h} 
	(4\pi h)^\frac{n}{2} }  
	\int_{\R^n} G(y,15h) \times C_A dy
	\leq 
	C_A e^{-\frac{1}{64h}} 
	\leq 
	C_A h^{-2} e^{-\frac{1}{64h}}. 
\end{aligned}
\]
The rest of the proof is exactly the same. 
\end{proof}

\begin{remark}\label{rem:epsscaled}
Propositions \ref{pro:onescale} and \ref{pro:back6} 
can also be applied 
to parabolic rescalings of $u$ with the same constant $A$, 
since $A$ is scaling invariant as noted in Remark \ref{rem:Ainv}. 
\end{remark}

\subsection{Tangent flows and atomic defects}\label{sec:tangent}
Throughout this subsection, we fix $\tilde x\in \R^n$. 
Based on the argument of Wang--Wei \cite[Section 28]{WW21}, 
we perform a tangent flow analysis for 
\begin{equation}\label{eq:uelldef}
	u_\ell(y,s):= \ell^\frac{2}{p-1} 
	u(\tilde x + \ell y, T+\ell^2 s), \quad 
	y\in \R^n, \; -T \ell^{-2} <s< 0,  
\end{equation}
as $\ell\downarrow 0$. 
From \eqref{eq:wdef}, it follows that 
\begin{equation}\label{eq:ulwtra}
	u_\ell(y,s) = (-s)^{-\frac{1}{p-1}} 
	w_{(\tilde x, T)} \left( \frac{y}{\sqrt{-s}}, \tau_\ell - \log(-s) \right), 
	\quad \tau_\ell:= -2\log \ell, 
\end{equation}
and so $\ell\downarrow0$ corresponds to 
the time translation $\tau\mapsto \tau_\ell +\tau$ 
with $\tau_\ell\to\infty$. 
Thus, for any sequence $\tau_k\to\infty$, 
we examine 
\[
	w_k(\eta,\tau):= w_{(\tilde x, T)}(\eta,\tau_k + \tau).
\] 
As a preparation, we give a weighted Pohozaev identity. 

\begin{lemma}\label{lem:Pohozaev}
Let $I\subset \R$ be a bounded interval 
and let $\tau_k\to \infty$. 
Then, for all sufficiently large $k$ satisfying $\tau_k+\inf I\geq \tauref+1$, 
\[
\begin{aligned}
	&\frac{1}{2n} \int_I \int_{\R^n} |\eta|^2 |\nabla w_k|^2 \rho d\eta d\tau \\
	&=-\int_I \int_{\R^n} 
	\partial_\tau w_k \left( \eta\cdot \nabla w_k
	+ \frac{2}{p-1} w_k - \frac{|\eta|^2}{2(p+1)} w_k 
	\right) \rho d\eta d\tau. 
\end{aligned}
\]
\end{lemma}

\begin{proof}
This lemma can be proved in the same way 
as the proof of the Giga--Kohn \cite[Proposition 2]{GK85} weighted Pohozaev identity 
for steady solutions of \eqref{eq:weq}. 
Indeed, we test the equation in divergence form 
\begin{equation}\label{eq:wrhoeq}
	\rho \partial_\tau w_k = \nabla \cdot (\rho \nabla w_k) 
	-\frac{1}{p-1}w_k\rho  + |w_k|^{p-1} w_k \rho \quad 
	\mbox{ with }
	\rho(\eta)=e^{-\frac{|\eta|^2}{4}}
\end{equation}
by $+\eta\cdot \nabla w_k$, 
$+n w_k/(p+1)$ and 
$-|\eta|^2 w_k/(2(p+1))$. 
Then, integration by parts with the justification 
from the standard cut-off argument shows that 
\[
\begin{aligned}
	&-\int_{\R^n} \partial_\tau w_k 
	\left( \eta\cdot \nabla w_k + \frac{n}{p+1}w_k -\frac{|\eta|^2 }{2(p+1)} w_k
	\right) \rho d\eta  \\
	&= \left( \frac{n}{p+1} - \frac{n-2}{2} \right)
	\int_{\R^n} |\nabla w_k|^2 \rho d\eta 
	+ \frac{1}{2} \left( \frac{1}{2} - \frac{1}{p+1}\right) 
	\int_{\R^n} |\eta|^2 |\nabla w_k|^2 \rho d \eta, 
\end{aligned}
\]
where this relation holds for $n\geq1$ and $p>1$ 
and the right-hand side coincides with \cite[left-hand side of (3.4)]{GK85}. 
By integrating this identity over $I$ and using $p=p_S$, 
we obtain the desired identity. 
\end{proof}

Define $\kappa_*:= (p-1)^{-1/(p-1)}$. 
For $\kappa\in \{0,\pm \kappa_*\}$, we set 
\begin{equation}\label{eq:cFkappadef}
	\cF[\kappa] :=  \int_{\R^n} \left( 
	-\frac{|\kappa|^{p+1}}{p+1} 
	+ \frac{|\kappa|^2}{2(p-1)} \right) \rho  d\eta
	= \frac{(4\pi)^{n/2}|\kappa|^2}{2(p+1)}. 
\end{equation}
The Dirac measure concentrated at $0\in\R^n$ 
is denoted by $\delta_0$. 
We denote the weighted $L^2$-space 
with the weight $\rho$ by $L^2_\rho(\R^n)$. 
With the help of Lemma \ref{lem:Pohozaev}, 
we prove the following compactness lemma.

\begin{lemma}\label{lem:cptw}
Fix $\tilde x\in \R^n$. 
For any $\tau_k\to\infty$, 
there exist a subsequence still denoted by $w_k$, 
$\kappa\in \{0,\pm \kappa_*\}$ and $\Lambda\geq0$ such that 
for any bounded interval $I\subset \R$, 
\begin{align}
	&\label{eq:stconwk}
	\partial_\tau w_k \to0, \quad 
	|\eta|\nabla w_k\to0 
	&&\mbox{ strongly in } L^2(I; L^2_\rho(\R^n)), \\
	&\label{eq:defectnabw}
	|\nabla w_k|^2 d\eta d\tau 
	\to \Lambda \delta_0 \otimes d\tau 
	&&\mbox{ weakly in } \cM(\R^n\times \R), \\
	&\label{eq:defectwp1}
	|w_k|^{p+1} d\eta d\tau 
	\to 
	|\kappa|^{p+1} d\eta d\tau 
	+\Lambda \delta_0 \otimes d\tau
	&&\mbox{ weakly in } \cM(\R^n\times \R), 
\end{align}
where the weak convergence in $\cM(\R^n\times \R)$ means that 
for $\varphi\in C_0^\infty(\R^n\times \R)$, 
\[
	\iint_{\R^n\times \R} |w_k|^{p+1} \varphi d\eta d\tau 
	\to 
	|\kappa|^{p+1} \iint_{\R^n\times \R}\varphi d\eta d\tau 
	+\Lambda \int_{\R} \varphi(0,\tau) d\tau. 
\]
Moreover, $\lim_{\tau\to\infty}\cF_{(\tilde x,T)}(\tau)
=\cF[\kappa]+(\Lambda/n)$. 
\end{lemma}

\begin{proof}
Let $I\subset \R$ be a bounded interval. 
We consider sufficiently large $k$ 
satisfying $\tau_k + \inf I\geq \tauref+1$. 
By \eqref{eq:dissiw} and abbreviating $\int(\cdots) = \int_{\R^n}(\cdots)$, 
as $k\to\infty$, 
\[
	\| \partial_\tau w_k \|_{L^2(I; L^2_\rho(\R^n))}^2
	=
	\int_{\tau_k + I} \int
	|\partial_\sigma w|^2 \rho d\eta d\sigma
	\leq 
	\int_{\tau_k + \inf I}^\infty \int
	|\partial_\sigma w|^2 \rho d\eta d\sigma 
	\to 0. 
\]

We consider $|\eta|\nabla w_k$. 
By Lemma \ref{lem:Pohozaev} and H\"older's inequality, 
\[
	\| |\eta| \nabla w_k \|_{L^2(I; L^2_\rho)}^2
	\leq C_n 
	\| \partial_\tau w_k \|_{L^2(I; L^2_\rho)} 
	\left( \int_I \int
	( |\eta|^2 |\nabla w_k|^2 
	+ |w_k|^2 + |\eta|^4 |w_k|^2 ) \rho \right)^\frac{1}{2}, 
\]
where $L^2_\rho=L^2_\rho(\R^n)$ and 
we abbreviated $d\eta d\tau$. 
To  estimate the right-hand side, 
we cover $I$ by at most $|I|+1$ intervals with length $1$. 
Then, we see from \eqref{eq:wnab2wp1int} that 
\begin{equation}\label{eq:wp1nw2whole}
	\int_I \int 
	( |\nabla w_k|^2  + |w_k|^{p+1} ) \rho \leq C_A (|I|+1), 
\end{equation}
and so by H\"older's inequality, 
\begin{equation}\label{eq:wk2wei}
\begin{aligned}
	\int_I \int (1+|\eta|)^4 |w_k|^2 \rho 
	&\leq
	\left( \int_I \int |w_k|^{p+1} \rho 
	\right)^\frac{2}{p+1} 
	\left( 
	\int_I \int (1+|\eta|)^\frac{4(p+1)}{p-1} \rho 
	\right)^\frac{p-1}{p+1} \\
	&\leq 
	C_A(|I|+1)^\frac{2}{p+1} |I|^\frac{p-1}{p+1}
	\leq 
	C_A(|I|+1). 
\end{aligned}
\end{equation}
From the above estimates, it follows that 
\[
\begin{aligned}
	\| |\eta| \nabla w_k \|_{L^2(I; L^2_\rho)}^2
	&\leq C_n 
	\| \partial_\tau w_k \|_{L^2(I; L^2_\rho)} 
	\left( 
	\| |\eta| \nabla w_k \|_{L^2(I; L^2_\rho)}
	+ C_{A,I} \right). 
\end{aligned}
\]
Since
$\| \partial_\tau w_k \|_{L^2(I; L^2_\rho)}\to 0$, 
we have 
$\| |\eta| \nabla w_k \|_{L^2(I; L^2_\rho)}^2
\leq C_n 
(\| |\eta| \nabla w_k \|_{L^2(I; L^2_\rho)} + C_{A,I} )$, 
and so 
$\| |\eta| \nabla w_k \|_{L^2(I; L^2_\rho)}$ is bounded. 
Thus, $\| |\eta| \nabla w_k \|_{L^2(I; L^2_\rho)} \to 0$. 
Hence we obtain \eqref{eq:stconwk}. 
We remark that, without extracting a subsequence, 
\begin{equation}\label{eq:2convwkrho}
\begin{aligned}
	&\| \partial_\tau w_k \|_{L^2(I; L^2_\rho(\R^n))} \to 0 
	\mbox{ and }
	\| |\eta| \nabla w_k \|_{L^2(I; L^2_\rho(\R^n))} \to 0 \\
	&\mbox{ hold for any bounded interval }I\subset \R. 
\end{aligned}
\end{equation}

We consider $w_k$. For $m\geq 1$, let $D_m:= B_m(0)\times(-m,m)$. 
By \eqref{eq:wp1nw2whole}, \eqref{eq:wk2wei}, \eqref{eq:2convwkrho}, 
the Rellich--Kondrachov theorem and the diagonalization argument, 
there exist a subsequence still denoted by $w_k$ and 
a function $W\in L^2_\loc(\R^n\times \R)$ such that 
$w_k\to W$ strongly in $L^2(D_m)$, 
$w_k\to W$ a.e.~in $\R^n\times \R$, 
$\nabla w_k\to \nabla W$ weakly in $L^2(D_m)$ and 
$\partial_\tau w_k\to \partial_\tau W$ weakly in $L^2(D_m)$. 
Again by \eqref{eq:2convwkrho}, 
we have $\partial_\tau W=0$ and $\nabla W=0$ a.e.~in $\{\eta\neq 0\}\times\R$, 
and so $\nabla W=0$ a.e.~in $\R^n\times\R$. 
Hence we obtain $W\equiv \kappa$ for some constant $\kappa\in\R$. 
We note that 
\begin{equation}\label{eq:2convwkrho22}
	w_k\to \kappa \mbox{ strongly in } L^2_\loc(\R^n\times \R), 
	\quad 
	\nabla w_k\to 0 \mbox{ weakly in }L^2_\loc(\R^n\times \R). 
\end{equation}
Moreover, 
by \eqref{eq:wp1nw2whole} with $w_k\to \kappa$ a.e.~in $\R^n\times \R$, 
we note that $|w_k|^{p-1}w_k\to |\kappa|^{p-1} \kappa$ 
weakly in $L^{(p+1)/p}_\loc(\R^n\times \R)$. 
For $\varphi\in C_0^\infty(\R^n\times \R)$, 
multiplying \eqref{eq:weq} by $\varphi$ gives 
\[
	\iint \varphi \partial_\tau w_k 
	= - \iint \nabla w_k \cdot \nabla \varphi 
	- \iint \varphi \frac{\eta}{2} \cdot \nabla w_k 
	-\iint \frac{w_k}{p-1}\varphi  
	+ \iint |w_k|^{p-1} w_k \varphi, 
\]
where $\iint(\cdots)=\iint_{\R^n\times\R}(\cdots)$. 
Thus, letting $k\to\infty$ yields 
$|\kappa|^{p-1} \kappa = \kappa/(p-1)$. 
This implies that $\kappa\in \{ 0,\pm\kappa_*\}$.

By \eqref{eq:wp1nw2whole} and 
the weak compactness of Radon measures, 
there exist a subsequence $w_k$ 
and a nonnegative Radon measure $\mu$ on $\R^n\times \R$ such that 
$|\nabla w_k|^2 d\eta d\tau\to \mu$ weakly in $\cM(\R^n\times \R)$. 
Let $\varphi_m\in C_0(D_m)$ satisfy 
$|\eta|\geq d$ for some $d>0$ on $\supp \varphi_m$. 
Then, \eqref{eq:2convwkrho} gives 
\[
	\iint |\varphi_m| |\nabla w_k|^2 
	\leq d^{-2} e^\frac{m^2}{4}
	\iint |\varphi_m| |\eta|^2 |\nabla w_k|^2 \rho 
	\to 0
	\quad \mbox{ as }k\to\infty, 
\]
and so $\supp \mu\subset \{0\}\times \R$. 
Thus, there exists a nonnegative Radon measure $\nu$ on $\R$ 
such that $\mu=\delta_0\otimes \nu$. 
In particular, 
$|\nabla w_k|^2 d\eta d\tau\to \delta_0\otimes \nu$ 
weakly in $\cM(\R^n\times \R)$. 
Testing \eqref{eq:wrhoeq} 
by $w_k \tilde \varphi$ 
with $\tilde \varphi\in C_0^\infty(\R^n\times \R)$ yields 
\[
\begin{aligned}
	&\iint |w_k|^{p+1} \rho \tilde \varphi
	= \iint |\nabla w_k|^2 \rho \tilde \varphi
	+ \frac{1}{p-1} \iint |w_k|^2 \rho \tilde \varphi \\
	&\quad + \iint (w_k-\kappa) \rho \nabla w_k \cdot \nabla \tilde \varphi
	+ \kappa \iint \rho \nabla w_k \cdot \nabla \tilde \varphi
	+ \iint \rho \tilde \varphi w_k \partial_\tau w_k. 
\end{aligned}
\]
From \eqref{eq:wp1nw2whole}, \eqref{eq:2convwkrho} and 
\eqref{eq:2convwkrho22}, it follows that 
\[
	\iint |w_k|^{p+1} \rho \tilde \varphi
	\to \int_{\R} \rho(0) \tilde \varphi(0,\tau) d\nu(\tau)
	+ \frac{|\kappa|^2}{p-1} \iint \rho \tilde \varphi. 
\]
Since $|\kappa|^2/(p-1)=|\kappa|^{p+1}$ and 
$\rho(\eta)=e^{-|\eta|^2/4}$ is positive, 
we obtain 
$|w_k|^{p+1} d\eta d\tau\to 
|\kappa|^{p+1} d\eta d\tau + \delta_0\otimes \nu$. 

To show \eqref{eq:defectnabw} and \eqref{eq:defectwp1}, 
it suffices to see that $\nu=\Lambda d\tau$ for some $\Lambda\geq0$. 
Let us observe $\nu$ 
by using $\theta_{\tilde x}:=\lim_{\tau\to\infty} \cF_{(\tilde x,T)}(\tau)$, 
where the limit exists 
from the monotonicity and nonnegativity of $\cF_{(\tilde x,T)}$ 
in \eqref{eq:gkmono} and \eqref{eq:nonnegbdd}, respectively. 
From testing \eqref{eq:wrhoeq} by $w_k$ 
and using the definition of $\cF=\cF_{(\tilde x,T)}$ 
with $w_k(\eta,\tau)=w(\eta, \tau_k+\tau)$, it follows that 
\[
\begin{aligned}
	&\int \rho w_k \partial_\tau w_k 
	= -\int |\nabla w_k|^2 \rho 
	-\frac{1}{p-1} \int |w_k|^2 \rho 
	+ \int |w_k|^{p+1} \rho \\
	&=\frac{p-1}{2} \int |\nabla w_k|^2 \rho 
	+ \frac{1}{2} \int |w_k|^2 \rho - (p+1) \cF(\tau_k+\tau), 
\end{aligned}
\]
where $\int(\cdots) = \int_{\R^n} (\cdots)d\eta$, and 
from $(p-1)/(2(p+1))=1/n$ that 
\[
	\cF(\tau_k+\tau) 
	= \frac{1}{n} \int |\nabla w_k|^2 \rho 
	+\frac{1}{2(p+1)} \int |w_k|^2 \rho 
	-\frac{1}{p+1} \int \rho w_k \partial_\tau w_k. 
\]

Let $\zeta\in C_0^\infty(\R)$. 
Testing the above relation by $\zeta$, we have 
\[
	\int_{\R} \cF(\tau_k+\tau) \zeta d\tau 
	= \frac{1}{n} \iint |\nabla w_k|^2 \rho \zeta
	+\frac{1}{2(p+1)} \iint |w_k|^2 \rho \zeta
	-\frac{1}{p+1} \iint \rho \zeta w_k \partial_\tau w_k. 
\]
To take the limit $k\to\infty$, 
we apply the Lebesgue dominated convergence theorem to the left-hand side. 
The first term on the right-hand side can be handled 
by a spatial cut-off, $|\nabla w_k|^2 d\eta d\tau\to \delta_0\otimes \nu$ 
and \eqref{eq:2convwkrho}. 
As for the second term, we use a spatial cut-off and 
\eqref{eq:2convwkrho22} with \eqref{eq:wk2wei}. 
The third term can be handled by \eqref{eq:wp1nw2whole} 
and \eqref{eq:2convwkrho}. 
Then, letting $k\to\infty$ gives 
\[
	\theta_{\tilde x} \int_{\R} \zeta d\tau 
	= \frac{\rho(0)}{n} \int_{\R} \zeta d\nu
	+\frac{|\kappa|^2}{2(p+1)} \int_{\R^n} \rho d\eta \int_{\R}\zeta d\tau. 
\]
Recall from \eqref{eq:cFkappadef}  
that $\cF[\kappa]=(4\pi)^{n/2}|\kappa|^2/(2(p+1))$. Thus, 
$\int_{\R} \zeta d\nu
= n( \theta_{\tilde x} - \cF[\kappa] )\int_{\R}\zeta d\tau$. 
Setting $\Lambda:= n( \theta_{\tilde x} - \cF[\kappa] )$ gives 
$\nu = \Lambda d\tau$. 
The nonnegativity of $\nu$ also gives $\Lambda\geq0$. 
In addition, $\theta_{\tilde x}
=\cF[\kappa]+(\Lambda/n)$. 
The lemma follows. 
\end{proof}

By scaling back to the original variables 
in  Lemma \ref{lem:cptw}, 
we consider the tangent flows 
arising as the limits of $u_\ell$ in \eqref{eq:uelldef}.

\begin{proposition}\label{pro:tflow}
For $\tilde x\in\R^n$ and $\ell\to0$, 
there exist a subsequence still denoted by $u_\ell$, 
$\kappa \in \{0,\pm\kappa_*\}$ and $\Lambda\geq0$ 
such that 
\[
\begin{aligned}
	&|\nabla u_\ell|^2 dyds \to \Lambda \delta_0 \otimes ds 
	&&\mbox{ weakly in }\cM(\R^n\times(-\infty,0)), \\
	&|u_\ell|^{p+1} dyds \to |\uODE|^{p+1} dyds 
	+ \Lambda \delta_0 \otimes ds 
	&&\mbox{ weakly in }\cM(\R^n\times(-\infty,0)), 
\end{aligned}
\]
as $\ell\to 0$, 
where $\uODE(s):= (-s)^{-1/(p-1)} \kappa$ for $s<0$. 
Moreover, 
\begin{equation}\label{eq:cFtermlim}
	\lim_{\tau\to\infty} \cF_{(\tilde x,T)}(\tau)
	=\cF[\kappa] + \frac{\Lambda}{n}, 
	\quad 
	\cF[0]=0, \quad 
	\cF[\pm\kappa_*] = 
	\frac{(\pi (n-2))^\frac{n}{2}}{n}. 
\end{equation}
\end{proposition}

\begin{proof}
The relations in \eqref{eq:cFtermlim} 
follow from Lemma \ref{lem:cptw} 
and direct computations, and so we examine the limits. 
Let $\varphi \in C_0(\R^n\times (-\infty,0))$. 
From extracting a subsequence $\ell_k$ 
with $\tau_{\ell_k}=-2\log \ell_k\to \infty$ as in Lemma \ref{lem:cptw}, 
performing the change of variables and using \eqref{eq:ulwtra} 
with \eqref{eq:defectnabw}, 
it follows that, as $k\to\infty$, 
\[
\begin{aligned}
	&\int_{-\infty}^0 \int_{\R^n} \varphi(y,s) |\nabla u_{\ell_k}(y,s)|^2 dyds 
	= \int_{-\infty}^\infty \int_{\R^n} 
	e^{-\tau} \varphi(e^{-\frac{\tau}{2}} \eta, -e^{-\tau}) 
	|\nabla w_k (\eta,\tau)|^2 d\eta d\tau  \\
	&\to 
	\Lambda \int_{-\infty}^\infty 
	e^{-\tau} \varphi(0, -e^{-\tau})  d\tau
	= \Lambda \int_{-\infty}^0 \varphi(0,s) ds. 
\end{aligned}
\]
By similar computations with \eqref{eq:defectwp1} and $n/2=(p+1)/(p-1)$, 
\[
\begin{aligned}
	&\int_{-\infty}^0 \int_{\R^n} \varphi |u_{\ell_k}|^{p+1} dyds 
	= \int_{-\infty}^\infty \int_{\R^n} 
	e^{-\tau} \varphi(e^{-\frac{\tau}{2}} \eta, -e^{-\tau}) 
	|w_k (\eta,\tau)|^{p+1} d\eta d\tau  \\
	&\to 
	|\kappa|^{p+1} 
	\int_{-\infty}^\infty \int_{\R^n} 
	e^{-\tau} \varphi(e^{-\frac{\tau}{2}} \eta, -e^{-\tau}) d\eta d\tau
	+ \Lambda \int_{-\infty}^\infty 
	e^{-\tau} \varphi(0, -e^{-\tau})  d\tau \\
	&=
	\int_{-\infty}^0 \int_{\R^n} 
	|\uODE(s)|^{p+1}
	\varphi(y,s) dyds 
	+ \Lambda \int_{-\infty}^0 \varphi(0,s) ds. 
\end{aligned}
\]
Hence we obtain the desired limit properties. 
The proof is complete. 
\end{proof}

In Sections \ref{sec:scale} and \ref{sec:mom}, 
we will prove $\Lambda=0$ for $n\geq7$, that is, 
the atomic defect $\Lambda \delta_0\otimes ds$ 
for $|u_\ell(y,s)|^{p+1} dyds$ 
is equal to $0$.

\section{Slowly decreasing concentration scales}\label{sec:scale}
In this section, we prove that the concentration scale $\lambda(t)$
defined below must decrease slowly if $\Lambda>0$. 
Let $n\geq7$, $p=p_S$ and $u\in C^{2,1}(\R^n\times(0,T))$ 
be a solution of \eqref{eq:fujita} satisfying \eqref{eq:bddu}. 
Fix $\tilde x\in\R^n$. 
By translation and scaling, 
we may assume that $(\tilde x,T)=(0,0)$ 
and we denote the resultant reference time by $\tref<0$. 
For $r>0$ and $t<0$ with $t-r^2>\tref$, 
we define a scaling invariant quantity 
\begin{equation}\label{eq:Pdef}
	P(r,t):= r^{-2} \int_{t-r^2}^t \int_{A_r} 
	(|\nabla u(x',t')|^2 + |u(x',t')|^{p+1} ) dx' dt', 
\end{equation}
where $A_r:= \{ x\in \R^n; r/2 \leq |x| \leq r\}$. 
Let $0<\eps<1$ and $0<\omega<1/8$ be constants fixed later. 
For $\tref/2 \leq t<0$, we also define a concentration scale 
\begin{equation}\label{eq:lamdef}
\begin{aligned}
	\lambda(t) &:=
	\sup \left( \left\{ 
	r>0; \; 
	\begin{aligned}
	&\mbox{There exists $t\leq s<0$ such that}\\
	&\mbox{$r\leq \omega\sqrt{-s}$ and $P(r,s)\geq\eps$}
	\end{aligned}
	\right\} \cup \{0\} \right) \\
	&=\inf\left\{
	\tilde \lambda \geq 0 ;\; 
	P(r,s) < \eps \mbox{ for all }t\leq s<0
	\mbox{ and }\tilde \lambda<r\leq \omega\sqrt{-s}
	\right\},  \\
\end{aligned}
\end{equation}
where the idea of using concentration scales 
is inspired by Waldron \cite[Definition 6.1]{Wa19}. 
By \eqref{eq:lamdef}, we note that $\lambda(t)$ is nonincreasing
and that $P(r,s) < \eps$ for $t\leq s<0$
and $\lambda(t)<r\leq \omega\sqrt{-s}$. 
We say that $A_r$ is a neck if $r$ lies in this range.

Let us estimate the pointwise scaling invariant size of $u$. 
Roughly speaking, the solution is very small 
in a neck region $\lambda\ll |x| \ll R(t)$, 
where the constant $\lambda$ and the function $R(t)$ 
are given below. 
In what follows, we fix and write 
\begin{equation}\label{eq:adefp1}
	2< \alpha < \frac{2}{p-1} \left( = \frac{n-2}{2} \right), 
\end{equation}
where this choice is possible, since $n\geq7$. 
This choice, particularly $\alpha>2$, plays an essential role in 
the final part of the proof of Proposition \ref{pro:exatom} below, 
the exclusion of atomic defects. 
See also Remark \ref{rem:a2}. 
We also remark that $\Lambda>0$ is not needed 
for Lemma \ref{lem:decayneck}, 
but is needed for Proposition \ref{pro:slowdecscale}. 
We note from Remarks \ref{rem:Ainv} and \ref{rem:epsscaled} 
that the constant $A$ in \eqref{eq:Adef} 
is invariant under the translation and scaling 
and that Proposition \ref{pro:onescale} 
can also be applied with the same constant $A$.

\begin{lemma}\label{lem:decayneck}
There exists $0<\eps<1$ depending only on $n$, $A$ and $\alpha$ 
and exist $0<c_\alpha\leq 1/4$ and $C>0$ 
depending only on $n$ and $\alpha$ such that the following holds: 
For $\tref/2 \leq t_*<t<0$ and  
a constant $\lambda>0$ with $\lambda\geq \lambda(t_*)$, 
\[
	|u(x,t)| 
	\leq 
	C\lambda^\alpha |x|^{-\frac{2}{p-1}-\alpha} 
	+ C(R(t))^{-\alpha} |x|^{-\frac{2}{p-1}+\alpha} 
	\quad \mbox{ if }2\lambda \leq |x| \leq R(t), 
\]
where $R(t):= \min\{ c_\alpha\sqrt{t-t_*}, (\omega/2)\sqrt{-t}\}$ 
and there is a possibility that 
$\{x; 2\lambda \leq |x| \leq R(t)\}=\emptyset$. 
Moreover, if $4\lambda \leq |x|\leq R(t)/4$, then 
\[
\begin{aligned}
	&|x|^2 |\nabla u(x,t)|^2 + |x|^2 |u(x,t)|^{p+1} 
	+ |u(x,t)|^2 + |x|^4 |u_t(x,t)|^2  \\
	&\leq C\lambda^{2\alpha} |x|^{-\frac{4}{p-1}-2\alpha} 
	+ C (R(t))^{-2\alpha} |x|^{-\frac{4}{p-1}+2\alpha}. 
\end{aligned}
\]
\end{lemma}

\begin{proof}
We prepare constants. Fix 
\[
	\tilde \alpha:= \frac{4}{(p-1)^2}-\alpha^2>0, \quad 
	\delta_\alpha:= \left( \frac{\tilde \alpha}{8} \right)^\frac{1}{p-1}, \quad 
	c_\alpha:= \min\left\{ \frac{1}{4}, 
	\sqrt{\frac{\tilde \alpha}{2\alpha} } \right\}, 
	\quad 
	\eps:= \frac{\eps_0}{20}, 
\]
where $0<\eps_0=\eps_0(n,A,\delta_\alpha)<1$ 
is as in Proposition \ref{pro:onescale} with $\delta=\delta_\alpha$. 
Let $\tref/2 \leq t_*<t<0$ 
and let $\lambda>0$ be a constant satisfying $\lambda\geq \lambda(t_*)$. 
It suffices to consider the case where 
$\{x; 2\lambda \leq |x| \leq R(t)\}$ is not empty. 
Let $2\lambda \leq r=|x| \leq R(t)$. 
By $B_{r/2}(x)\subset (A_r \cup A_{2r})$ 
and \eqref{eq:lamdef}, 
\[
	r^{-2} \iint_{Q_{r/2}(x,t)} 
	(|\nabla u|^2 + |u|^{p+1}) dx'dt' 
	\leq 
	P(r,t) + 4 P(2r,t)
	\leq 
	5\eps \leq \frac{\eps_0}{4}. 
\]
Then, Proposition \ref{pro:onescale} gives 
\begin{equation}\label{eq:epsdeduce}
	|u(x,t)| \leq 2^\frac{2}{p-1} \delta_\alpha r^{-\frac{2}{p-1}}, 
	\quad t_*<t<0, \; 2\lambda \leq r=|x| \leq R(t).  
\end{equation}

We use a comparison argument.  Define 
\[
	h_1(x):= \lambda^\alpha r^{-\frac{2}{p-1}-\alpha}, 
	\quad 
	h_2(x,t):= (R(t))^{-\alpha} r^{-\frac{2}{p-1}+\alpha}, 
	\quad r=|x|. 
\]
Set $\cL:=\partial_t - \Delta - |u|^{p-1}$. 
By direct computations, \eqref{eq:epsdeduce} and the choice of $\delta_\alpha$, 
\[
\begin{aligned}
	\cL h_1 &=  \lambda^\alpha \tilde \alpha r^{-\frac{2}{p-1}-\alpha-2} 
	- |u|^{p-1} \lambda^\alpha r^{-\frac{2}{p-1}-\alpha} 
	\geq 
	\lambda^\alpha ( \tilde \alpha - 4\delta_\alpha^{p-1} ) 
	r^{-\frac{2}{p-1}-\alpha-2} \geq 0 
\end{aligned}
\]
for $2\lambda \leq r \leq R(t)$. 
As for $h_2$, we remark that $R(t)$ is smooth 
except for $t=t_c:=(4c_\alpha^2 t_*)/(4c_\alpha^2 + \omega^2)$. 
We note that $r\leq c_\alpha\sqrt{t-t_*}$ for $t<t_c$, 
and so $t-t_*\geq c_\alpha^{-2} r^2$ for $t<t_c$. 
Then by the choice of $c_\alpha$ and $\delta_\alpha$, 
\[
\begin{aligned}
	&\cL h_2 =  
	\left\{ 
	\begin{aligned}
	&-\frac{\alpha R^{-\alpha}}{2(t-t_*)} r^{-\frac{2}{p-1}+\alpha}
	+ R^{-\alpha} \tilde \alpha r^{-\frac{2}{p-1}+\alpha-2} 
	- |u|^{p-1} R^{-\alpha} r^{-\frac{2}{p-1}+\alpha} 
	&& (t<t_c)\\
	&\frac{\alpha R^{-\alpha}}{2(-t)}  r^{-\frac{2}{p-1}+\alpha}
	+ R^{-\alpha} \tilde \alpha r^{-\frac{2}{p-1}+\alpha-2} 
	- |u|^{p-1} R^{-\alpha} r^{-\frac{2}{p-1}+\alpha}
	&& (t>t_c)
	\end{aligned}
	\right. \\
	&\geq 
	\left\{ 
	\begin{aligned}
	&R^{-\alpha} \left( -\frac{\alpha c_\alpha^2 }{2} 
	+  \tilde \alpha - 4\delta_\alpha^{p-1}   \right)
	r^{-\frac{2}{p-1}+\alpha-2} && (t<t_c)\\
	&R^{-\alpha} ( \tilde \alpha - 4\delta_\alpha^{p-1} ) 
	r^{-\frac{2}{p-1}+\alpha-2} && (t>t_c)
	\end{aligned}
	\right. 
	\geq 
	\frac{\tilde \alpha}{4} R^{-\alpha} r^{-\frac{2}{p-1}+\alpha-2}
	\geq 0
\end{aligned}
\]
for $2\lambda \leq r \leq R(t)$ and 
$t_*<t<0$ with $t\neq t_c$. 
We note that $\cL h_2\geq0$ also holds at $t=t_c$ 
with the left time derivative. 
Therefore, $h_1$ and $h_2$ are supersolutions.

We define comparison functions by 
\[
	H_\pm(x,t) := 2^{\frac{2}{p-1}+\alpha} \delta_\alpha 
	(h_1(x) + h_2(x,t)) \pm u(x,t).  
\]
Fix $t_*<t_0<0$ and set 
$D(t_0):=\{ (x',t'); t_*<t'\leq t_0, 2\lambda \leq |x'| \leq R(t')\}$. 
We remark that $D(t_0)=\emptyset$ near $t_0=t_*$, 
since $R(t')\to 0$ as $t'\downarrow t_*$. 
Moreover, $D(t_0)$ is a compact subset of $\R^n\times(t_*,t_0]$. 
Since $h_1$ and $h_2$ are supersolutions, 
we have 
\[
	\cL H_\pm = 2^{\frac{2}{p-1}+\alpha} \delta_\alpha \cL h_1
	+ 2^{\frac{2}{p-1}+\alpha} \delta_\alpha \cL h_2 \pm \cL u \geq0
	\quad \mbox{ in the interior of }D(t_0). 
\]
On the boundary components $|x'|=2\lambda$ and $|x'|=R(t')$, 
we see from \eqref{eq:epsdeduce} that 
\[
\begin{aligned}
	&H_\pm \geq 
	2^{\frac{2}{p-1}+\alpha} \delta_\alpha h_1 - |u| 
	\geq 
	2^{\frac{2}{p-1}+\alpha} \delta_\alpha \lambda^\alpha (2\lambda)^{-\frac{2}{p-1}-\alpha} 
	- 2^\frac{2}{p-1} \delta_\alpha (2\lambda)^{-\frac{2}{p-1}}
	\geq0, \\
	&H_\pm \geq 
	2^{\frac{2}{p-1}+\alpha} \delta_\alpha h_2 - |u| 
	\geq 
	2^{\frac{2}{p-1}+\alpha} \delta_\alpha R^{-\alpha} R^{-\frac{2}{p-1}+\alpha} 
	- 2^\frac{2}{p-1} \delta_\alpha R^{-\frac{2}{p-1}}
	\geq0, 
\end{aligned}
\]
respectively. 
Since $\sup_{D(t_0)}|u|^{p-1}<\infty$ by \eqref{eq:bddu}, 
we can apply the comparison principle. 
Therefore, $H_\pm\geq0$ in $D(t_0)$, and so 
for $t_*<t<0$, if $2\lambda \leq r=|x| \leq R(t)$, 
\begin{equation}\label{eq:ucomrR}
	|u(x,t)| \leq 
	2^{\frac{2}{p-1}+\alpha} \delta_\alpha  \left( 
	\lambda^\alpha r^{-\frac{2}{p-1}-\alpha} 
	+ (R(t))^{-\alpha} r^{-\frac{2}{p-1}+\alpha}
	\right). 
\end{equation}

In the rest of this proof, we estimate the derivatives of $u$. 
Let $t_*<t<0$. 
It suffices to consider the case where 
$\{x; 4\lambda \leq |x| \leq R(t)/4\}$ is not empty. 
Fix $4\lambda \leq r=|x|\leq R(t)/4$. 
For $(x',t')\in Q_{r/2}(x,t)$, 
we can check that 
\[
	2\lambda \leq \frac{1}{2} r \leq |x'| \leq \frac{3}{2}r 
	\leq \frac{3}{8} R(t) \leq R(t'). 
\]
Thus, we can apply \eqref{eq:ucomrR} to see that 
\[
\begin{aligned}
	|u(x',t')| 
	&\leq 
	2^{\frac{2}{p-1}+\alpha} \delta_\alpha  \left( 
	\lambda^\alpha |x'|^{-\frac{2}{p-1}-\alpha} 
	+ (R(t'))^{-\alpha} |x'|^{-\frac{2}{p-1}+\alpha}
	\right) \\
	&\leq 
	C' r^{-\frac{2}{p-1}} 
	\left( \lambda^\alpha r^{-\alpha} + (R(t))^{-\alpha} r^\alpha \right) 
	=: C' r^{-\frac{2}{p-1}} C(r,t), 
\end{aligned}
\]
where $C'>0$ depends only on $n$ and $\alpha$. Define
\[
	\tilde u(y,s):= \frac{r^{2/(p-1)}}{C(r,t)} 
	u(x+ r y, t + r^2 s), 
	\quad (y,s)\in Q_{1/2}(0,0). 
\]
Then, $\tilde u$ satisfies $|\tilde u| \leq C'$ and 
\[
	\tilde u_s -\Delta \tilde u = (C(r,t))^{p-1} |\tilde u|^{p-1} \tilde u 
	\quad \mbox{ in }Q_{1/2}(0,0). 
\]
Since $4\lambda \leq r=|x|\leq R(t)/4$ and $\alpha>2$, we have $C(r,t)\leq 1$. 
Therefore, by parabolic regularity, 
there exists $C''>0$ depending only on $n$ and $\alpha$ such that 
$|\nabla \tilde u(0,0)| + |\tilde u_s(0,0)| \leq C''$. 
By scaling back to the original variables, 
\[
	|u(x,t)| + r|\nabla u(x,t)| + r^2 |u_t(x,t)| 
	\leq C r^{-\frac{2}{p-1}} C(r,t), 
\]
where $C>0$ depends only on $n$ and $\alpha$. 
This implies the desired estimate 
for $|x|^2 |\nabla u|^2 + |u|^2 + |x|^4 |u_t|^2$. 
The desired estimate for $|x|^2 |u|^{p+1}$ is reduced to 
that for $|u|^2$, since 
$|x|^2 |u|^{p+1} \leq |x|^2 (Cr^{-2/(p-1)})^{p-1} |u|^2 \leq C |u|^2$ 
by \eqref{eq:epsdeduce}. 
\end{proof}

In what follows, we fix $\eps$ and $\omega$ 
depending only on $n$, $\alpha$ and $A$ such that 
\begin{equation}\label{eq:eppmdef}
	\eps=\frac{\eps_0(n,A,\delta_\alpha)}{20}, \quad 
	0<\omega \leq \frac{1}{8}, \quad 
	\kappa_*^{p+1} |B_\omega(0)| \leq \frac{\eps}{4}, 
\end{equation}
where $\eps$ is as in Lemma \ref{lem:decayneck} 
and $\kappa_*:= (p-1)^{-1/(p-1)}$. 
Let us prove that concentration scales must decrease slowly 
in the sense that they take a long time to halve. 
We remark that the following $u$ is the solution after translation and scaling 
that map $(\tilde x,T)$ to $(0,0)$ 
as stated in the first part of this section.

\begin{proposition}\label{pro:slowdecscale}
Suppose that $\Lambda>0$ for one of the subsequential limits 
in Proposition \ref{pro:tflow}. 
Then there exist $t_{g,k}, t_{0,k}, t_{e,k}\uparrow 0$ 
with $t_{g,k}<t_{0,k}<t_{e,k}<0$ and exists $r_{0,k}\downarrow 0$ 
such that $\lambda(t_{g,k})>0$, $\lambda(t_{g,k})\to0$ as $k\to\infty$ and 
\begin{align}
	&\label{eq:slowdec111}
	\lambda(t_{g,k})/2 < r_{0,k} \leq \lambda(t_{g,k}), 
	\quad P(r_{0,k}, t_{0,k}) \geq \eps, 
	\quad \frac{t_{0,k}-t_{g,k}}{(\lambda(t_{g,k}))^2} \to \infty, \\
	&\label{eq:slowdec222}
	\frac{-t_{e,k}}{\lambda(t_{g,k})^2} \to \infty, \quad 
	\frac{1}{\lambda(t_{g,k})^2} 
	\int_{B_{2\sqrt{ \lambda(t_{g,k}) \sqrt{ -t_{e,k} } }}(0)} 
	|x|^2 |\nabla u(x,t_{e,k})|^2 dx \to 0. 
\end{align}
\end{proposition}

\begin{proof}
We first claim that $\lambda(t)=o(\sqrt{-t})$ as $t\uparrow 0$. 
To obtain a contradiction, suppose that 
there exist $\underline{\omega}>0$ and $t_i\uparrow 0$ such that 
$\lambda(t_i) > \underline{\omega}\sqrt{-t_i}$. 
By \eqref{eq:lamdef}, there exist $s_i$ and $r_i$ such that 
\[
	t_i \leq s_i<0, \quad 
	\underline{\omega} \sqrt{-t_i} 
	<r_i \leq \omega\sqrt{-s_i}, 
	\quad P(r_i,s_i) \geq \eps. 
\]
In particular, 
$\limsup_{i\to\infty} P(r_i,s_i) \geq \eps$.

We will give an upper bound of $\limsup_{i\to\infty} P(r_i,s_i)$. 
By setting $\ell_i:= \sqrt{-s_i}$, we have $\ell_i\to 0$. 
Since $\underline{\omega} < r_i/\ell_i \leq \omega$, 
there exists a subsequence still denoted by $r_i/\ell_i$ 
such that $r_i/\ell_i$ converges to 
$\underline{\omega}\leq \omega_0 \leq \omega$. 
By Proposition \ref{pro:tflow}, 
we can extract a further subsequence such that 
$u_{\ell_i}(y,s)=\ell_i^{2/(p-1)} u(\ell_i y, \ell_i^2 s)$ 
satisfies 
\[
\begin{aligned}
	&|\nabla u_{\ell_i}|^2 dyds \to \Lambda' \delta_0 \otimes ds 
	&&\mbox{ weakly in }\cM(\R^n\times(-\infty,0)), \\
	&|u_{\ell_i}|^{p+1} dyds \to |\uODE|^{p+1} dyds 
	+ \Lambda' \delta_0 \otimes ds 
	&&\mbox{ weakly in }\cM(\R^n\times(-\infty,0)), 
\end{aligned}
\]
for some $\kappa\in \{ 0,\pm \kappa_*\}$ and $\Lambda'\geq0$ 
as $i\to \infty$. 
By the change of variables, 
\[
	P(r_i,s_i) = \left( \frac{r_i}{\ell_i} \right)^{-2} 
	\int_{-1-(r_i/\ell_i)^2}^{-1} 
	\int_{A_{r_i/\ell_i}} 
	( |\nabla u_{\ell_i}(y,s)|^2 
	+ |u_{\ell_i}(y,s)|^{p+1} ) dyds. 
\]

For $0<\theta<1/2$, we take a compact set 
\[
	K_\theta:= \{(y,s);  (1-\theta)\omega_0/2 
	\leq |y| \leq (1+\theta) \omega_0, 
	-1-(1+\theta)^2 \omega_0^2 \leq s \leq -1\}. 
\]
From $A_{r_i/\ell_i}\times [-1-(r_i/\ell_i)^2, -1]\subset K_\theta$, 
$K_\theta \cap \{(y,s); |y|=0\}=\emptyset$ and 
the weak upper semicontinuity for compact sets 
under the above weak convergence properties 
in $\cM(\R^n\times (-\infty,0))$, and from 
$\omega_0\leq \omega$ and the choice of $\omega$, it follows that 
\[
\begin{aligned}
	&\limsup_{i\to\infty} P(r_i,s_i) 
	\leq \omega_0^{-2} \iint_{K_\theta} |\uODE(s)|^{p+1} dyds 
	= \omega_0^{-2} \iint_{K_\theta} (-s)^{-\frac{p+1}{p-1}} 
	|\kappa|^{p+1} dyds  \\
	&\leq 
	|\kappa_*|^{p+1} (1+\theta)^{n+2} 
	|B_{\omega_0}(0)|  
	\leq 
	(1+\theta)^{n+2} |\kappa_*|^{p+1}  |B_\omega(0)|  
	\leq 
	\frac{(1+\theta)^{n+2}}{4} \eps 
	\to \frac{1}{4}\eps
\end{aligned}
\]
as $\theta\to0$. 
This contradicts 
$\limsup_{i\to\infty} P(r_i,s_i) \geq \eps$. 
Hence $\lambda(t)=o(\sqrt{-t})$.

We next claim that $\lambda(t)>0$ for $\tref/2\leq t <0$. 
On the contrary, suppose that $\lambda(t')=0$ 
for some $\tref/2\leq t' <0$. 
Fix $t'<t<0$ and $0<|x|\leq R(t)$. 
We use Lemma \ref{lem:decayneck} with $t_*=t'$
to see that for any constant $0<\lambda'<|x|/2$,  
\[
	|u(x,t)| 
	\leq 
	C(\lambda')^\alpha |x|^{-\frac{2}{p-1}-\alpha} 
	+ C(R(t))^{-\alpha} |x|^{-\frac{2}{p-1}+\alpha} 
	\quad \mbox{ if }2\lambda' \leq |x| \leq R(t). 
\]
Letting $\lambda'\to0$ and recalling $0<|x|\leq R(t)$ yield  
\begin{equation}\label{eq:uRt0dec}
	|u(x,t)| 
	\leq 
	C (R(t))^{-\alpha} |x|^{-\frac{2}{p-1}+\alpha}, 
	\quad 0<|x|\leq R(t),\; t'<t<0. 
\end{equation}

Let  $u_\ell(y,s) = \ell^{2/(p-1)} u(\ell y, \ell^2 s)$ for $\ell>0$. 
We recall from the proof of Lemma \ref{lem:decayneck} that 
$R(t)=(\omega/2)\sqrt{-t}$ for $t\geq t_c$. 
Then, 
\[
	\ell^2 s\geq t_c, \quad 
	R(\ell^2 s)=\frac{\omega\ell}{2} \sqrt{-s}, 
	\quad 
	\ell |y| \leq  R(\ell^2 s)
\]
for $0<|y|\leq \omega/2$, $-2\leq s\leq -1$ and $\ell^2 \leq -t_c/2$. 
These together with \eqref{eq:uRt0dec} 
show that for $0<|y|\leq \omega/2$ and $-2\leq s\leq -1$, 
\[
	|u_\ell(y,s)| 
	\leq 
	C \ell^\frac{2}{p-1} (R(\ell^2 s))^{-\alpha} |\ell y|^{-\frac{2}{p-1}+\alpha}
	\leq 
	C \omega^{-\alpha} 
	|y|^{-\frac{2}{p-1}+\alpha}, 
\]
where $C>0$ depends only on $n$ and $\alpha$. 
Then by $p=p_S$, for $0<\omega'\leq \omega/2$, 
\[
	\int_{-2}^{-1} \int_{B_{\omega'}(0)} 
	|u_\ell|^{p+1} dyds 
	\leq 
	C \left( \frac{\omega'}{\omega} \right)^{\alpha(p+1)}. 
\]
Extracting a subsequence $u_{\ell'}$ 
as in the statement of this proposition guarantees that 
$|u_{\ell'}|^{p+1} dyds \to |\uODE|^{p+1} dyds 
+ \Lambda \delta_0 \otimes ds$ 
weakly in $\cM(\R^n\times(-\infty,0))$
for some $\Lambda>0$. 
Then, from the weak lower semicontinuity for open sets 
under this weak convergence property, it follows that 
\[
	0<\Lambda \leq 
	\liminf_{\ell'\to0} 
	\int_{-2}^{-1} \int_{B_{\omega'}(0)} |u_{\ell'}|^{p+1} dyds 
	\leq 
	C \left( \frac{\omega'}{\omega} \right)^{\alpha(p+1)} 
	\to 0
	\quad \mbox{ as } \omega'\to0, 
\]
a contradiction. 
Hence we obtain $\lambda(t)>0$ for $\tref/2\leq t <0$.

Let $k\geq1$. 
We next prove that for any $\tref/2 \leq t'' <0$, 
there exists $t''\leq t<0$ with $t+k \lambda(t)^2 <0$ 
such that 
$\lambda( t+k\lambda(t)^2 ) > \lambda(t)/2$. 
The following argument is based on a one-dimensional version 
of the doubling lemma \cite[Lemma 5.1]{PQS07a} 
(see also \cite[Remark 5.3 (a)]{PQS07b} and \cite[Lemma 26.11]{QS19}).
To obtain a contradiction, suppose that 
there exists $\tref/2 \leq t'' <0$ such that 
for any $t''\leq t<0$ with $t+k \lambda(t)^2 <0$, 
we have $\lambda( t + k\lambda(t)^2 ) \leq \lambda(t)/2$. 
This means that the concentration scale 
must halve within time $k\lambda(t)^2$.
Since $\lambda(t)^2=o(-t)$ as $t\uparrow 0$, 
we can choose $t''\leq t_0<0$ such that 
$(4k/3)\lambda(t_0)^2 < -t_0$. 
Set $t_{j+1}:=t_j + k\lambda(t_j)^2 (\geq t_j)$. 
Then by the repeated use of the contradiction assumption, 
we see that 
\[
	\lambda(t_j) \leq 2^{-j} \lambda(t_0), 
	\quad 
	t_j \leq t_0 + k\lambda(t_0)^2 \sum_{i=0}^{j-1} 4^{-i} 
	\leq t_0 + \frac{4}{3}k \lambda(t_0)^2 <0. 
\]
These together with 
$\lambda(t_{j+1})\leq \lambda(t_j)$ by \eqref{eq:lamdef} 
show that $t_j$ converges to $t_\infty$ 
with $t_\infty\leq t_0+(4k/3)\lambda(t_0)^2<0$
and that $0\leq \lambda(t_\infty) \leq 2^{-j} \lambda(t_0) \to0$ as $j\to\infty$. 
However, $\lambda(t_\infty)$ must be positive by $t_\infty<0$, 
a contradiction.

Let us choose sequences satisfying \eqref{eq:slowdec111}. 
By the above argument, for each $k\geq1$, 
we can choose $\max\{\tref/2, -1/k\}\leq t_{g,k} <0$ such that 
$t_{g,k}$ is increasing, 
$t_{g,k}+k \lambda(t_{g,k})^2 <0$ 
and 
$\lambda( t_{g,k}+k\lambda(t_{g,k})^2 ) > \lambda(t_{g,k})/2$. 
We note that $\lambda(t_{g,k})>0$ by $t_{g,k}<0$ 
and that $t_{g,k}\uparrow 0$ as $k\to\infty$. 
By \eqref{eq:lamdef} with $t=t_{g,k} + k \lambda(t_{g,k})^2$, 
there exist $r_{0,k}$ and $t_{0,k}$ such that 
$t_{g,k} + k \lambda(t_{g,k})^2 \leq t_{0,k}<0$, 
$\lambda(t_{g,k})/2 < r_{0,k} \leq \omega\sqrt{-t_{0,k}}$ 
and $P(r_{0,k}, t_{0,k})\geq \eps$. 
In particular, $t_{g,k} \leq t_{0,k}$ 
and $(t_{0,k}-t_{g,k})/\lambda(t_{g,k})^2\geq k \to \infty$. 
The fact $t_{g,k} \leq t_{0,k}$ 
together with \eqref{eq:lamdef} for $t=t_{g,k}$ gives 
$r_{0,k} \leq \lambda(t_{g,k})$. 
In addition, \eqref{eq:lamdef} with $t=t_{g,k}$ gives 
$\lambda(t_{g,k}) \leq \omega \sqrt{-t_{g,k}}\to 0$ as $k\to\infty$, 
and so $r_{0,k} \to0$. 
For later use, we also note from \eqref{eq:lamdef} with $t=t_{0,k}$ that 
$r_{0,k} \leq \lambda(t_{0,k})$, 
and so 
$\lambda(t_{g,k})/2 < r_{0,k} \leq \lambda(t_{0,k})$. 
Thus, $\lambda(t)=o(\sqrt{-t})$ implies that 
\begin{equation}\label{eq:lamtstarklim}
	\frac{\lambda(t_{g,k})}{\sqrt{-t_{0,k}}}
	\leq 
	\frac{ 2\lambda(t_{0,k}) }{\sqrt{-t_{0,k}}} 
	\to 0 \quad \mbox{ as }k\to\infty. 
\end{equation}
By summarizing this paragraph, we obtain \eqref{eq:slowdec111}. 

Finally, we consider \eqref{eq:slowdec222}. 
For each $m=1,2,\ldots$, 
we will choose integers 
$k_1<k_2<\cdots<k_m\to\infty$ as $m\to\infty$ appropriately. 
For $m\geq 1$ and for all sufficiently large $k$ 
such that $-(m+1) \lambda(t_{g,k})^2>\tref$, define 
\[
\begin{aligned}
	&\tilde u_k(y,s):= \lambda(t_{g,k})^\frac{2}{p-1} 
	u( \lambda(t_{g,k}) y, \lambda(t_{g,k})^2 s), \\
	&I_{m,k}:= \int_{-(m+1)}^{-m} \int_{B_{2(m+1)^{1/4}}(0)}  
	|y|^2 |\nabla \tilde u_k(y,s)|^2 dyds. 
\end{aligned}
\]
Then, for each $m$, we see that $I_{m,k}\to0$ as $k\to\infty$. 
Indeed, for any subsequence of $\lambda(t_{g,k})$, 
by Proposition \ref{pro:tflow}, 
there exists a subsequence $\lambda(t_{g,k'})$ 
such that 
$|\nabla \tilde u_{k'}|^2 dyds\to \Lambda'' \delta_0 \otimes ds$ 
weakly in $\cM(\R^n\times(-\infty,0))$ 
for some $\Lambda''\geq0$. 
Thus, the weight $|y|^2$ guarantees that 
$I_{m,k'}\to 0$ as $k'\to\infty$. 
Since the limit $0$ is independent of the choice of subsequence, 
we obtain $I_{m,k}\to0$ along the original sequence.

Taking \eqref{eq:lamtstarklim} and $I_{m,k}\to0$ as $k\to\infty$ 
into account, we choose 
$k_1<k_2<\cdots<k_m\to\infty$ as $m\to\infty$ 
such that 
\[
	I_{m,k_m} \leq \frac{1}{m}, \quad 
	t_{0,k_m} < - (m+1) \lambda(t_{g,k_m})^2. 
\]
By the pigeonhole principle, 
there exists $-(m+1) \leq s_m \leq -m$ such that 
\begin{equation}\label{eq:pigeonytilukm}
	\int_{B_{2(m+1)^{1/4}}(0)}  
	|y|^2 |\nabla \tilde u_{k_m}(y,s_m)|^2 dy \leq \frac{1}{m}. 
\end{equation}
Set $t_{e,k_m}:=\lambda(t_{g,k_m})^2 s_m$ for $m\geq1$. 
Then by $t_{e,k_m} <0$ and $-(m+1) \leq s_m\leq -m$, 
\[
\begin{aligned}
	&t_{0,k_m} < - (m+1) \lambda(t_{g,k_m})^2 
	= - (m+1) \frac{t_{e,k_m}}{s_m}
	\leq t_{e,k_m}, \\
	&\frac{-t_{e,k_m}}{\lambda(t_{g,k_m})^2}
	= -s_m \geq m \to \infty 
	\quad \mbox{ as }m\to\infty. 
\end{aligned}
\]
The change of variables with $p=p_S$, 
$(-s_m)^{1/4}\leq (m+1)^{1/4}$ and \eqref{eq:pigeonytilukm} yields 
\[
\begin{aligned}
	&\frac{1}{\lambda(t_{g,k_m})^2} 
	\int_{B_{2\sqrt{ \lambda(t_{g,k_m}) \sqrt{ -t_{e,k_m} } }} (0)} 
	|x|^2 |\nabla u(x,t_{e,k_m})|^2 dx \\
	&= 
	\int_{B_{2(-s_m)^{1/4}} (0)} 
	|y|^2 |\nabla \tilde u_{k_m}(y,s_m)|^2 dy
	\leq \frac{1}{m} \to 0 \quad \mbox{ as }m\to\infty. 
\end{aligned}
\]
Hence \eqref{eq:slowdec222} holds. 
Since $t_{g,k_m}<t_{0,k_m}<t_{e,k_m}<0$, $t_{g,k_m}\to 0$ 
and $r_{0,k_m}\to 0$ as $m\to \infty$, 
by further passing to a subsequence, one may  
relabel $k_m$ as $k$, and this completes the proof. 
\end{proof}

\section{Exclusion of atomic defects via moment estimates}\label{sec:mom}
In this section, we exclude atomic defects in Proposition \ref{pro:tflow} 
based on the contradiction assumption $\Lambda>0$. 
Let $n\geq7$, $p=p_S$ and $u\in C^{2,1}(\R^n\times(0,T))$ 
be a solution of \eqref{eq:fujita} satisfying \eqref{eq:bddu}.

\begin{proposition}\label{pro:exatom}
For any $\tilde x\in\R^n$ and 
any subsequential limit in Proposition \ref{pro:tflow}, 
there are no atomic defects, that is, $\Lambda=0$. 
\end{proposition}

Before proceeding with the proof, 
we summarize the setting 
and give several neck estimates. 
Fix $\tilde x\in\R^n$. 
By translation and scaling, 
we may assume that $(\tilde x,T)=(0,0)$.  
We note from Remark \ref{rem:Ainv} 
that the constant $A$ in \eqref{eq:Adef} 
is invariant under the scaling. 
To obtain a contradiction, 
suppose that the following holds: 
\[
	\mbox{There exists a subsequential limit in Proposition \ref{pro:tflow} 
	such that $\Lambda>0$.}
\]
Fix $2<\alpha<2/(p-1)$ as in \eqref{eq:adefp1} and 
$c_\alpha$ as in Lemma \ref{lem:decayneck}. 
Let $\eps$ and $\omega$ be as in \eqref{eq:eppmdef}. 
As in Proposition \ref{pro:slowdecscale}, 
we choose sequences 
$t_{g,k}<t_{0,k}<t_{e,k}<0$ 
which converge to $0$ 
and $r_{0,k}>0$ which also converges to $0$. 
Let $K> 16$. We can apply Lemma \ref{lem:locdissi} 
to $\tilde x=0$, $T=0$, 
$t_g=t_{g,k}$, $t_e=t_{e,k}$ and 
$r=2K\lambda(t_{g,k})$, 
since $(2K \lambda(t_{g,k}) )^2/(-t_{e,k})\to 0$ by \eqref{eq:slowdec222}. 
Then, we obtain the vanishing of the local dissipation 
\begin{equation}\label{eq:locdisvanish}
	\int_{t_{g,k}}^{t_{e,k}} \int_{B_{2K\lambda(t_{g,k})}(0)} 
	|u_t|^2 dxdt \to 0 
	\quad \mbox{ as }k\to\infty. 
\end{equation}
This will be used to derive a contradiction 
in the final part of this section. 
In what follows, we work with $k$ sufficiently large 
for $K$ fixed.

Let $R(t)= \min\{ c_\alpha\sqrt{t-t_{g,k}}, (\omega/2)\sqrt{-t}\}$ 
be as in Lemma \ref{lem:decayneck} with $t_*=t_{g,k}$. 
Then, $t_{0,k}-r_{0,k}^2 \geq t_{0,k}-\lambda(t_{g,k})^2$ 
by \eqref{eq:slowdec111}, 
and so by \eqref{eq:slowdec111} and \eqref{eq:slowdec222}, 
\begin{equation}\label{eq:Rlamratio}
	\inf_{t_{0,k}-r_{0,k}^2 \leq t \leq t_{e,k}} \frac{R(t)}{\lambda(t_{g,k})} 
	\geq 
	\min\left\{ 
	c_\alpha\sqrt{ \frac{t_{0,k}-t_{g,k}}{\lambda(t_{g,k})^2} -1 }, 
	\frac{\omega}{2} \sqrt{ \frac{-t_{e,k}}{\lambda(t_{g,k})^2} }
	\right\}
	\to \infty
\end{equation}
as $k\to\infty$. 
Thus, for all sufficiently large $k$, 
we can use neck estimates in Lemma \ref{lem:decayneck} 
with $t_*=t_{g,k}$ and $\lambda=\lambda(t_{g,k})$
for any $t_{0,k}-r_{0,k}^2 \leq t \leq t_{e,k}$.

Let us prepare cut-off functions. 
Fix $\phi_1\in C_0^\infty(\R^n)$ 
such that $\phi_1$ is radially symmetric, 
$0\leq \phi_1\leq 1$, 
$\phi_1(x)=1$ for $|x|<1$ 
and $\phi_1(x)=0$ for $|x|\geq2$. 
For $t_{0,k}-r_{0,k}^2 \leq t\leq t_{e,k}$, 
we write $r_c(t):=\sqrt{\lambda(t_{g,k}) R(t)}$ and define 
\begin{equation}\label{eq:phipsidef}
	\phi(x,t):= 
	\phi_1\left( \frac{x}{r_c(t)} \right), 
	\quad 
	\psi(x,t):= \phi(x,t) - 
	\phi_1\left( \frac{x}{K\lambda(t_{g,k})} \right). 
\end{equation}
We observe from \eqref{eq:slowdec111} and \eqref{eq:Rlamratio}
that for $t_{0,k}-r_{0,k}^2 \leq t\leq t_{e,k}$, 
\[
	r_{0,k} \leq \lambda(t_{g,k}) 
	< K\lambda(t_{g,k}) < 2 K \lambda(t_{g,k}) 
	< r_c(t)
	< 2 r_c(t)
	< \frac{R(t)}{4}. 
\]
In particular, $0\leq \psi(\cdot,t) \leq 1$ in $\R^n$ and 
\begin{equation}\label{eq:supppsi}
	\supp \psi(\cdot,t) 
	\subset \left\{x;  K\lambda(t_{g,k}) 
	\leq |x| \leq 2 r_c(t) \right\}. 
\end{equation}

For $K\lambda(t_{g,k}) \leq |x| \leq 2 r_c(t)$, 
we can also use neck estimates in Lemma \ref{lem:decayneck} 
with $t_*=t_{g,k}$ and $\lambda=\lambda(t_{g,k})$, 
since $4\lambda(t_{g,k}) \leq |x| \leq R(t)/4$. 
For later use, by Lemma \ref{lem:decayneck} and \eqref{eq:Rlamratio}, 
we estimate the potential term of 
$(u_t)_t-\Delta(u_t) =p|u|^{p-1} u_t$ as 
\[
\begin{aligned}
	p|u|^{p-1} 
	&\leq 
	C \left( \lambda(t_{g,k})^\alpha |x|^{-\frac{2}{p-1}-\alpha} 
	+ (R(t))^{-\alpha} |x|^{-\frac{2}{p-1}+\alpha} \right)^{p-1}  \\
	&\leq  
	C |x|^{-2} \left( K^{-\alpha}  
	+ \left( \frac{\lambda(t_{g,k})}{R(t)} \right)^\frac{\alpha}{2} \right)^{p-1} 
	\leq C |x|^{-2} K^{-\alpha(p-1)} 
\end{aligned}
\]
for $K\lambda(t_{g,k}) \leq |x| \leq 2 r_c(t)$ 
and $t_{0,k}-r_{0,k}^2 \leq t \leq t_{e,k}$, 
where $C>0$ depends only on $n$ and $\alpha$. 
Then there exists $K_0\geq 16$ depending only on $n$ and $\alpha$ 
such that 
\begin{equation}\label{eq:utpote}
	p|u|^{p-1} 
	\leq  
	\frac{(n+2)(n-6)}{8} |x|^{-2} 
\end{equation}
for $K\geq K_0$, $K\lambda(t_{g,k}) \leq |x| \leq 2 r_c(t)$ 
and $t_{0,k}-r_{0,k}^2 \leq t \leq t_{e,k}$. 
This guarantees the smallness of the potential. 
Up to the final part of this section, 
we work with $k$ sufficiently large for $K> K_0$ fixed. 
Moreover, by Lemma \ref{lem:decayneck}, $p=p_S$, 
$\alpha>2 \, (>1)$ in \eqref{eq:adefp1} 
and \eqref{eq:Rlamratio}, 
we see that for $t_{0,k}-r_{0,k}^2 \leq t \leq t_{e,k}$, 
\begin{equation}\label{eq:neck111}
\begin{aligned}
	&\int_{K\lambda(t_{g,k}) \leq |x| \leq 2 r_c(t)} 
	( |u|^2 + |x|^4 |u_t|^2 ) dx  \\
	&\leq 
	C \lambda(t_{g,k})^2 K^{2-2\alpha} 
	+ C \lambda(t_{g,k})^2 \left( \frac{R(t)}{\lambda(t_{g,k})} 
	\right)^{1-\alpha}
	\leq C \lambda(t_{g,k})^2 K^{2-2\alpha}. 
\end{aligned}
\end{equation}

In the transition layer $\Omega_t:=\{x; r_c(t) \leq |x| \leq 2r_c(t) \}$ 
for $\phi$, we can again use Lemma \ref{lem:decayneck}, 
since $\Omega_t \subset \left\{x;  K\lambda(t_{g,k}) 
\leq |x| \leq 2 r_c(t) \right\}$. 
Then, for $t_{0,k}-r_{0,k}^2 \leq t \leq t_{e,k}$, 
\begin{equation}\label{eq:neck222}
\begin{aligned}
	&r_c(t)^{-2} \int_{\Omega_t} (  |x|^2 |\nabla u|^2 
	+ |x|^2  |u|^{p+1} + |u|^2 + |x|^4 |u_t|^2)  dx \\
	&\leq \frac{C}{r_c^2} 
	\int_{\Omega_t} 
	\left( \lambda(t_{g,k})^{2\alpha} |x|^{-\frac{4}{p-1}-2\alpha} 
	+ C (R(t))^{-2\alpha} |x|^{-\frac{4}{p-1}+2\alpha} \right)  dx \\
	&\leq 
	C  \lambda(t_{g,k})^{2\alpha} r_c(t)^{-2\alpha} 
	+ C (R(t))^{-2\alpha} r_c(t)^{2\alpha} 
	= C  \left( \frac{\lambda(t_{g,k})}{R(t)} \right)^\alpha. 
\end{aligned}
\end{equation}

We also prepare estimates on the derivatives of $\phi$. 
We note that $\supp \nabla \phi(\cdot,t)$ and 
$\supp \Delta \phi(\cdot,t)$
are contained in $\Omega_t$ 
for $t_{0,k}-r_{0,k}^2 \leq t\leq t_{e,k}$. Thus, 
\begin{equation}\label{eq:nabphi}
	|\nabla \phi(x,t)| \leq \frac{C}{r_c(t)} 
	\chi_{\Omega_t}(x), 
	\quad 
	|\Delta \phi(x,t)| \leq \frac{C}{r_c(t)^2} 
	\chi_{\Omega_t}(x), 
\end{equation}
where $\chi_{\Omega_t}$ is the characteristic function 
on $\Omega_t$. 
Throughout this section, 
$C>0$ depends at most on $n$, $\alpha$, $A$ and the fixed $\phi_1$. 
By the proof of Lemma \ref{lem:decayneck}, 
$R(t)$ is smooth 
except for $t=t_c$. Then, 
\begin{equation}\label{eq:phit}
\begin{aligned}
	|\phi_t(x,t)| &= \left| 
	- \frac{(x\cdot \nabla \phi_1) R'}{2R r_c(t)} \right| 
	\leq 
	\frac{C|x|}{Rr_c(t)} \chi_{\Omega_t}(x)
	\times \left\{ 
	\begin{aligned}
	&\frac{c_\alpha^2}{2R}  &&(t<t_c) \\
	&\frac{\omega^2}{8R}  &&(t>t_c)
	\end{aligned}
	\right. \\
	&\leq 
	\frac{C}{R^2}\chi_{\Omega_t}(x)
	\leq 
	\frac{C}{ r_c(t)^2 }  \chi_{\Omega_t}(x)
	\quad \mbox{ for }t\neq t_c. 
\end{aligned}
\end{equation}
Since $\omega$ in \eqref{eq:eppmdef} depends on $A$, 
the above $C>0$ depends only on  $n$, $\alpha$, $A$ and $\phi_1$.

We enter the main body of the proof. 
As a quantity to be related to the local dissipation, 
we introduce a local moment. 
By using $\phi$, we define 
\begin{equation}\label{eq:defMphi}
	\cM_\phi(t):= 
	\int_{\R^n} \left( \frac{|x|^2}{4} |\nabla u(x,t)|^2 
	- \frac{|x|^2 |u(x,t)|^{p+1}}{2(p+1)} 
	-\frac{|u(x,t)|^2}{p-1} \right) \phi(x,t) dx, 
\end{equation}
where $\cM_\phi$ is well defined by 
\eqref{eq:bddu} and parabolic regularity. 
We note that the use of $|x|^2$-weighted energy 
is in the same spirit as Waldron \cite[(2.12), Subsection 2.1]{Wa19}. 
For $t\neq t_c$, by replacing $\phi$ with $\phi_t$, 
we also define $\cM_{\phi_t}$. 
Then, we give the following 
quasi-monotonicity property of $\cM_\phi$.

\begin{lemma}\label{lem:quasimono}
By abbreviating $\int(\cdots)=\int_{\R^n}(\cdots) dx$, for $t\neq t_c$, 
\[
\begin{aligned}
	\frac{d\cM_\phi}{dt} (t) 
	&= -\frac{1}{2} \int |x|^2 |u_t|^2 \phi 
	+ \int \left( \frac{2}{p-1} u 
	+ x\cdot \nabla u \right) \nabla \phi \cdot \nabla u \\
	&\quad 
	- \int \left( \frac{|\nabla u|^2}{2} -\frac{|u|^{p+1}}{p+1} 
	\right) x\cdot \nabla \phi 
	- \frac{1}{2} \int |x|^2 u_t \nabla \phi \cdot \nabla u 
	+ \cM_{\phi_t}(t). 
\end{aligned}
\]
\end{lemma}

\begin{proof}
Testing \eqref{eq:fujita} by $(1/2) |x|^2 u_t \phi$ and $(2/(p-1)) u\phi$, 
and then combining the resultant identities, 
we find that 
\[
\begin{aligned}
	\frac{d\cM_\phi}{dt} (t) 
	&= -\frac{1}{2} \int |x|^2 |u_t|^2 \phi 
	+ \frac{2}{p-1} \int u \nabla \phi \cdot \nabla u 
	-\frac{1}{2}\int |x|^2 u_t \nabla \phi \cdot \nabla u
	+ \cM_{\phi_t}(t) \\
	&\quad 
	+\frac{2}{p-1} \int |\nabla u|^2 \phi 
	- \frac{2}{p-1} \int |u|^{p+1}  \phi 
	-\int u_t \phi x\cdot \nabla u. 
\end{aligned}
\]
We also test \eqref{eq:fujita} by $-(x\cdot \nabla u)\phi$. 
Integrating by parts, using $\nabla (x\cdot \nabla u)\cdot \nabla u
= |\nabla u|^2 + (x/2) \cdot \nabla (|\nabla u|^2)$, 
and then integrating by parts again, we have 
\[
\begin{aligned}
	-\int u_t \phi x\cdot \nabla u
	&=\int (x\cdot \nabla u) \nabla \phi \cdot \nabla u
	-\int \left( \frac{|\nabla u|^2}{2} - \frac{|u|^{p+1}}{p+1} \right) 
	x\cdot \nabla \phi \\
	&\quad 
	-\frac{n-2}{2} \int |\nabla u|^2 \phi 
	+\frac{n}{p+1} \int |u|^{p+1} \phi. 
\end{aligned}
\]
Since $2/(p-1)=(n-2)/2=n/(p+1)$ by $p=p_S$, 
the desired identity follows. 
\end{proof}

By using Lemma \ref{lem:quasimono}, 
we give an upper bound of $\cM_\phi$. 
Let $I_k:=[t_{0,k} - r_{0,k}^2, t_{0,k}]$, 
where $t_{0,k}$ and $r_{0,k}$ are sequences 
as chosen in Proposition \ref{pro:slowdecscale}. 

\begin{lemma}\label{lem:uppercM}
There exists $C>0$ depending only on $n$, $\alpha$, $A$ and $\phi_1$ such that 
\[
\begin{aligned}
	\cM_\phi(s) &\leq  
	C\int_{B_{ 2\sqrt{\lambda_k \sqrt{-t_{e,k}}} }(0)} 
	|x|^2 |\nabla u(x,t_{e,k})|^2 dx 
	+ CK^2 \lambda_k^2 \int_{t_{g,k}}^{t_{e,k}}
	\int_{B_{2 K\lambda_k}(0)} |u_t|^2 dx dt \\
	&\quad 
	+ C \lambda_k^2 K^{2-2\alpha} 
	+ C \lambda_k^2 
	\left( \frac{t_{0,k} - t_{g,k}}{\lambda_k^2} -1 \right)^{-\frac{\alpha-2}{2}}
	+ 
	C \lambda_k^2 
	\left( \frac{-t_{e,k}}{\lambda_k^2} \right)^{-\frac{\alpha-2}{2}}
\end{aligned}
\]
for $s\in I_k=[t_{0,k} - r_{0,k}^2, t_{0,k}]$, 
where $\lambda_k:= \lambda(t_{g,k})$. 
\end{lemma}

\begin{proof}
To give an upper bound of $\cM_\phi$, 
we estimate the remainder terms in Lemma \ref{lem:quasimono}. 
Let $t\neq t_c$
(see just above \eqref{eq:phit} for the role of $t_c$). 
From \eqref{eq:nabphi}, \eqref{eq:phit}, Young's inequality and 
$r_c(t) \leq |x| \leq 2r_c(t)$ for $x\in \Omega_t$, it follows that 
\[
\begin{aligned}
	&-\frac{d\cM_\phi}{dt} (t) 
	\leq \frac{1}{2} \int |x|^2 |u_t|^2 \phi 
	+ \frac{C}{r_c(t)} 
	\int \left( |x|^{-1} |u|^2 + |x| |\nabla u|^2  \right) \chi_{\Omega_t}(x)\\
	&\quad 
	+ \frac{C}{r_c(t)}  
	\int ( |\nabla u|^2 + |u|^{p+1} ) |x| \chi_{\Omega_t}(x)
	+ \frac{C}{r_c(t)}  
	\int (|x|^3 |u_t|^2 + |x| |\nabla u|^2) \chi_{\Omega_t}(x) \\
	&\quad
	+ \frac{C}{r_c(t)^2} \int ( |x|^2|\nabla u|^2 
	+ |x|^2  |u|^{p+1} 
	+ |u|^2 ) \chi_{\Omega_t}(x)  \\
	&\leq \frac{1}{2} \int |x|^2 |u_t|^2 \phi 
	+ \frac{C}{r_c(t)^2} 
	\int_{\Omega_t} (  |x|^2 |\nabla u|^2 
	+ |x|^2  |u|^{p+1} + |u|^2 + |x|^4 |u_t|^2) dx. 
\end{aligned}
\]
By $\phi(x,t) = \psi(x,t) + \phi_1( x/( K\lambda_k ) )$ 
with $\phi_1(x)=0$ for $|x|\geq2$ 
and by \eqref{eq:neck222}, 
\begin{equation}\label{eq:forupperM}
	-\frac{d\cM_\phi}{dt} (t) 
	\leq 
	\frac{1}{2} \int |x|^2 |u_t|^2 \psi 
	+ C K^2 \lambda_k^2 
	\int_{B_{2K\lambda_k}(0)} |u_t|^2 
	+ C  \left( \frac{\lambda_k}{R(t)} \right)^\alpha. 
\end{equation}

We will show another differential inequality 
\begin{equation}\label{eq:concHardy}
\begin{aligned}
	&\frac{1}{2} \frac{d}{dt} \int |x|^4 |u_t|^2 \psi 
	+ \frac{(n+2)(n-6)}{8} \int |x|^2 |u_t|^2 \psi  \\
	&\leq
	CK^2 \lambda_k^2 \int_{B_{2 K\lambda_k}(0)} |u_t|^2  
	+C  \left( \frac{\lambda_k}{R(t)} \right)^\alpha
	\quad \mbox{ for }t\neq t_c. 
\end{aligned}
\end{equation}
Testing $(u_t)_t-\Delta(u_t) =p|u|^{p-1} u_t$ by $|x|^4 u_t \psi$, we have 
\[
\begin{aligned}
	\frac{1}{2} \frac{d}{dt} \int |x|^4 |u_t|^2 \psi
	&= - \int |x|^4 |\nabla u_t |^2 \psi 
	+2(n+2) \int |x|^2 |u_t|^2 \psi 
	+ p\int |x|^4 |u|^{p-1} |u_t|^2 \psi \\
	&\quad 
	+4 \int |x|^2 |u_t|^2 x\cdot \nabla \psi 
	+\frac{1}{2} \int |x|^4 |u_t|^2 ( \Delta \psi +\psi_t ). 
\end{aligned}
\]
Based on the method of completing the square 
for the weighted Hardy inequality 
with the optimal constant 
(see \cite[Subsection A.2]{BBDGV09} for instance), 
we compute from integration by parts and 
$\nabla \cdot (|x|^2 x)=(n+2)|x|^2$ that for any $\beta\in \R$, 
\begin{equation}\label{eq:weiHardy}
\begin{aligned}
	0&\leq 
	\int |x|^4 \left| \nabla u_t + \beta \frac{x}{|x|^2} u_t 
	\right|^2  \psi  \\
	&= \int |x|^4 |\nabla u_t|^2 \psi 
	+ \left( \beta^2 - (n+2)\beta \right) \int |x|^2 |u_t|^2 \psi
	- \beta \int |x|^2 |u_t|^2 x\cdot \nabla\psi. 
\end{aligned}
\end{equation}
By setting $X(\beta):= \beta^2 - (n+2)\beta + 2(n+2)$, we see that 
\[
\begin{aligned}
	&\frac{1}{2} \frac{d}{dt} \int |x|^4 |u_t|^2 \psi
	= 
	- \int |x|^4 \left| \nabla u_t + \beta \frac{x}{|x|^2} u_t 
	\right|^2  \psi 
	+ X(\beta) \int |x|^2 |u_t|^2 \psi \\
	&+ p\int |x|^4 |u|^{p-1} |u_t|^2 \psi 
	+(4-\beta) \int |x|^2 |u_t|^2 x\cdot \nabla \psi 
	+\frac{1}{2} \int |x|^4 |u_t|^2 ( \Delta \psi +\psi_t ). 
\end{aligned}
\]
To optimize the coefficient $X(\beta)$, 
we take $\beta=(n+2)/2$. Then, 
\begin{equation}\label{eq:-x4nabutmid}
\begin{aligned}
	\frac{1}{2} \frac{d}{dt} \int |x|^4 |u_t|^2 \psi
	&= 
	- \int |x|^4 \left| \nabla u_t + \frac{n+2}{2} \frac{x}{|x|^2} u_t 
	\right|^2  \psi \\
	&\quad - \frac{(n+2)(n-6)}{4} 
	\int |x|^2 |u_t|^2 \psi 
	+ p\int |x|^4 |u|^{p-1} |u_t|^2 \psi \\
	&\quad -\frac{n-6}{2} \int |x|^2 |u_t|^2 x\cdot \nabla \psi 
	+\frac{1}{2} \int |x|^4 |u_t|^2 ( \Delta \psi +\psi_t ). 
\end{aligned}
\end{equation}
This together with \eqref{eq:utpote} and 
the definition of $\psi$ in \eqref{eq:phipsidef} yields 
\[
	\frac{1}{2} \frac{d}{dt} \int |x|^4 |u_t|^2 \psi
	\leq - \frac{(n+2)(n-6)}{8} 
	\int |x|^2 |u_t|^2 \psi + \cR(t) 
\]
for $t\neq t_c$, where $\cR$ is given by 
\[
\begin{aligned}
	\cR(t)
	&:= 
	-\frac{n-6}{2} \int |x|^2 |u_t|^2 x \cdot 
	\left( \nabla \phi 
	- \nabla \left( \phi_1\left( \frac{x}{K\lambda_k} 
	\right) \right) \right)\\
	&\quad 
	+\frac{1}{2} \int |x|^4 |u_t|^2 
	\left( \Delta \phi 
	- \Delta \left( \phi_1\left( \frac{x}{K\lambda_k} 
	\right) \right) \right)
	+\frac{1}{2} \int |x|^4 |u_t|^2 \phi_t. 
\end{aligned}
\]

Let us estimate $\cR$. 
We note that 
the support of derivatives of $\phi(x,t)$ is contained in 
$\Omega_t=\{x; r_c(t) \leq |x| \leq 2r_c(t) \}$ 
and the one for $\phi_1(x/(K\lambda_k))$ 
is contained in 
$\tilde \Omega_t:=\{x; K\lambda_k \leq |x| \leq 2 K\lambda_k \}$. 
Moreover, $\Omega_t \cap \tilde \Omega_t = \emptyset$. 
Then by \eqref{eq:nabphi} and \eqref{eq:phit}, 
and then by $r_c(t)\leq |x|$ for $x\in \Omega_t$  
and \eqref{eq:neck222}, 
\[
\begin{aligned}
	|\cR|
	&\leq 
	\frac{C}{r_c}\int_{\Omega_t} |x|^3 |u_t|^2 
	+ 
	CK^2 \lambda_k^2 \int_{\tilde \Omega_t} |u_t|^2  
	+\frac{C}{r_c^2} \int_{\Omega_t} |x|^4 |u_t|^2 \\
	&\leq 
	CK^2 \lambda_k^2 \int_{B_{2 K\lambda_k}(0)} |u_t|^2  
	+\frac{C}{r_c^2} \int_{\Omega_t} 
	|x|^4 |u_t|^2  \\
	&\leq 
	CK^2 \lambda_k^2 \int_{B_{2 K\lambda_k}(0)} |u_t|^2  
	+C  \left( \frac{\lambda_k}{R(t)} \right)^\alpha 
	\quad \mbox{ for }t\neq t_c, 
\end{aligned}
\]
where we recall that, 
throughout this section, 
$C>0$ depends at most on $n$, $\alpha$, $A$ and $\phi_1$. 
Hence we obtain the desired differential inequality \eqref{eq:concHardy}.

The differential inequality \eqref{eq:concHardy} 
together with \eqref{eq:forupperM} yields 
for $t\neq t_c$, 
\[
\begin{aligned}
	-\frac{d}{dt} \left( \cM_\phi(t)  
	- \gamma_n \int_{\R^n} |x|^4 |u_t|^2 \psi dx\right) 
	\leq 
	CK^2 \lambda_k^2 \int_{B_{2 K\lambda_k}(0)} |u_t|^2 dx 
	+ C  \left( \frac{\lambda_k}{R(t)} \right)^\alpha, 
\end{aligned}
\]
where $\gamma_n:=2/( (n+2)(n-6) )$. 
We note that $t_{0,k}< t_{e,k}$. 
For $s\in I_k=[t_{0,k} - r_{0,k}^2, t_{0,k}]$, 
by integrating the above differential inequality 
over $s \leq t \leq t_{e,k}$ 
and by neglecting the harmless term 
$\gamma_n \int_{\R^n} |x|^4 |u_t(\cdot,t_{e,k})|^2 \psi(\cdot,t_{e,k}) dx \geq0$, 
\begin{equation}\label{eq:Mphispre}
\begin{aligned}
	\cM_\phi(s) &\leq  
	\gamma_n \int_{\R^n} |x|^4 |u_t(\cdot,s)|^2 \psi(\cdot,s) dx 
	+\cM_\phi(t_{e,k})  \\
	&\quad 
	+ CK^2 \lambda_k^2 \int_s^{t_{e,k}}\int_{B_{2 K\lambda_k}(0)} |u_t|^2 dx dt
	+ C \int_s^{t_{e,k}} \left( \frac{\lambda_k}{R(t)} \right)^\alpha dt 
\end{aligned}
\end{equation}
for $s\in I_k$, 
where this inequality also holds even in the case $t_c\in [s,t_{e,k}]$, 
since $\phi$ and $\psi$ are continuous at $t=t_c$.

For the first term on the right-hand side of \eqref{eq:Mphispre}, 
by \eqref{eq:supppsi} and \eqref{eq:neck111}, 
\[
	\gamma_n \int |x|^4 |u_t(\cdot,s)|^2 \psi(\cdot,s) 
	\leq C \lambda_k^2 K^{2-2\alpha} 
	\quad \mbox{ for } s\in I_k. 
\]
As for the second term, 
by the definition of $\cM_\phi$ in \eqref{eq:defMphi},  
\[
	\cM_\phi(t_{e,k}) \leq 
	\int \frac{|x|^2}{4} |\nabla u(x,t_{e,k})|^2 \phi(x,t_{e,k}) 
	\leq 
	C\int_{B_{2r_c(t_{e,k})}(0)} 
	|x|^2 |\nabla u(x,t_{e,k})|^2. 
\]
By $R(t_{e,k})= \min\{ c_\alpha\sqrt{t_{e,k}-t_{g,k}}, (\omega/2)\sqrt{-t_{e,k}}\}$
with $0<\omega \leq 1/8$ (see \eqref{eq:eppmdef}), 
we have 
$r_c(t_{e,k})^2 = \lambda_k R(t_{e,k})
\leq \lambda_k \sqrt{-t_{e,k}}$, and so 
\[
	\cM_\phi(t_{e,k}) \leq 
	C\int_{B_{ 2\sqrt{\lambda_k \sqrt{-t_{e,k}}} }(0)} 
	|x|^2 |\nabla u(x,t_{e,k})|^2. 
\]
The third term can be handled by the fact from \eqref{eq:slowdec111} 
that 
\begin{equation}\label{eq:sorder}
	s\geq t_{0,k}-r_{0,k}^2\geq t_{0,k}-\lambda_k^2 \geq t_{g,k}
	\quad \mbox{ for }s\in I_k. 
\end{equation}
As for the fourth term, 
from the change of variables, it follows that 
\[
\begin{aligned}
	&\int_s^{t_{e,k}} \left( \frac{\lambda_k}{R(t)} \right)^\alpha dt 
	\leq 
	\frac{\lambda_k^2}{(c_\alpha)^\alpha} 
	\int_{\frac{t_{0,k} - r_{0,k}^2 - t_{g,k}}{\lambda_k^2}}^\infty 
	\tau^{-\frac{\alpha}{2}} d\tau
	+ 
	\frac{2^\alpha \lambda_k^2}{\omega^\alpha} 
	\int_\frac{-t_{e,k}}{\lambda_k^2}^\infty 
	\tau^{-\frac{\alpha}{2}} d\tau \\
	&\leq 
	C \lambda_k^2 
	\left( \frac{t_{0,k} - t_{g,k}}{\lambda_k^2} -1 \right)^{-\frac{\alpha-2}{2}}
	+ 
	C \lambda_k^2 
	\left( \frac{-t_{e,k}}{\lambda_k^2} \right)^{-\frac{\alpha-2}{2}} 
	\quad \mbox{ for }s\in I_k. 
\end{aligned}
\]
Therefore, the right-hand side of \eqref{eq:Mphispre} 
can be estimated as desired. 
\end{proof}

To give a lower bound of $\cM_\phi$, 
we prepare a moment identity.

\begin{lemma}\label{lem:momid}
By abbreviating $\int(\cdots)=\int_{\R^n}(\cdots) dx$, 
\[
\begin{aligned}
	\cM_\phi(t) &= \frac{1}{4n} \int |x|^2 (|\nabla u|^2 + |u|^{p+1}) \phi 
	+\frac{1}{4} \int |u|^2 \phi  \\
	&\quad 
	-\frac{n-1}{4n} \int |x|^2 u u_t \phi 
	+\frac{n-1}{8n} \int |u|^2(4x\cdot \nabla \phi + |x|^2 \Delta \phi). 
\end{aligned}
\]
\end{lemma}

\begin{proof}
From testing $u_t=\Delta u + |u|^{p-1} u$ by $|x|^2 u \phi$, 
using $u\nabla u=\nabla (|u|^2)/2$ 
and rearranging the order of terms, it follows that 
\[
	0 = 
	\int |x|^2 (|u|^{p+1} - |\nabla u|^2) \phi 
	+ n \int |u|^2 \phi
	- \int |x|^2 u u_t \phi
	+\frac{1}{2}\int |u|^2 
	(4x\cdot \nabla \phi+|x|^2 \Delta \phi).
\]
We multiply this identity by $(n-1)/(4n)$, 
and then we recall the definition of $\cM_\phi(t)$ 
(see \eqref{eq:defMphi}), that is, 
\[
	\cM_\phi(t)= 
	\frac{1}{4} \int |x|^2 |\nabla u|^2 \phi
	- \frac{1}{2(p+1)}\int |x|^2 |u|^{p+1} \phi
	- \frac{1}{p-1} \int |u|^2 \phi. 
\]
Then, adding these equalities with $p=p_S$ shows the lemma. 
\end{proof}

By Lemma \ref{lem:momid}, we have the following lower bound of $\cM_\phi$.

\begin{lemma}\label{lem:lowercM}
There exists $C>0$ depending only on $n$, $\alpha$, $A$ and $\phi_1$ such that 
\[
\begin{aligned}
	\cM_\phi(s) &\geq 
	\frac{\lambda_k^2}{64 n} 
	\int_{A_{r_{0,k}}} (|\nabla u(x,s)|^2 + |u(x,s)|^{p+1}) dx \\
	&\quad 
	- C K^4 \lambda_k^4 \int_{|x|\leq K\lambda_k} |u_t(x,s)|^2 dx
	- C \lambda_k^2 K^{2-2\alpha}
\end{aligned}
\]
for $s\in I_k=[t_{0,k} - r_{0,k}^2, t_{0,k}]$, 
where $\lambda_k= \lambda(t_{g,k})$ 
and $A_{r_{0,k}}=\{x; r_{0,k}/2 \leq |x| \leq r_{0,k}\}$ 
(see just above \eqref{eq:lamdef}). 
\end{lemma}

\begin{proof}
We estimate each of the terms in Lemma \ref{lem:momid}. 
Recall that $\phi=1$ for $|x|\leq r_c(t)$ 
(see \eqref{eq:phipsidef}), 
$A_r=\{x; r/2 \leq |x| \leq r\}$ 
(see just above \eqref{eq:lamdef})
and 
$\lambda_k/2 \leq r_{0,k}\leq \lambda_k \leq \sqrt{\lambda_k R(t)}= r_c(t)$ 
by \eqref{eq:slowdec111} and \eqref{eq:Rlamratio}. 
Then, we see that for $s\in I_k$, 
\[
	\frac{1}{4n} \int |x|^2 (|\nabla u|^2 + |u|^{p+1}) \phi
	\geq 
	\frac{\lambda_k^2}{64 n} 
	\int_{A_{r_{0,k}}} (|\nabla u|^2 + |u|^{p+1}). 
\]
Young's inequality and \eqref{eq:neck111} yield
\[
\begin{aligned}
	&\frac{1}{4} \int |u|^2 \phi-\frac{n-1}{4n} \int |x|^2 u u_t \phi 
	\geq 
	- C \int |x|^4 |u_t|^2 \phi \\
	&\geq 
	- C \int_{|x|\leq K\lambda_k} |x|^4 |u_t|^2 
	- C \int_{K\lambda_k \leq |x| \leq 2r_c(s)} |x|^4 |u_t|^2 \\
	&\geq 
	- C K^4 \lambda_k^4 \int_{|x|\leq K\lambda_k} |u_t|^2 
	- C \lambda_k^2 K^{2-2\alpha}. 
\end{aligned}
\]
By \eqref{eq:nabphi} with $\Omega_s=\{ x; r_c(s) \leq |x| \leq 2r_c(s)\}$ 
and \eqref{eq:neck111} with $r_c(s) \geq K\lambda_k$, 
\[
\begin{aligned}
	&\frac{n-1}{8n} \int |u|^2(4x\cdot \nabla \phi + |x|^2 \Delta \phi) 
	\geq 
	- C \int_{\Omega_s} |u|^2 (|x| |\nabla \phi| + |x|^2 |\Delta \phi|) \\
	&\geq 
	- C \int_{\Omega_s} |u|^2 
	\geq 
	- C \int_{K\lambda_k \leq |x| \leq 2r_c(s)} |u|^2 
	\geq 
	- C\lambda_k^2 K^{2-2\alpha}. 
\end{aligned}
\]
Then the lemma follows. 
\end{proof}

We are now in a position to prove Proposition \ref{pro:exatom}.

\begin{proof}[Proof of Proposition \ref{pro:exatom}]
To obtain a contradiction, suppose that 
there exists a subsequential limit in Proposition \ref{pro:tflow} 
such that $\Lambda>0$. 
Then by Lemmas \ref{lem:uppercM} and \ref{lem:lowercM}, 
for $t\in I_k=[t_{0,k} - r_{0,k}^2, t_{0,k}]$, 
with $\lambda_k= \lambda(t_{g,k})$, 
\[
\begin{aligned}
	&\frac{\lambda_k^2}{64 n} 
	\int_{A_{r_{0,k}}} (|\nabla u(x,t)|^2 + |u(x,t)|^{p+1}) dx
	\leq 
	C K^4 \lambda_k^4 \int_{|x|\leq K\lambda_k} |u_t(x,t)|^2 dx \\
	&\quad 
	+ C\int_{B_{ 2\sqrt{\lambda_k \sqrt{-t_{e,k}}} }(0)} 
	|x|^2 |\nabla u(x,t_{e,k})|^2 dx
	+ CK^2 \lambda_k^2 \int_{t_{g,k}}^{t_{e,k}} 
	\int_{B_{2 K\lambda_k}(0)} |u_t|^2 dx dt \\
	&\quad 
	+ C\lambda_k^2 K^{2-2\alpha} 
	+ C\lambda_k^2 \left( \frac{t_{0,k} - t_{g,k}}{\lambda_k^2} 
	-1 \right)^{-\frac{\alpha-2}{2}}
	+ C\lambda_k^2 \left( \frac{-t_{e,k}}{\lambda_k^2} 
	\right)^{-\frac{\alpha-2}{2}}. 
\end{aligned}
\]
From taking the time average $|I_k|^{-1}\int_{I_k} (\cdots) dt$ 
with $|I_k|=r_{0,k}^2$ 
and using $t_{0,k}\leq t_{e,k}$, 
$t_{0,k}-r_{0,k}^2\geq t_{g,k}$ by \eqref{eq:sorder} 
and $r_{0,k}\geq \lambda_k/2$ by \eqref{eq:slowdec111}, 
it follows that 
\[
\begin{aligned}
	&\frac{(r_{0,k})^{-2}}{64 n} 
	\int_{t_{0,k} - r_{0,k}^2}^{t_{0,k}} 
	\int_{A_{r_{0,k}}} (|\nabla u|^2 + |u|^{p+1}) dx dt
	\leq 
	C K^4 \int_{t_{g,k}}^{t_{e,k}} 
	\int_{B_{2 K\lambda_k}(0)} |u_t|^2 dxdt \\
	&\quad 
	+ \frac{C}{\lambda_k^2}\int_{B_{ 2\sqrt{\lambda_k \sqrt{-t_{e,k}}} }(0)} 
	|x|^2 |\nabla u(x,t_{e,k})|^2  dx
	+ CK^2  \int_{t_{g,k}}^{t_{e,k}}
	\int_{B_{2 K\lambda_k}(0)} |u_t|^2 dx dt \\
	&\quad 
	+ C K^{2-2\alpha} 
	+ C \left( \frac{t_{0,k} - t_{g,k}}{\lambda_k^2} 
	-1 \right)^{-\frac{\alpha-2}{2}}
	+ C \left( \frac{-t_{e,k}}{\lambda_k^2} \right)^{-\frac{\alpha-2}{2}}. 
\end{aligned}
\]

By using \eqref{eq:Pdef}, \eqref{eq:slowdec111}, \eqref{eq:slowdec222}, 
$\alpha>2$ and \eqref{eq:locdisvanish} with $\lambda_k= \lambda(t_{g,k})$, 
by taking $\limsup_{k\to\infty}$ 
and then by taking $\lim_{K\to\infty}$, we obtain 
\[
\begin{aligned}
	\frac{\eps}{64n}
	\leq \limsup_{k\to\infty} \frac{P(r_{0,k}, t_{0,k})}{64 n} 
	\leq 
	C K^{2-2\alpha} \to 0 \quad \mbox{ as }K\to\infty, 
\end{aligned}
\]
a contradiction. Hence $\Lambda=0$. 
The proof is complete. 
\end{proof}

\begin{remark}\label{rem:a2}
In Sections \ref{sec:scale} and \ref{sec:mom}, 
the condition $n\geq7$ plays an essential role in two places. 
First, it allows us 
to choose $2<\alpha<(n-2)/2$ in \eqref{eq:adefp1}. 
This enables us to control the remainder terms 
arising from the cut-off localizations. 
Second, in view of \eqref{eq:weiHardy} and \eqref{eq:-x4nabutmid}, 
the condition $n\geq7$ guarantees that 
\[
	\frac{(n+2)(n-6)}{4} = \frac{(n+2)^2}{4}  - 2(n+2) >0, 
\]
where $(n+2)^2/4$ is the optimal constant in the weighted 
Hardy inequality 
\[
	\frac{(n+2)^2}{4} \int_{\R^n} |x|^2 |f|^2 dx 
	\leq 
	\int_{\R^n} |x|^4 |\nabla f|^2 dx 
	\quad \mbox{ for }f\in C_0^\infty(\R^n). 
\]
Both arguments require modifications when $n=6$. 
We will address these difficulties in Section \ref{sec:energy-collapsing} 
under the assumption of finite dissipation, 
which follows from the contradiction 
assumption that the energy is bounded from below.
\end{remark}

\section{Type I blow-up for $n\geq7$}\label{sec:global-typeI}
Let $n\geq7$, $p=p_S$ and $u$ 
be a solution of \eqref{eq:fujita} satisfying \eqref{eq:bddu} and 
\begin{equation}\label{eq:blowup}
	\limsup_{t\to T} \| u(\cdot,t)\|_{L^\infty(\R^n)} = \infty. 
\end{equation} 
We prove the nonexistence of type II blow-up 
in the following form: For any $0<\tref<T$, 
the type I estimate \eqref{eq:typeI} holds. 
To obtain a contradiction, suppose that 
there exists $0<\tref<T$ satisfying 
\begin{equation}\label{eq:typeII}
	\sup_{\tref \leq t <T} (T-t)^\frac{1}{p-1} 
	\| u(\cdot,t)\|_{L^\infty(\R^n)} = \infty. 
\end{equation}
Under this contradiction assumption, 
we construct a steady solution $U(x)$ 
as a blow-up limit, 
which has an energy at least as large as that of 
\begin{equation}\label{eq:Talenti}
	U_0(x):= \left( 1+ \frac{|x|^2}{n(n-2)} \right)^{-\frac{2}{p-1}}. 
\end{equation}
We note from Talenti \cite{Ta76} that $U_0$ attains the optimal constant 
of the following Sobolev inequality with $p=p_S$: 
For $f\in \dot{H}^1(\R^n)$, 
\begin{equation}\label{eq:Sobolevineq}
	S^\frac{2}{n} \left( \int_{\R^n} |f(x)|^{p+1} dx \right)^\frac{2}{p+1} 
	\leq \int_{\R^n} |\nabla f(x)|^2 dx, 
	\quad 
	S:= \int_{\R^n} |\nabla U_0|^2 dx. 
\end{equation}

\begin{lemma}\label{lem:largeU}
Under \eqref{eq:typeII}, 
there exists a solution $U\in C^2(\R^n) \cap \dot{H}^1(\R^n)$ 
of $-\Delta U = |U|^{p-1}U$ in $\R^n$ such that 
$|U(0)| =1$, $|U| \leq 2$ and 
\[
	E[U] = \int_{\R^n} \left( 
	\frac{|\nabla U|^2}{2} 
	- \frac{|U|^{p+1}}{p+1} \right) dx
	= \frac{1}{n}\int_{\R^n} |\nabla U|^2 dx
	\geq \frac{S}{n} = E[U_0], 
\]
where the energy $E$ is given by \eqref{eq:energy}. 
\end{lemma}

\begin{proof}
Suppose that \eqref{eq:typeII} holds. 
We choose $\tref \leq t_j' <T$ such that 
$t_j'\uparrow T$ and 
$(T-t_j') \| u(\cdot,t_j')\|_{L^\infty(\R^n)}^{p-1} \to \infty$ 
as $j\to\infty$. Set 
$M_j:= \sup_{\tref \leq t \leq t_j'} 
\| u(\cdot,t)\|_{L^\infty(\R^n)} <\infty$. 
Then, we can choose $x_j\in\R^n$ and $\tref \leq t_j \leq t_j'$ 
such that 
\[
	|u(x_j,t_j)| \geq \frac{M_j}{2}, 
	\quad \lambda_j:= |u(x_j,t_j)|^{-\frac{p-1}{2}}. 
\]
We note that $t_j\to T$, $|u(x_j,t_j)|\to \infty$, 
$\lambda_j\to0$ and 
\begin{equation}\label{eq:tjration}
	\frac{t_j - \tref}{\lambda_j^2} \to \infty, \quad 
	\frac{T-t_j}{\lambda_j^2} 
	\geq 
	\frac{(T-t_j')\|u(\cdot,t_j')\|_{L^\infty(\R^n)}^{p-1}}{2^{p-1}} 
	\to \infty
	\quad \mbox{ as }j\to\infty.  
\end{equation}

Let us consider a rescaled solution 
$V_j(x,t):= \lambda_j^{2/(p-1)} u(x_j+\lambda_j x, t_j +\lambda_j^2 t)$. 
Then, 
\[
\left\{
\begin{aligned}
	&\partial_t V_j - \Delta V_j = |V_j|^{p-1}V_j 
	&&\mbox{ in }\R^n\times [ -(t_j-\tref)/\lambda_j^2, (T-t_j)/\lambda_j^2 ), \\
	&|V_j(0,0)| =1, \quad  |V_j| \leq 2 
	&&\mbox{ in } 
	\R^n\times [ -\lambda_j^{-2}(t_j-\tref), 0 ]. 
\end{aligned}
\right.
\]
By parabolic regularity,  the Ascoli--Arzel\`a theorem 
and the diagonalization argument, 
a subsequence still denoted by $V_j$ 
converges to an ancient solution $V\in C^{2,1}(\R^n\times(-\infty,0])$ 
in $C_\loc^{2,1}(\R^n\times(-\infty,0])$ as $j\to\infty$. 
We note that $V$ satisfies 
\[
\left\{
\begin{aligned}
	&V_t - \Delta V = |V|^{p-1}V 
	&&\mbox{ in }\R^n\times ( -\infty, 0 ], \\
	&|V(0,0)| =1, \quad  |V| \leq 2 
	&&\mbox{ in } 
	\R^n\times ( -\infty, 0 ]. 
\end{aligned}
\right.
\]

Let $\tilde x\in \R^n$, $\tilde t\leq 0$ and $r>0$. 
By \eqref{eq:tjration}, for sufficiently large $j$, 
$\tilde t-r^2> - (t_j - \tref)/\lambda_j^2$
and $\tilde t+r^2< (T-t_j)/\lambda_j^2$. 
Thus, we can apply Lemma \ref{lem:locMorrey} 
with the reference time $- (t_j - \tref)/\lambda_j^2$ 
and the terminal time $(T-t_j)/\lambda_j^2$ 
to see that 
\begin{equation}\label{eq:VjMorrey}
	r^{-2} \int_{\tilde t -r^2}^{\tilde t} \int_{B_r(\tilde x)} 
	(|\nabla V_j|^2 + |V_j|^{p+1}) dx dt 
	+ \int_{\tilde t -r^2}^{\tilde t}  \int_{B_r(\tilde x)}
	|\partial_t V_j|^2  dx dt   \leq C_A. 
\end{equation}
Here, $A$ is given in \eqref{eq:Adef} with $\tref$ 
chosen in the first part of this proof. 
Since $A$ is invariant under the scaling as in 
Remark \ref{rem:Ainv}, 
the above $C_A$ is the same as that in Lemma \ref{lem:locMorrey}. 
By letting $j\to\infty$, for $\tilde x\in \R^n$, $\tilde t\leq 0$ and $r>0$, 
\begin{equation}\label{eq:VMorrey}
	r^{-2} \int_{\tilde t -r^2}^{\tilde t} \int_{B_r(\tilde x)} 
	(|\nabla V|^2 + |V|^{p+1}) dx dt 
	+ \int_{\tilde t -r^2}^{\tilde t}  \int_{B_r(\tilde x)}
	|V_t|^2  dx dt   \leq C_A. 
\end{equation}
In particular, by setting $(\tilde x,\tilde t)=(0,0)$ and letting $r\to \infty$, 
\begin{equation}\label{eq:Vdissspti}
	\int_{-\infty}^0 \int_{\R^n} 
	|V_t(x,t)|^2  dx dt  \leq C_A. 
\end{equation}

For $k\geq1$, we set $m_k:=\sup_{t\leq -k}\|V(\cdot,t)\|_{L^\infty(\R^n)}$. 
Since $V$ is a nontrivial solution, we have $m_k>0$. 
We choose $y_k\in \R^n$ and $s_k\leq -k$ such that 
\[
	|V(y_k, s_k)| \geq \frac{m_k}{2}, \quad 
	\ell_k:= |V(y_k, s_k)|^{-\frac{p-1}{2}}. 
\]
Define $W_k(y,s):= \ell_k^{2/(p-1)} V( y_k+ \ell_k y, s_k + \ell_k^2 s )$. 
Then, 
\[
\left\{
\begin{aligned}
	&\partial_s W_k - \Delta W_k = |W_k|^{p-1} W_k 
	&&\mbox{ in }\R^n\times ( - \infty, 0], \\
	&|W_k(0,0)| =1, \quad  |W_k| \leq 2 
	&&\mbox{ in } 
	\R^n\times (-\infty, 0 ]. 
\end{aligned}
\right.
\]
Again by parabolic regularity and the diagonalization argument, 
a subsequence still denoted by $W_k$ 
converges to $W\in C^{2,1}(\R^n\times(-\infty,0])$ 
in $C_\loc^{2,1}(\R^n\times(-\infty,0])$ as $k\to\infty$. 
By the change of variables with $p=p_S$, 
and then by $s_k\leq -k$ and \eqref{eq:Vdissspti}, 
\[
	\int_{-\infty}^0 \int_{\R^n} 
	|\partial_s W_k|^2 dyds 
	= \int_{-\infty}^{s_k} \int_{\R^n} 
	|V_t|^2 dxdt \to 0 \quad \mbox{ as }k\to\infty. 
\]
Thus, $W_s \equiv 0$, and so we can write 
$U(y):=W(y,s)$. Moreover, $U$ belongs to $C^2(\R^n)$ and satisfies 
\[
\left\{
\begin{aligned}
	&- \Delta U = |U|^{p-1} U 
	&&\mbox{ in }\R^n, \\
	&|U(0)| =1, \quad  |U| \leq 2 
	&&\mbox{ in } \R^n. 
\end{aligned}
\right.
\]
Since $W_k$ also satisfies \eqref{eq:VjMorrey} 
with $V_j$ and $(\tilde x,\tilde t)$ replaced by $W_k$ and $(0,0)$, 
we see that $U$ satisfies \eqref{eq:VMorrey}
with $V$ and $(\tilde x,\tilde t)$ replaced by $U$ and $(0,0)$. 
Therefore, letting $r\to\infty$ gives 
$\int_{\R^n} (|\nabla U|^2 + |U|^{p+1}) dx \leq C_A$ 
and $U\in \dot{H}^1(\R^n)$. 
Testing $- \Delta U = |U|^{p-1} U$ by $U$ and using $|U(0)|=1$ yield 
$\int_{\R^n} |\nabla U|^2  dx
= \int_{\R^n} |U|^{p+1} dx >0$. 
This together with the Sobolev inequality \eqref{eq:Sobolevineq} 
with $p=p_S$ shows that 
\[
\begin{aligned}
	&\int_{\R^n} |\nabla U|^2  dx 
	= \int_{\R^n} |U|^{p+1} dx  \geq S, \\
	&E[U] = \int_{\R^n} \left( 
	\frac{|\nabla U|^2}{2} 
	- \frac{|U|^{p+1}}{p+1} \right) dx
	= \frac{1}{n}\int_{\R^n} |\nabla U|^2 dx
	\geq \frac{S}{n} = E[U_0]. 
\end{aligned}
\]
The lemma follows. 
\end{proof}

For later use, we note that 
\begin{equation}\label{eq:strict}
	E[U_0] = \frac{S}{n} > \cF[\kappa_*], 
\end{equation}
where $\cF[\kappa_*]$ is given by \eqref{eq:cFkappadef} 
with $\kappa=\kappa_*=(p-1)^{-1/(p-1)}$. 
Indeed, by using \eqref{eq:Talenti} with $p=p_S$, 
and then by $\kappa_*^2=4^{-(n/2)+1} (n-2)^{(n/2)-1}$ and 
\[
	\cF[\kappa_*] = \frac{(4\pi)^{n/2}\kappa_*^2}{2(p+1)}
	= \frac{(\pi(n-2))^\frac{n}{2}}{n}, 
\]
we can compute that 
\[
	\frac{S}{n}
	=\frac{1}{n}\int_{\R^n} \left( 1+ \frac{|x|^2}{n(n-2)} \right)^{-n} dx
	> 
	\frac{1}{n}\int_{\R^n} e^{-\frac{|x|^2}{n-2}} dx 
	= \frac{(\pi (n-2))^\frac{n}{2}}{n} = \cF[\kappa_*]. 
\]

To obtain a contradiction, we introduce another 
form of $\cF_{(\tilde x,\tilde t)}$. 
For $\tilde x\in \R^n$, $\tilde t\in\R$ and $h>0$ 
such that $\tilde t-h$ lies in the time interval of the solution, 
we define 
\[
	\cF_h(\tilde x,\tilde t; u)
	:= \int \left( \frac{|\nabla u(x, \tilde t-h)|^2}{2} 
	- \frac{|u(x, \tilde t-h)|^{p+1}}{p+1} 
	+ \frac{|u(x, \tilde t-h)|^2}{2(p-1)h} 
	\right)
	e^{-\frac{|x-\tilde x|^2}{4h}},  
\]
where $\int (\cdots)=\int_{\R^n}(\cdots) dx$. 
We note that $\cF_h(\tilde x, \tilde t; u)=\cF_{(\tilde x,\tilde t)}(-\log h)$ 
for the Giga--Kohn energy \eqref{eq:GKdef} 
and that $\cF_h(\tilde x,\tilde t; u)$ is nondecreasing 
in $h$, since 
$\cF_{(\tilde x,\tilde t)}(-\log h)$ is nondecreasing in $h$. 
Then, we are now in a position to prove Theorem \ref{th:typeI}.

\begin{proof}[Proof of Theorem \ref{th:typeI}]
Suppose that \eqref{eq:typeII} holds. 
Then, $U$ in Lemma \ref{lem:largeU} satisfies 
\[
	\cF_h(0,0; U)
	\geq 
	\int_{\R^n} \left( \frac{|\nabla U|^2}{2} 
	- \frac{|U|^{p+1}}{p+1} \right) e^{-\frac{|x|^2}{4h}} dx 
	\quad \mbox{ for }h>0. 
\]
By the Lebesgue dominated convergence theorem, 
Lemma \ref{lem:largeU} and \eqref{eq:strict}, 
\[
\begin{aligned}
	\liminf_{h\to\infty} \cF_h(0,0; U)
	&\geq 
	\lim_{h\to\infty} 
	\int_{\R^n} \left( \frac{|\nabla U|^2}{2} 
	- \frac{|U|^{p+1}}{p+1} \right) e^{-\frac{|x|^2}{4h}} dx  \\
	&= E[U] \geq E[U_0] > \cF[\kappa_*]. 
\end{aligned}
\]

Let us reverse the way in the proof of Lemma \ref{lem:largeU} 
and scale back to the original variables. 
We fix $0<h_0<\infty$ such that 
$\cF_{h_0}(0,0; U) > \cF[\kappa_*]$. 
We recall from Lemma \ref{lem:largeU} that 
$W_k\to U$ in $C_\loc^{2,1}(\R^n\times (-\infty,0])$ 
and $|W_k|\leq 2$ in $\R^n\times (-\infty,0]$. 
Thus, parabolic regularity and 
the Lebesgue dominated convergence theorem 
with the help of the factor $e^{-|x|^2/(4h_0)}$ 
imply that $\cF_{h_0}(0,0; W_k) 
\to \cF_{h_0}(0,0; U)> \cF[\kappa_*]$ as $k\to\infty$. 
Then, we fix $0<k_0<\infty$ such that 
$\cF_{h_0}(0,0; W_{k_0}) > \cF[\kappa_*]$. 
By the change of variables, 
$\cF_{h_0}(0,0; W_{k_0}) = \cF_{\ell_{k_0}^2 h_0}(y_{k_0}, s_{k_0}; V)$. 
In the same way as above, we see that 
$\cF_{\ell_{k_0}^2 h_0}(y_{k_0}, s_{k_0}; V_j)
\to \cF_{\ell_{k_0}^2 h_0}(y_{k_0}, s_{k_0}; V) > \cF[\kappa_*]$
as $j\to\infty$. 
This together with the change of variables yields 
\begin{equation}\label{eq:cFellchange}
\begin{aligned}
	&\cF_{\ell_{k_0}^2 h_0}(y_{k_0}, s_{k_0}; V_j)
	= \cF_{\lambda_j^2 \ell_{k_0}^2 h_0}(x_j+\lambda_j y_{k_0}, 
	t_j+\lambda_j^2 s_{k_0}; u) \\
	&\to \cF_{\ell_{k_0}^2 h_0}(y_{k_0}, s_{k_0}; V) > \cF[\kappa_*]
	\quad \mbox{ as }j\to\infty, 
\end{aligned}
\end{equation}
where $t_j+\lambda_j^2 s_{k_0}<T$ and 
$t_j+\lambda_j^2 s_{k_0}\to T$ as $j\to\infty$ 
by the proof of Lemma \ref{lem:largeU}. 
We remark that $|x_j+\lambda_j y_{k_0}|$ is not necessarily bounded.

Let $0<h<T-\tref$, 
where $\tref$ is as in \eqref{eq:typeII}. 
We note that $\lambda_j^2 \ell_{k_0}^2 h_0 <h$
and $h\leq t_j+\lambda_j^2 s_{k_0} - \tref$ 
for sufficiently large $j$. 
Thus, we can use the fact that 
$\cF_{h'}(\tilde x, \tilde t; u)$ 
is nondecreasing in $0<h'\leq \tilde t-\tref$, 
and thus 
\begin{equation}\label{eq:oricompcF}
	\cF_h(x_j+\lambda_j y_{k_0}, t_j+\lambda_j^2 s_{k_0}; u) 
	\geq 
	\cF_{\lambda_j^2 \ell_{k_0}^2 h_0}
	(x_j+\lambda_j y_{k_0}, t_j+\lambda_j^2 s_{k_0}; u). 
\end{equation}
By \eqref{eq:cFellchange}, the right-hand side converges to 
$\cF_{\ell_{k_0}^2 h_0}(y_{k_0}, s_{k_0}; V)$ ($> \cF[\kappa_*]$) 
as $j\to\infty$. 
To consider the left-hand side, we set 
$v_j(x,t):= u(x_j+\lambda_j y_{k_0} + x, t)$. 
By \eqref{eq:bddu} and parabolic regularity, 
a subsequence still denoted by $v_j$  
converges to $v\in C^{2,1}(\R^n\times (0,T))$ 
in $C^{2,1}_\loc(\R^n\times(0,T))$, 
where $v$ satisfies the same bound as in \eqref{eq:bddu} 
with $u$ replaced by $v$. 
Then by the change of variables and 
the Lebesgue dominated convergence theorem, 
the left-hand side satisfies 
\[
\begin{aligned}
	\cF_h(x_j+\lambda_j y_{k_0}, t_j+\lambda_j^2 s_{k_0}; u) 
	= \cF_h(0,t_j+\lambda_j^2 s_{k_0}; v_j)
	\to \cF_h(0,T; v)
	\quad \mbox{ as }j\to\infty. 
\end{aligned}
\]
Hence by letting $j\to\infty$ in \eqref{eq:oricompcF}, 
we obtain 
\[
	\cF_h(0,T; v)\geq 
	\cF_{\ell_{k_0}^2 h_0}(y_{k_0}, s_{k_0}; V) > \cF[\kappa_*] 
	\quad \mbox{ for }0<h<T-\tref, 
\]
where $\cF_{\ell_{k_0}^2 h_0}(y_{k_0}, s_{k_0}; V)$ is independent of $h$.

On the other hand, we have $\cF_h(0,T; v)=\cF_{(0,T)}[v](-\log h)$, where 
$\cF_{(0,T)}[v]$ is the original Giga--Kohn energy 
for $v$ defined by \eqref{eq:GKdef} with $u$ replaced by $v$. 
Since $v$ is a solution of \eqref{eq:fujita} 
satisfying \eqref{eq:bddu}, we can apply 
\eqref{eq:cFtermlim} in Proposition \ref{pro:tflow} 
to see that $\cF_h(0,T; v)\to \cF[\kappa] + \Lambda/n$ 
for some $\kappa\in \{0,\pm \kappa_*\}$ as $h\to0$. 
Since $\Lambda=0$ as proved in Proposition \ref{pro:exatom} 
and $\cF[\kappa]$ is defined by \eqref{eq:cFkappadef}, 
we obtain 
\[
	\cF[\kappa] \geq 
	\cF_{\ell_{k_0}^2 h_0}(y_{k_0}, s_{k_0}; V) > \cF[\kappa_*] 
	\quad \mbox{ for some }\kappa\in \{0,\pm \kappa_*\}, 
\]
a contradiction. 
Thus, the type I bound \eqref{eq:typeI} always holds 
for $n\geq7$. 
\end{proof}

\section{Energy collapsing for $n\geq 6$}\label{sec:energy-collapsing}
Let us prove energy collapsing 
and critical norm blow-up for $n\geq 6$. 
For $n\geq7$, Theorem \ref{th:energy6} follows 
from the type I estimate \eqref{eq:typeI} in Theorem \ref{th:typeI} 
with the argument of Du \cite{Du19,Du19e} 
and Mizoguchi--Souplet \cite{MS19}. 
Thus, in the rest of this section, we focus on $n=6$. 
In Subsection \ref{sec:flow6}, 
under the assumption of finite dissipation, 
we exclude the possibility of nontrivial ODE profiles 
appearing in Proposition \ref{pro:tflow} 
and give pointwise estimates. 
Our main objective is still to exclude atomic defects. 
This is done in Subsection \ref{sec:exatom6}. 
In Subsection \ref{sec:energy6}, 
we prove Theorem \ref{th:energy6}.

\subsection{Atomic defects and pointwise estimates}\label{sec:flow6}
Let $n=6$, $p=p_S=2$ and $u\in C^{2,1}(\R^n\times(0,T))$ 
be a solution of \eqref{eq:fujita} 
satisfying \eqref{eq:bddu}. 
We remark that the initial condition $u_0\in \dot{H}^1(\R^n)$ 
will be imposed in Subsection \ref{sec:energy6}. 
For solutions with such initial data, 
the energy identity 
\[
	E(s) - E(t)
	= \int_s^t \int_{\R^n} |u_t|^2 dxdt 
	\quad \mbox{ for }\tref \leq s<t<T
\]
holds with fixed $0<\tref<T$, and so 
if the energy is bounded from below, then 
\begin{equation}\label{eq:contraassum6}
	\int_{\tref}^T \int_{\R^n} |u_t|^2 dxdt < \infty. 
\end{equation}
The goal of Subsections \ref{sec:flow6} and \ref{sec:exatom6} 
is to exclude atomic defects 
under \eqref{eq:contraassum6}.

\begin{proposition}\label{pro:noatom6}
Suppose that \eqref{eq:contraassum6} holds 
for a solution of \eqref{eq:fujita} 
satisfying \eqref{eq:bddu}. 
Then, for any $\tilde x\in\R^n$ and 
any subsequential limit in Proposition \ref{pro:tflow}, 
there are no nontrivial ODE profiles or atomic defects, 
that is, $\kappa=0$ and $\Lambda=0$. 
\end{proposition}

We prove this proposition in the same spirit as 
Sections \ref{sec:scale} and \ref{sec:mom}. 
In this subsection, we mainly prepare pointwise estimates 
for use in Subsection \ref{sec:exatom6}.
Fix $\tilde x\in \R^n$. 
By translation and scaling, 
it suffices to prove the case $(\tilde x,T)=(0,0)$. 
We denote the resultant reference time by $\tref<0$. 
Then, \eqref{eq:contraassum6} is transformed into 
\begin{equation}\label{eq:diss6}
	\int_{\tref}^0 \int_{\R^n} |u_t|^2 dxdt < \infty. 
\end{equation}
For $\ell>0$, define 
\[
	u_\ell(y,s) := \ell^\frac{2}{p-1} 
	u(\ell y, \ell^2 s), 
	\quad \ell^{-2}\tref  <  s <0. 
\]

We check that $\kappa=0$. 
By \eqref{eq:ulwtra} and \eqref{eq:2convwkrho22}, 
$u_\ell\to \uODE=(-s)^{-1/(p-1)} \kappa$ 
strongly in $L^2_\loc(\R^n\times(-\infty,0))$ 
as $\ell\to0$ along the subsequence in Proposition \ref{pro:tflow}, 
where $\kappa\in \{0,\pm \kappa_*\}$. 
For a bounded interval $I\subset (-\infty,0)$, 
the change of variables with $p=p_S$ and \eqref{eq:diss6} 
yields $\int_I \int_{\R^n} |\partial_s u_\ell|^2 dyds
= \int_{\ell^2 I} \int_{\R^n} |u_t|^2 dxdt\to0$ as $\ell\to0$. 
Thus, the limit $\uODE$ is independent of $s$, 
and so $\kappa=0$. 
In addition, by Proposition \ref{pro:tflow}, along the same subsequence, 
\[
	|\nabla u_\ell|^2 dyds, \; 
	|u_\ell|^{p+1} dyds \to \Lambda \delta_0 \otimes ds 
	\quad \mbox{ weakly in }\cM(\R^n\times(-\infty,0)), 
\]
for some $\Lambda\geq0$ as $\ell\to 0$. 
Thus, without extracting a subsequence, 
\begin{equation}\label{eq:offaxis6}
	\lim_{\ell\downarrow0}\iint_{\cK}
	(|\nabla u_\ell|^2+|u_\ell|^{p+1}) dy ds=0 
\end{equation}
for any compact set $\cK\subset (\R^n\setminus \{0\})\times(-\infty,0)$. 
Indeed, for any sequence $\ell_j\downarrow 0$, 
we can extract a subsequence such that this integral converges to $0$, 
since the limiting measures are supported on $\{0\}\times(-\infty,0)$.

In what follows, we prove $\Lambda=0$ under \eqref{eq:diss6}. 
To do so, we prepare constants and a domain $\cK_*$ which 
guarantees the smallness of solutions. 
Fix $\delta$, $\eps$ and $\omega$ such that 
\begin{equation}\label{eq:constdef6}
	0<\delta<\frac{144}{625}, \quad 
	\eps:=\frac{\eps_1(n,A,2^{-\frac{2}{p-1}}\delta)}{20}, \quad 
	0<\omega<\frac{1}{8}, 
\end{equation}
where $0<\eps_1=\eps_1(n,A,2^{-2/(p-1)}\delta)<1$ is as 
in Proposition \ref{pro:back6} 
and $A$ is a scaling invariant constant given by \eqref{eq:Adef}, 
see Remarks \ref{rem:Ainv} and \ref{rem:epsscaled}. 
We note that $144/625$ comes from 
$U_0|_{|x|=1}=576/625$ for $n=6$ and $p=p_S=2$, 
where $U_0$ is given in \eqref{eq:Talenti}. 
We also fix $0<h=h(n,A,2^{-2/(p-1)}\delta)<1/64$ as in Proposition \ref{pro:back6}. 
By the full convergence in \eqref{eq:offaxis6}, 
there exists $0<\ell_\cK<1$ such that 
\[
	\iint_{\cK}(|\nabla u_{\ell_\cK \ell}|^2 + |u_{\ell_\cK \ell}|^{p+1} ) dyds 
	\leq \frac{\eps_1}{4}
	\quad \mbox{ for all }0<\ell\leq 1. 
\]
Then, we can assume without loss of generality that 
\begin{equation}\label{eq:normal6}
\begin{aligned}
	&\tref < -8 -\frac{4}{\omega^2}, \quad 
	\iint_{\cK_*}
	(|\nabla u_\ell|^2 + |u_\ell|^{p+1} ) dyds 
	\leq \frac{\eps_1}{4}\quad \mbox{ for all }0<\ell\leq 1, \\
	&\cK_*:= \left\{ y; \frac{1}{2} \leq |y| \leq \frac{3}{2} \right\} 
	\times \left[ -\frac{4}{\omega^2}-1, -\frac{h}{4} \right], 
\end{aligned}
\end{equation}
where we replaced the original $u$ and $\tref$ 
with $u_{\ell_{\cK_*}}$ and $\tref/\ell_{\cK_*}^2$, respectively, 
and $u_\ell$ in \eqref{eq:normal6} is given by $u_{\ell_{\cK_*} \ell}$. 
We remark that \eqref{eq:diss6} is invariant under scaling.

For $\eps$ and $\omega$ in \eqref{eq:constdef6} and the replaced $u$, 
we define $\lambda(t)$ as in \eqref{eq:lamdef}. 
To obtain a contradiction, suppose that $\Lambda>0$. 
In view of Proposition \ref{pro:slowdecscale}, 
we need to prove 
\begin{align}
	&\label{eq:scale6} 
	\lambda(t)=o(\sqrt{-t}) \quad \mbox{ as }t\uparrow 0, \\
	&\label{eq:posilam6}
	\lambda(t)>0 \quad \mbox{ for }-1\leq t<0.  
\end{align}
By the same argument as in the first part of Proposition 
\ref{pro:slowdecscale} with the help of \eqref{eq:offaxis6}, 
we can check \eqref{eq:scale6}. 
As for \eqref{eq:posilam6}, 
if $\lambda(t_*)=0$ for some $-1\leq t_*<0$, 
then $\lambda(s)=0$ for $t_*<s<0$, 
since $\lambda(t)$ is nonnegative and nonincreasing. 
In such a situation, we can show the following pointwise estimates 
in the same spirit as Lemma \ref{lem:decayneck}:

\begin{lemma}\label{lem:anncompare6}
Let $n=6$, $p=p_S=2$ and $-1\leq t_*<0$. Suppose that 
a constant $0<\lambda<1$ satisfies 
$\lambda>\lambda(s)$ for all $t_*<s<0$. 
Then, 
\[
	|u(x,t)| \leq \frac{1}{4} \lambda^{-\frac{2}{p-1}} 
	U_0\left( \frac{x}{\lambda} \right)
	+\frac{1}{4} U_0(x) + \delta (|x|^2 + t-t_*)^{-\frac{1}{p-1}}
\]
for $t_*\leq t<0$ and $\lambda \leq |x| \leq 1$. 
Moreover, there exists $C_n>0$ such that 
\[
\begin{aligned}
	&|u(x,t)| + |x| |\nabla u(x,t)| + |x|^2 |u_t(x,t)|  \\
	&\leq 
	C_n \left( \lambda^{\frac{2}{p-1}}|x|^{-\frac{4}{p-1}} 
	+ 1 \right) 
	+ C_n (t-t_*)^{-\frac{1}{p-1} }
	\left( \int_\frac{t+t_*}{2}^t \int_{\R^n} 
	|u_t(x',t')|^2  dx' dt' \right)^\frac{1}{2}
\end{aligned}
\]
for $t_*< t<0$ and $2\lambda \leq |x| \leq \min\{ 2/3, \sqrt{t-t_*}/6\}$. 
\end{lemma}

Before showing Lemma \ref{lem:anncompare6}, 
we prove \eqref{eq:posilam6}. 
If $\lambda(t_*)=0$ for some $-1\leq t_*<0$, 
then Lemma \ref{lem:anncompare6} implies that for $0<|x|<1$, 
\[
\begin{aligned}
	|u(x,t)| &\leq \frac{1}{4} \lambda^{-\frac{2}{p-1}} 
	U_0\left( \frac{x}{\lambda} \right)
	+ \frac{1}{4} U_0(x) + \delta (t-t_*)^{-\frac{1}{p-1}}  \\
	&\to 
	\frac{1}{4} U_0(x) + \delta (t-t_*)^{-\frac{1}{p-1}}
	\quad \mbox{ as }\lambda\to0. 
\end{aligned}
\]
By continuity, the same bound also holds for $x=0$, 
and so $u\in L^\infty(B_1(0)\times [t_*/2,0))$ 
and $u_\ell\to0$ locally uniformly in $\R^n\times(-\infty,0)$. 
This excludes atomic defects 
and contradicts $\Lambda>0$. 
Hence we obtain \eqref{eq:posilam6}. 
Let us prove Lemma \ref{lem:anncompare6}.

\begin{proof}[Proof of Lemma \ref{lem:anncompare6}]
Let $\lambda \leq r =|x|\leq 1$, 
$-1\leq t_*<0$ and $t_*- (r^2/2) \leq t<0$. 
Then, $\tref+r^2 <t$ by \eqref{eq:normal6}. 
We set $t_*':=\max\{t,t_*\}$ and 
note that $t\geq t_*'-(r^2/2)$. 
Let us consider the two cases $2r <\omega\sqrt{-t_*'}$ 
and $2r \geq \omega\sqrt{-t_*'}$ to apply Proposition \ref{pro:back6}. 
In the case $2r <\omega\sqrt{-t_*'}$, 
we have $\lambda(s) < \lambda \leq r< 2r <\omega\sqrt{-s}$ 
for $s>t_*'$ sufficiently close to $t_*'$. 
Then by \eqref{eq:lamdef} and by letting $s\downarrow t_*'$, 
we see that $P(r,t_*'), P(2r,t_*')\leq \eps$. 
Therefore, since $[t-(r^2/4),t]\subset [t_*' - r^2, t_*']$, we obtain 
\[
	r^{-2} \int_{t-\frac{r^2}{4}}^t \int_{B_{r/2}(x)} (|\nabla u|^2 + |u|^{p+1}) 
	dx' dt'  \leq 
	P(r,t_*') + 4 P(2r,t_*') \leq 5\eps \leq \frac{\eps_1}{4}. 
\]
As for the case $2r \geq \omega\sqrt{-t_*'}$, since 
$t\geq t_*' - (r^2/2)$, we have $t/r^2\geq -(4/\omega^2)-(1/2)$. 
By the definition of $\cK_*$ in \eqref{eq:normal6}, 
\[
	B_{1/2}\left( \frac{x}{|x|} \right)
	\times \left( \frac{t}{r^2} - \frac{1}{4}, \frac{t}{r^2} - \frac{h}{4} \right)
	\subset \cK_*. 
\]
Therefore, the change of variables 
and the smallness in \eqref{eq:normal6} yield  
\[
	r^{-2} \int_{t-\frac{r^2}{4}}^{t-\frac{hr^2}{4}} \int_{B_{r/2}(x)} 
	(|\nabla u|^2 + |u|^{p+1}) dx' dt'  \leq 
	\iint_{\cK_*} (|\nabla u_r|^2 + |u_r|^{p+1}) dy ds 
	\leq \frac{\eps_1}{4}, 
\]
where the above $u_r$ is given by 
$u_r(y,s)=r^{2/(p-1)} u(r y, r^2 s)$. 
In both cases, 
from the choice of $\eps_1=\eps_1(n,A,2^{-2/(p-1)}\delta)$
in \eqref{eq:constdef6} 
and from Proposition \ref{pro:back6} 
with $\delta$ replaced by $2^{-2/(p-1)}\delta$, it follows that 
\begin{equation}\label{eq:small6}
	|u(x,t)| \leq 
	 \delta r^{-\frac{2}{p-1}}, \quad 
	\lambda \leq r =|x|\leq 1, 
	\; t_*- \frac{r^2}{2} \leq t<0. 
\end{equation}

We use a comparison argument. Define 
\[
	h_\lambda(x):= \frac{1}{4} \lambda^{-\frac{2}{p-1}} 
	U_0\left( \frac{x}{\lambda} \right)
	+\frac{1}{4} U_0(x), \quad 
	g(x,t):= \delta (|x|^2 +t -t_*)^{-\frac{1}{p-1}}. 
\]
Then by $n=6$ and $p=p_S=2$, for $\lambda<r=|x|<1$ and $t\geq t_*$, 
\[
\begin{aligned}
	&(h_\lambda + g)_t - \Delta (h_\lambda + g)\\
	&= 
	\frac{1}{4}\left( \lambda^{-\frac{2p}{p-1}} 
	U_0\left( \frac{x}{\lambda} \right)^p
	+ U_0(x)^p \right)
	+ \frac{g}{p-1} \times \frac{(n-3)r^2 + (2n-1)(t-t_*)}{(r^2 +t -t_*)^2} \\
	&\geq 
	\frac{2^{1-p}}{4} \left( \lambda^{-\frac{2}{p-1}} 
	U_0\left( \frac{x}{\lambda} \right)
	+ U_0(x) \right)^p
	+ \frac{n-3}{p-1} \times \frac{g}{r^2 +t -t_*}  \\
	&\geq 
	2^{p-1} h_\lambda^p
	+ (2\delta)^{p-1} \frac{g^2}{\delta} \geq (h_\lambda+ g)^p, 
\end{aligned}
\]
where we used $(n-3)/(p-1)=3>(2\delta)^{p-1}$ with $\delta<144/625$. 
On the boundary components $|x|=\lambda$ and $|x|=1$, 
by \eqref{eq:small6}, 
\begin{equation}\label{eq:boundary6}
	h_\lambda + g \geq h_\lambda \geq 
	\left\{ 
	\begin{aligned}
	&4^{-1} \lambda^{-\frac{2}{p-1}} 
	U_0\left( \frac{x}{\lambda} \right)|_{|x|=\lambda} \\
	&4^{-1} U_0(x)|_{|x|=1} 
	\end{aligned}
	\right.
	> 
	\left\{ 
	\begin{aligned}
	&\delta \lambda^{-\frac{2}{p-1}}  &&(|x|=\lambda)\\
	&\delta 1^{-\frac{2}{p-1}}&&(|x|=1) 
	\end{aligned}
	\right.
	\geq |u|. 
\end{equation}
Again by \eqref{eq:small6}, we have $h_\lambda + g\geq g\geq |u|$ at $t=t_*$. 
Similarly to Lemma \ref{lem:decayneck}, 
the comparison principle can be applied to $h_\lambda + g \pm u$. 
Hence we obtain 
\begin{equation}\label{eq:compare6}
	|u(x,t)| \leq h_\lambda(x) + g(x,t), 
	\quad 
	\lambda \leq |x| \leq 1, \; t_*\leq t<0. 
\end{equation}

We give further estimates from Kato's inequality. Define 
\[
	H_\lambda(x,t):= (|u(x,t)| - h_\lambda(x))_+, 
	\quad 
	\lambda <|x|<1, \; t_* -\frac{\lambda^2}{2} \leq t<0, 
\]
where we extend 
$H_\lambda$, $(\pm u - h_\lambda)_+$ and 
$\chi_{\{\pm u > h_\lambda\}}$ by zero outside $\lambda <|x|<1$. 
We remark that \eqref{eq:small6} is also valid for $t_*-(\lambda^2/2)\leq t<0$. 
This together with \eqref{eq:boundary6} gives 
$|u| - h_\lambda<0$ near $|x|=\lambda$ and $|x|=1$ 
for $t_*-(\lambda^2/2) \leq t<0$. 
In addition, $H_\lambda=(u-h_\lambda)_+ + (-u-h_\lambda)_+$. 
Then by Kato's inequality, we see that 
\[
\begin{aligned}
	&- \Delta (\pm u-h_\lambda)_+
	\leq \chi_{ \{\pm u-h_\lambda>0\} } 
	\left( - \Delta (\pm u-h_\lambda) \right) 
	= \chi_{ \{\pm u>h_\lambda\} } \left(\mp u_t + |u|^p +\Delta h_\lambda 
	\right) \\
	&\leq  
	\chi_{ \{\pm u>h_\lambda\} } ( 
	|u_t| + (H_\lambda + h_\lambda)^p - 2^{p-1} h_\lambda^p )
	\leq 2^{p-1} H_\lambda^p + |u_t|, \\
	&\partial_t (\pm u-h_\lambda)_+ - \Delta (\pm u-h_\lambda)_+
	\leq \chi_{ \{\pm u-h_\lambda>0\} } 
	\left( \partial_t (\pm u-h_\lambda) - \Delta (\pm u-h_\lambda) \right) \\
	&= \chi_{ \{\pm u>h_\lambda\} } \left( |u|^p +\Delta h_\lambda \right)
	\leq  
	\chi_{ \{\pm u>h_\lambda\} } ( 
	(H_\lambda + h_\lambda)^p - 2^{p-1} h_\lambda^p )
	\leq 2^{p-1} H_\lambda^p, 
\end{aligned}
\]
in $\cD'( \R^n\times ( t_*-(\lambda^2/2),0 ) )$. 
By adding the estimates for $u$ and $-u$ and taking 
$\{u>h_\lambda\} \cap \{u<-h_\lambda\}=\emptyset$ into account, we obtain 
\begin{align}
	&\label{eq:ellip6}
	- \Delta H_\lambda \leq 2^{p-1} H_\lambda^p + |u_t| 
	&& \mbox{ in }\cD'( \R^n\times ( t_*-(\lambda^2/2),0 ) ), \\
	&\label{eq:parab6}
	\partial_t H_\lambda - \Delta H_\lambda
	\leq 2^{p-1} H_\lambda^p 
	&&\mbox{ in }\cD'( \R^n\times ( t_*-(\lambda^2/2),0 ) ). 
\end{align}

Multiplying \eqref{eq:ellip6} by $|x|^{-2}H_\lambda$ 
and integrating by parts twice, we have 
\[
\begin{aligned}
	\int |x|^{-2} |\nabla H_\lambda|^2 
	- \frac{1}{2} \int H_\lambda^2 \Delta(|x|^{-2}) 
	- 2^{p-1} \int |x|^{-2} H_\lambda^{p+1} 
	\leq  \int |x|^{-2} H_\lambda |u_t|,  
\end{aligned}
\]
where $\int(\cdots)=\int_{\R^n}(\cdots)dx$. 
Since $|x|^2 H_\lambda^{p-1}\leq \delta^{p-1}$ by \eqref{eq:small6}, 
the left-hand side can be estimated from below by 
\[
\begin{aligned}
	\int |x|^{-2} |\nabla H_\lambda|^2 
	+ \left(n-4-(2\delta)^{p-1}\right)  \int |x|^{-4} H_\lambda^2  
	\geq 
	\frac{1}{C_n} \int |x|^{-4} H_\lambda^2. 
\end{aligned}
\]
Thus, Young's inequality shows that for $t_* - (\lambda^2/2) \leq t<0$, 
\begin{equation}\label{eq:excess6}
	\int_{\R^n} |x|^{-4} H_\lambda(x,t)^2 dx
	\leq 
	C_n \int_{\R^n} |u_t(x,t)|^2 dx. 
\end{equation}

Let $t_*<t<0$ and set $R_*(t):=\sqrt{t-t_*}/2$. 
From \eqref{eq:compare6} and the definition of $H_\lambda$, 
it follows that for $(x',t')\in Q_{R_*(t)}(0,t)$, 
\[
	H_\lambda(x',t')^{p-1} \leq g(x',t')^{p-1} 
	\leq \frac{\delta^{p-1}}{t'-t_*} 
	\leq \frac{\delta^{p-1}}{t-R_*(t)^2-t_*} 
	\leq \frac{C_n}{R_*(t)^2}. 
\]
Then by $(t-R_*(t)^2, t)\subset (t_*,0)$ and \eqref{eq:parab6}, 
we have $\partial_t H_\lambda - \Delta H_\lambda
\leq C_n R_*(t)^{-2} H_\lambda$ in $\cD'( Q_{R_*(t)}(0,t) )$. 
Parabolic regularity with \eqref{eq:excess6} yields 
for $t_*<t<0$, 
\[
\begin{aligned}
	&\sup_{(x',t')\in Q_{R_*(t)/2}(0,t)} H_\lambda(x',t')^2 
	\leq \frac{C_n}{R_*(t)^{n+2}} \iint_{Q_{R_*(t)}(0,t)} 
	H_\lambda(x',t')^2 dx'dt' \\
	&\leq 
	\frac{C_n}{R_*(t)^{n-2}} \iint_{Q_{R_*(t)}(0,t)}
	\frac{H_\lambda^2}{|x'|^4} dx'dt'
	\leq 
	\frac{C_n}{R_*(t)^{n-2}} \int_{t-R_*(t)^2}^t \int_{\R^n} 
	|u_t(x',t')|^2 dx' dt'. 
\end{aligned}
\]

Let $t_*<t<0$  
and $2\lambda\leq r=|x|\leq \min\{2/3,\sqrt{t-t_*}/6\}$. 
We note that 
$\lambda \leq r/2 \leq |x'|$ 
for $(x',t')\in Q_{r/2}(x,t)$ 
and that $Q_{r/2}(x,t)\subset Q_{R_*(t)/2}(0,t)$. 
Then, from the definitions of $H_\lambda$ and $h_\lambda$ 
and from the above estimate for $H_\lambda^2$, it follows that 
\[
\begin{aligned}
	&|u(x',t')| \leq  h_\lambda(x') + H_\lambda(x',t') \\
	&\leq 
	C_n \lambda^{\frac{n-2}{2}}|x'|^{2-n} 
	+ C_n 
	+ \frac{C_n}{R_*(t)^{\frac{n}{2}-1}} 
	\left( \int_{t-R_*(t)^2}^t \int_{\R^n} 
	|u_t(x',t')|^2 dx' dt'\right)^\frac{1}{2} \\
	&\leq 
	C_n \left( \lambda^{\frac{2}{p-1}}|x|^{-\frac{4}{p-1}} 
	+ 1 \right) 
	+ C_n (t-t_*)^{-\frac{1}{p-1} }
	\left( \int_\frac{t+t_*}{2}^t \int_{\R^n} 
	|u_t(x',t')|^2  dx' dt' \right)^\frac{1}{2}
\end{aligned}
\]
for $(x',t')\in Q_{r/2}(x,t)$. 
By letting $(x',t')\to (x,t)$, we obtain the desired estimate for $|u|$. 
The estimates for $|x||\nabla u|$ and $|x|^2 |u_t|$ 
can be derived by the same argument 
as in the final part of Lemma \ref{lem:decayneck}. 
\end{proof}

For use in Lemma \ref{lem:ends6}, we note the following computations: 
\begin{equation}\label{eq:annL26}
\begin{aligned}
	&\int_{a\leq |x|\leq b} |u(x,t)|^2 dx 
	\leq 
	2 \int_{a\leq |x|\leq b} h_\lambda^2 dx 
	+ 2 \int_{a\leq |x|\leq b} H_\lambda^2 dx \\
	&\leq 
	C_n \int_{a\leq |x|\leq b} \left( \lambda^\frac{n-2}{2} |x|^{2-n} +1 \right)^2 dx 
	+ C_n b^4 \int_{a\leq |x|\leq b} \frac{ H_\lambda^2}{|x|^4} dx \\
	&\leq 
	C_n a^{4-n} \lambda^{n-2} + C_n b^n
	+ C_n b^4 \int_{\R^n} |u_t(x,t)|^2 dx 
\end{aligned}
\end{equation}
for $t_*-(\lambda^2/2)\leq t<0$ and $\lambda\leq a<b\leq 1$, 
where \eqref{eq:annL26} follows 
from the definitions of $H_\lambda$ and $h_\lambda$ 
and from \eqref{eq:excess6}.

\subsection{Exclusion of atomic defects}\label{sec:exatom6}
We continue to use the notation of Subsection \ref{sec:flow6}. 
In particular, $\Lambda>0$ is still assumed  
and $\lambda(t)$ satisfies \eqref{eq:scale6} and \eqref{eq:posilam6}. 
To prove Proposition \ref{pro:noatom6}, 
we define an appropriate sequence of times $t_{0,k}$. 
Let $K>16$. 
Since $\lambda(-1)>0$ by \eqref{eq:posilam6}, 
there exists $\underline{k}\geq 1$ such that 
$0<K^{-k} < \lambda(-1)$ for all $k\geq \underline{k}$. 
For $k\geq \underline{k}$, we define 
\[
	t_{0,k}:= 
	\sup\{ t\in [-1,0); \lambda(t) \geq K^{-k} \}. 
\]
We claim that 
\begin{equation}\label{eq:claim6}
	P(\lambda(t_{0,k}), t_{0,k}) \geq \eps, \quad 
	\lambda(t) < K^{-k} \leq \lambda(t_{0,k}) \mbox{ for }t_{0,k}<t<0, 
\end{equation}
where $P$ is given by \eqref{eq:Pdef}. Let $k\geq \underline{k}$ and set 
\[
	S_k:= \{(r,s); -1\leq s<0, 
	K^{-k} \leq r \leq \omega\sqrt{-s}, P(r,s)\geq \eps\}, 
\]
where $S_k\neq \emptyset$ by \eqref{eq:lamdef}. 
Since $S_k\subset [K^{-k},\omega] \times [-1, -K^{-2k}\omega^{-2}]$, 
we see that $S_k$ is compact and that 
$\overline{s}:=\max\{ s; (r,s)\in S_k\}$ exists. 
Similarly, the set 
$\{(r,s); t\leq s<0, 
\lambda(t)/2 \leq r \leq \omega\sqrt{-s}, P(r,s)\geq \eps\}$ 
is nonempty and compact. Thus, the supremum in \eqref{eq:lamdef} is attained. 
In the case $-1\leq t\leq \overline{s}$, 
for $\overline{r}$ satisfying $(\overline{r},\overline{s})\in S_k$, 
we have 
$t\leq \overline{s}<0$, $\overline{r}\leq \omega\sqrt{-\overline{s}}$ 
and $P(\overline{r},\overline{s})\geq \eps$. 
Then, we see from \eqref{eq:lamdef} that 
$\lambda(t)\geq \overline{r} \geq K^{-k}$ if $-1\leq t\leq \overline{s}$. 
In the case $\overline{s}< t<0$, we have $\lambda(t)<K^{-k}$. 
Indeed, if not, then the attainability of the supremum in \eqref{eq:lamdef} 
implies that 
there exists $t\leq s<0$ satisfying 
$K^{-k}\leq \lambda(t) \leq \omega\sqrt{-s}$ and $P(\lambda(t),s)\geq \eps$, 
and so $(\lambda(t),s)\in S_k$. 
This contradicts the maximality of $\overline{s}$. 
Thus, $\lambda(t)<K^{-k}$ if $\overline{s}< t<0$. 
In summary, 
\[
	\lambda(t)\geq K^{-k}
	\mbox{ if }-1\leq t\leq \overline{s}, \quad 
	\lambda(t)<K^{-k} \mbox{ if } \overline{s}< t<0. 
\]
Hence the supremum in the definition of $t_{0,k}$ 
is attained at $\overline{s}=t_{0,k}$. Thus, 
$\lambda(t) < K^{-k} \leq \lambda(t_{0,k})$ for $t_{0,k}<t<0$. 
On the other hand, since $\lambda(t_{0,k})\geq K^{-k}>0$, 
we see from \eqref{eq:lamdef} that 
there exists $t_{0,k}\leq \underline{s}<0$ satisfying 
$K^{-k}\leq \lambda(t_{0,k})\leq \omega\sqrt{-\underline{s}}$ and 
$P(\lambda(t_{0,k}),\underline{s})\geq \eps$. 
In particular, $(\lambda(t_{0,k}),\underline{s})\in S_k$. 
Then the maximality of $\overline{s}$ gives 
$t_{0,k}\leq \underline{s} \leq \overline{s}=t_{0,k}$, 
and so $\underline{s}=t_{0,k}$ and 
$P(\lambda(t_{0,k}),t_{0,k})\geq \eps$. 
The claim follows.

From $S_k\subset S_{k+1}$ and $t_{0,k}=\max\{ s; (r,s)\in S_k\}$, 
it follows that $t_{0,k}$ is nondecreasing. 
Since $\lambda(t)>0$ for $-1\leq t<0$ by \eqref{eq:posilam6}, 
the definition of $t_{0,k}$ gives $t_{0,k}\to0$ as $k\to\infty$.
This together with \eqref{eq:scale6} yields  
$\lambda(t_{0,k})=o(\sqrt{-t_{0,k}})$ as $k\to\infty$. 
Moreover, since the intervals $(t_{0,k},t_{0,k+1})$ are 
mutually disjoint and 
$\int_{-1}^0 ( 1 + 
\int_{\R^n} |u_t(x,t)|^2 dx ) dt < \infty$, 
we can see from a simple contradiction argument that 
there exists a subsequence of indices $k$ satisfying  
\begin{equation}\label{eq:cheap6}
	k \int_{t_{0,k}}^{t_{0,k+1}} 
	\left( 1 + \int_{\R^n} |u_t(x,t)|^2 dx \right) dt
	\to 0 \quad \mbox{ as }k\to\infty, 
\end{equation}
where $t_{0,k+1}$ denotes the next term in the original sequence 
and the choice of the subsequence depends on $K>16$. 
In what follows, we write $\lambda_k:= \lambda(t_{0,k})$.

We recall that, in the proof of Proposition \ref{pro:exatom}, 
we used $I_k=[t_{0,k}-r_{0,k}^2,t_{0,k}]$ to detect concentration. 
In this subsection, $[t_{0,k}-\lambda_k^2,t_{0,k}]$ plays the same role.
To rescale $[t_{0,k}-\lambda_k^2,t_{0,k}]$ to $[-1,0]$, 
we define 
\[
	\tilde u_k (y,s):= \lambda_k^\frac{2}{p-1} 
	u(\lambda_k y, t_{0,k} + \lambda_k^2 s). 
\]
Under this rescaling, the concentration condition becomes 
\begin{equation}\label{eq:concentration6}
	\int_{-1}^0\int_{A_1}
	(|\nabla\tilde u_k|^2+|\tilde u_k|^{p+1}) dyds
	=P(\lambda_k,t_{0,k})\geq\eps, 
\end{equation}
where we used \eqref{eq:claim6}. 
We note that $\tilde u_k$ satisfies 
\begin{equation}\label{eq:eqtiluk6}
	\partial_s \tilde u_k - \Delta \tilde u_k 
	= |\tilde u_k|^{p-1} \tilde u_k
	\quad \mbox{ in }\R^n\times 
	\left( \frac{\tref -t_{0,k}}{\lambda_k^2},  -\frac{t_{0,k}}{\lambda_k^2}
	\right), 
\end{equation}
where $- t_{0,k}/\lambda_k^2 \to \infty$ as $k\to\infty$, 
since $\lambda_k = o(\sqrt{-t_{0,k}})$. 
Moreover, 
\begin{equation}\label{eq:dissconv6}
	\int_{-1}^{-\frac{t_{0,k}}{\lambda_k^2}} 
	\int_{\R^n} |\partial_s \tilde u_k |^2 dyds 
	= \int_{t_{0,k}-\lambda_k^2}^0 \int_{\R^n} |u_t|^2 dxdt \to 0. 
\end{equation}

To define a local moment, 
we take $\phi_1\in C_0^\infty(\R^n)$ 
such that $\phi_1$ is radially symmetric, 
$0\leq \phi_1\leq 1$, 
$\phi_1(x)=1$ for $|x|<1$ 
and $\phi_1(x)=0$ for $|x|\geq2$. 
Set $\phi_*(y):= \phi_1(y/(2K))$. Define the local moment of $\tilde u_k$ by 
\begin{equation}\label{eq:locM6}
	\cM_{\phi_*}^k(s):= 
	\int_{\R^n} \left( \frac{|y|^2}{4} |\nabla \tilde u_k(y,s)|^2 
	- \frac{|y|^2 |\tilde u_k(y,s)|^{p+1}}{2(p+1)} 
	-\frac{|\tilde u_k(y,s)|^2}{p-1} \right) \phi_* dy, 
\end{equation}
where this is an analog to \eqref{eq:defMphi}. 
We remark that the identities 
in Lemmas \ref{lem:quasimono} and \ref{lem:momid} 
also hold for $\cM_{\phi_*}^k(s)$. 
Set 
\[
	I_{e,k}:= \left[ 
	\frac{t_{0,k+1}-t_{0,k}}{\lambda_k^2} - \frac{1}{2K^2}, 
	\frac{t_{0,k+1}-t_{0,k}}{\lambda_k^2} - \frac{1}{4K^2} \right]. 
\]
We remark that $s\in I_{e,k}$ corresponds to 
$t\in J_{e,k}:=[t_{0,{k+1}}-\lambda_k^2/(2K^2), t_{0,{k+1}}-\lambda_k^2/(4K^2)]$ 
and that $I_{e,k}\subset [-1,-t_{0,k}/\lambda_k^2)$, since 
$J_{e,k}\subset [t_{0,k}-\lambda_k^2, 0)$ by $t_{0,k}\leq t_{0,{k+1}}<0$. 
Then, we give estimates for $\cM_{\phi_*}^k(s)$.

\begin{lemma}\label{lem:ends6}
Let $K>16$ and $s_*:=(24K)^2$. Then,  
\[
\begin{aligned}
	&\sup_{s,s'\in [-1,s_*]} |\cM_{\phi_*}^k(s) - \cM_{\phi_*}^k(s')| 
	\to 0 \quad \mbox{ as }k\to\infty, \\
	&\cM_{\phi_*}^k(s_*) \geq \frac{\eps}{16n} - \frac{C}{K^2} - o(1) 
	\quad \mbox{ as }k\to\infty. 
\end{aligned}
\]
Moreover, there exists  $s_{e,k}\in I_{e,k}$ such that 
\[
	\cM_{\phi_*}^k(s_{e,k}) \leq \frac{C}{K^2} + o(1) 
	\quad \mbox{ as }k\to\infty. 
\]
The above $C>0$ is independent of $k$ and $K$. 
In addition, $o(1)$ is a nonnegative quantity 
which converges to $0$ as $k\to\infty$ for each fixed $K$. 
\end{lemma}

\begin{proof}
Testing \eqref{eq:eqtiluk6} by $(1/2) |y|^2 (\partial_s \tilde u_k) \phi_*$, 
we find that 
\[
\begin{aligned}
	\frac{d\cM_{\phi_*}^k}{ds} (s) 
	&= -\frac{1}{2} \int |y|^2 |\partial_s \tilde u_k|^2 \phi_* 
	-\frac{2}{p-1} \int \tilde u_k (\partial_s \tilde u_k) \phi_* \\
	&\quad 
	-\int (\partial_s \tilde u_k) 
	\left( y \phi_* + \frac{|y|^2}{2} \nabla \phi_* \right) 
	\cdot \nabla \tilde u_k, 
\end{aligned}
\]
where $\int(\cdots)=\int_{\R^n}(\cdots) dy$. 
Since $\phi_*(y)=\phi_1(y/(2K))$, we have 
\[
	|y|^2 \phi_* \leq 16K^2, \quad 
	\left| y \phi_* + \frac{|y|^2}{2} \nabla \phi_*\right| 
	\leq 
	4K|\phi_*| + 8K^2 \left| \nabla \phi_*\right| 
	\leq 
	CK, 
\]
where $C>0$ depends on $\phi_1$ 
and is independent of $k$ and $K$. 
Thus, for sufficiently large $k$, 
by H\"older's inequality, 
Lemma \ref{lem:locMorrey} and 
\eqref{eq:dissconv6} with $s_*\leq -t_{0,k}/\lambda_k^2$, 
\[
\begin{aligned}
	\int_{-1}^{s_*} \left| \frac{d\cM_{\phi_*}^k}{ds} \right|
	&\leq  C_K \int_{-1}^{s_*} \int_{B_{4K}(0)} |\partial_s \tilde u_k|^2 
	+C_K \int_{-1}^{s_*} \int_{B_{4K}(0)} |\tilde u_k| |\partial_s \tilde u_k| \\
	&\quad 
	+C_K \int_{-1}^{s_*} \int_{B_{4K}(0)} |\partial_s \tilde u_k| 
	|\nabla \tilde u_k| \\
	&\leq 
	C_K \int_{-1}^{s_*} \int_{B_{4K}(0)} |\partial_s \tilde u_k|^2 
	+C_K \left( \int_{-1}^{s_*} \int_{B_{4K}(0)} 
	|\partial_s \tilde u_k|^2 \right)^\frac{1}{2} 
	\to 0
\end{aligned}
\]
as $k\to\infty$,  where $C_K>0$ depends on $K$ and 
is independent of $k$. 
This implies the desired convergence property.

We give lower bounds. 
From Lemma \ref{lem:momid}, 
$\phi_* =1$ in $A_1=\{1/2\leq |y|\leq 1\}$, 
Young's inequality and 
$\supp(|\nabla \phi_*| + |\Delta \phi_*|)\subset \{ 2K \leq |y|\leq 4K\}$, 
it follows that 
\[
\begin{aligned}
	\cM_{\phi_*}^k(s) 
	&= 
	\frac{1}{4n} \int |y|^2 (|\nabla \tilde u_k|^2 + |\tilde u_k|^{p+1}) \phi_* 
	+\frac{1}{4} \int |\tilde u_k|^2 \phi_*  \\
	&\quad 
	-\frac{n-1}{4n} \int |y|^2 \tilde u_k (\partial_s \tilde u_k) \phi_*
	+\frac{n-1}{8n} \int |\tilde u_k|^2
	(4y\cdot \nabla \phi_* + |y|^2 \Delta \phi_*) \\
	&\geq 
	\frac{1}{16n} \int_{A_1} (|\nabla \tilde u_k|^2 + |\tilde u_k|^{p+1})  
	- C_K \int_{|y|\leq 4K} |\partial_s \tilde u_k|^2 
	-C \int_{2K\leq |y|\leq 4K} |\tilde u_k|^2. 
\end{aligned}
\]
By \eqref{eq:concentration6}, \eqref{eq:dissconv6} 
and the scale back to the original variables with $p=p_S$, 
\[
	\int_{-1}^0 \cM_{\phi_*}^k(s) ds 
	\geq 
	\frac{\eps}{16n} - o(1)
	-C\lambda_k^{\frac{4}{p-1}-n-2} \int_{t_{0,k}-\lambda_k^2}^{t_{0,k}} 
	\int_{2K\lambda_k \leq |x|\leq 4K \lambda_k} |u|^2 dxdt. 
\]

Since $2\lambda_k\leq 2K\lambda_k<4K \lambda_k \leq 1$
by $\lambda_k\to0$, 
we can apply \eqref{eq:annL26} to see that 
\[
\begin{aligned}
	&\lambda_k^{\frac{4}{p-1}-n-2} \int_{t_{0,k}-\lambda_k^2}^{t_{0,k}} 
	\int_{2K\lambda_k \leq |x|\leq 4K \lambda_k} |u|^2 dxdt
	\leq 
	\lambda_k^{\frac{4}{p-1}-n}
	C_n (2K\lambda_k)^{4-n} (2\lambda_k)^{n-2}  \\
	&\quad 
	+ \lambda_k^{\frac{4}{p-1}-n} C_n (4K \lambda_k)^n 
	+ \lambda_k^{\frac{4}{p-1}-n-2} C_n (4K \lambda_k)^4 
	\int_{t_{0,k}-\lambda_k^2}^{t_{0,k}} \int_{\R^n} |u_t|^2 dxdt \\
	&\leq 
	\frac{C}{K^{n-4}} + o(1) + C_K
	\int_{-1}^0 \int_{\R^n} |\partial_s \tilde u_k|^2 dyds
	= \frac{C}{K^{n-4}} + o(1), 
\end{aligned}
\]
where we used $p=p_S$ and \eqref{eq:dissconv6}. 
Therefore, the convergence property in the first part of this proof 
with $n=6$ yields the desired lower bound. 
Indeed, 
\[
	\cM_{\phi_*}^k(s_*) = \int_{-1}^0 \cM_{\phi_*}^k(s_*) ds 
	\geq \int_{-1}^0  \cM_{\phi_*}^k(s) ds - o(1)
	\geq 
	\frac{\eps}{16n} - \frac{C}{K^2}- o(1). 
\]

We consider upper bounds. 
Eliminating the gradient terms from the two equalities 
in the proof of Lemma \ref{lem:momid} and 
using Young's inequality, we have 
\[
\begin{aligned}
	\cM_{\phi_*}^k(s)
	&=
	\frac{p-1}{4(p+1)} 
	\int |y|^2 |\tilde u_k|^{p+1} \phi_* 
	+\left( \frac{n}{4} - \frac{1}{p-1} \right)
	\int |\tilde u_k|^2 \phi_* \\
	&\quad -\frac{1}{4} \int |y|^2 \tilde u_k (\partial_s \tilde u_k) \phi_* 
	+\frac{1}{8} \int |\tilde u_k|^2 (4y\cdot \nabla \phi_* 
	+|y|^2 \Delta \phi_* ) \\
	&\leq 
	C \int_{|y|\leq 4K} ( |y|^2 |\tilde u_k|^{p+1} +|\tilde u_k|^2)
	 + CK^4 \int_{\R^n} |\partial_s \tilde u_k|^2. 
\end{aligned}
\]
Then, $I_{e,k}\subset [-1,-t_{0,k}/\lambda_k^2)$, 
$|I_{e,k}|=1/(4K^2)$ and \eqref{eq:dissconv6} yield
\[
\begin{aligned}
	&\frac{1}{|I_{e,k}|}\int_{I_{e,k}} \cM_{\phi_*}^k(s) ds
	\leq 
	\frac{C}{|I_{e,k}|} \int_{I_{e,k}} 
	\int_{|y|\leq 4K} ( |y|^2 |\tilde u_k|^{p+1} +|\tilde u_k|^2)
	+ o(1)  \\
	&\leq 
	C K^2\int_{I_{e,k}} \int_{K^{-1} \leq |y|\leq 4K} 
	( |y|^2 |\tilde u_k|^{p+1} +|\tilde u_k|^2) 
	+ C K^2\int_{I_{e,k}} \int_{|y|\leq K^{-1}} (\cdots) + o(1) \\
	&=: 
	C K^2 (\tilde I_{1,k} + \tilde I_{2,k}) + o(1). 
\end{aligned}
\]

Let us estimate $\tilde I_{1,k}$ and $\tilde I_{2,k}$. 
As for $\tilde I_{1,k}$, 
by scaling back to the original variables, 
using \eqref{eq:small6} with $\lambda=K^{-1}\lambda_k$, 
applying \eqref{eq:annL26} 
with $\lambda=K^{-1}\lambda_k\leq a=K^{-1}\lambda_k<b=4K\lambda_k \leq1$, 
and then by $p=p_S$, $I_{e,k}\subset [-1,-t_{0,k}/\lambda_k^2)$ 
and \eqref{eq:dissconv6},  we see that 
\[
\begin{aligned}
	\tilde I_{1,k} &\leq 
	\lambda_k^{\frac{4}{p-1}-n-2} (\delta^{p-1}+1)
	\int_{t_{0,{k+1}}-\frac{\lambda_k^2}{2K^2}}
	^{t_{0,{k+1}}-\frac{\lambda_k^2}{4K^2}} 
	\int_{K^{-1}\lambda_k \leq |x|\leq 4K\lambda_k} |u|^2 dxdt \\
	&\leq 
	C\lambda_k^{\frac{4}{p-1}-n-2} \frac{\lambda_k^2}{K^2} 
	(K^{-1}\lambda_k)^{4-n} (K^{-1}\lambda_k)^{n-2} 
	+ C\lambda_k^{\frac{4}{p-1}-n-2} \frac{\lambda_k^2}{K^2} 
	(4K \lambda_k)^n \\
	&\quad 
	+C\lambda_k^{\frac{4}{p-1}-n-2} (4K \lambda_k)^4
	\int_{t_{0,{k+1}}-\frac{\lambda_k^2}{2K^2}}
	^{t_{0,{k+1}}-\frac{\lambda_k^2}{4K^2}} 
	\int_{\R^n} |u_t|^2 dxdt \\
	&\leq 
	\frac{C}{K^4} + C_K \lambda_k^\frac{4}{p-1} 
	+ C_K
	\int_{-1}^{-\frac{t_{0,k}}{\lambda_k^2}} 
	\int_{\R^n} |\partial_s \tilde u_k|^2 dyds 
	= \frac{C}{K^4} + o(1). 
\end{aligned}
\]
As for $\tilde I_{2,k}$, 
from H\"older's inequality  
and the same argument as in Lemma \ref{lem:locMorrey} 
with the scaling invariance of $A$ in Remark \ref{rem:Ainv}, 
and then from $p=p_S$, it follows that 
\[
\begin{aligned}
	\tilde I_{2,k} &\leq 
	\frac{1}{K^2} \int_{I_{e,k}} \int_{|y|\leq K^{-1}} |\tilde u_k|^{p+1}   
	+ C (K^{-n-2})^\frac{p-1}{p+1} 
	\left( \int_{I_{e,k}} \int_{|y|\leq K^{-1}} 
	|\tilde u_k|^{p+1} \right)^\frac{2}{p+1} \\
	&\leq 
	\frac{1}{K^2} \times \frac{C_A}{K^2}     
	+ C (K^{-n-2})^\frac{p-1}{p+1} 
	\left( \frac{C_A}{K^2}    \right)^\frac{2}{p+1}
	\leq 
	\frac{C}{K^4}. 
\end{aligned}
\]
Hence the above estimates yield 
\[
\begin{aligned}
	\frac{1}{|I_{e,k}|}\int_{I_{e,k}} \cM_{\phi_*}^k(s) ds
	\leq \frac{C}{K^2} + o(1). 
\end{aligned}
\]
By the pigeonhole principle, 
there exists $s_{e,k} \in I_{e,k}$ such that 
the desired upper bound holds. 
The lemma follows. 
\end{proof}

By Lemma \ref{lem:ends6}, for each sufficiently large $K$, 
along the subsequence satisfying \eqref{eq:cheap6} and depending on $K$, 
we can show that 
\begin{equation}\label{eq:afters6}
	\mbox{$s_{e,k}>s_*$ holds for all sufficiently large $k$}. 
\end{equation}
Indeed, if not, then for arbitrarily large $K$, 
there exists a further subsequence such that 
$-1<s_{e,k}\leq s_*$ for all $k$. 
Thus, Lemma \ref{lem:ends6} gives 
\[
	\frac{\eps}{16n} - \frac{C}{K^2} - o(1)
	\leq \cM_{\phi_*}^k(s_*) 
	\leq \cM_{\phi_*}^k(s_{e,k}) + o(1) 
	\leq \frac{C}{K^2} + o(1), 
\]
where $C>0$ is independent of $k$ and $K$. 
Letting $k\to\infty$ and then $K\to\infty$, 
we obtain a contradiction. 
In what follows, we fix $K>16$ so large that \eqref{eq:afters6} holds 
and consider sufficiently large $k$.

Since Lemma \ref{lem:ends6} is not enough 
to compare $\cM_{\phi_*}^k(s_*)$ and $\cM_{\phi_*}^k(s_{e,k})$ 
under \eqref{eq:afters6}, 
we prepare several estimates for this comparison. 
On the analogy of Section \ref{sec:mom} 
(see just above \eqref{eq:phipsidef} particularly), 
we define 
\begin{equation}\label{eq:cut6}
	r_c(s) := \min\left\{ 
	\frac{1}{12} \sqrt{s}, 
	\frac{1}{12} \sqrt{s_*+s_{e,k}-s}, 
	\frac{1}{12} (K^3 k s)^\frac{1}{n-2} 
	\right\}  (\geq 2K)
\end{equation}
for $s_* \leq s \leq s_{e,k}$, 
where $r_c(s)$ is smooth except possibly at two corners. 
For $s_{e,k}\in I_{e,k}$, set $t_{e,k}:=t_{0,k}+\lambda_k^2 s_{e,k}$. 
By $s_{e,k}>s_*=(24 K)^2$ and $s_{e,k}\in I_{e,k}$, 
we have  $-1\leq t_{0,k}< t_{e,k}< t_{0,k+1}<0$. 
The definition of $I_{e,k}$ and \eqref{eq:claim6} yield  
\begin{equation}\label{eq:logsek6}
	s_{e,k} < \frac{t_{0,k+1} - t_{0,k}}{\lambda_k^2} 
	\leq \frac{1}{\lambda_k^2} \leq K^{2k}, 
	\quad 
	\log s_{e,k} \leq 2k \log K. 
\end{equation}
These together with \eqref{eq:cut6}, \eqref{eq:cheap6} and $n=6$ give 
the following uniform estimates: 
\begin{align}
	&\label{eq:radii6}
	\int_{s_*}^{s_{e,k}} r_c^{2-n} ds 
	\leq 
	C\int_{s_*}^\infty s^{1-\frac{n}{2}} ds 
	+ \frac{C}{K^3 k}\int_{s_*}^{s_{e,k}} \frac{ds}{s} 
	\leq \frac{C}{K^2}, \\
	&\label{eq:radiisup6} 
	\sup_{s_* \leq s\leq s_{e,k}} \lambda_k^2 r_c(s)^{n-2} 
	\leq K^3 k (t_{0,k+1}-t_{0,k}) \to 0, \\
	&\label{eq:disradii6}
	k \sup_{s_* \leq s' \leq s_{e,k}} 
	\int_{s'/2}^{s'} \int_{\R^n} |\partial_s \tilde u_k|^2 dyds 
	\leq k\int_{t_{0,k}}^{t_{0,k+1}} \int_{\R^n} |u_t|^2 dxdt \to 0, 
\end{align}
as $k\to\infty$ for each fixed $K$, 
where $C>0$ is independent of $k$ and $K$.

We will apply Lemma \ref{lem:anncompare6}. 
For $K\leq r=|y| \leq 2r_c(s)$ and $s_*\leq s \leq s_{e,k}$,  
by $r>1$ and \eqref{eq:radiisup6} with $n=6$, we observe that 
\[
	\lambda_k r \leq \lambda_k r^2 
	\leq \sup_{s_*\leq s\leq s_{e,k},\; K\leq r\leq 2r_c(s)} 
	\lambda_k r^2
	\leq 4 \sup_{s_*\leq s\leq s_{e,k}} \lambda_k r_c(s)^2
	\to 0 
\]
as $k\to\infty$. 
Thus, $\lambda_k r\leq \lambda_k r^2<2/3$ 
and $\lambda_k^{2/(p-1)} < r^{-4/(p-1)}$
for sufficiently large $k$ depending only on $K$. 
Since $r\leq 2r_c(s)\leq \sqrt{s}/6$ by \eqref{eq:cut6}, 
setting $x=\lambda_k y$, $t_*=t_{0,k}$ and $t=t_{0,k}+\lambda_k^2 s$ 
yields 
$2\lambda_k \leq |x| \leq \min\{ 2/3, \sqrt{t-t_*}/6\}$. 
Then by Lemma \ref{lem:anncompare6} with $\lambda=\lambda_k$ and the rescaling, 
for $K\leq |y| \leq 2r_c(s)$ and $s_*\leq s \leq s_{e,k}$, 
\begin{equation}\label{eq:point6}
\begin{aligned}
	&|\tilde u_k(y,s)| + |y| |\nabla \tilde u_k(y,s)| 
	+ |y|^2 |\partial_s \tilde u_k(y,s)|  \\
	&\leq 
	C_n |y|^{-\frac{4}{p-1}} 
	+ C_n s^{-\frac{1}{p-1} }
	\left( \int_{s/2}^s \int_{\R^n} 
	|\partial_s \tilde u_k(y',s')|^2  dy' ds' \right)^\frac{1}{2}. 
\end{aligned}
\end{equation}

On the analogy of \eqref{eq:phipsidef}, 
we define $\phi(y,s):= \phi_1(y/r_c(s))$ 
with the transition layer 
$\Omega_s:= \{y;  r_c(s) \leq |y| \leq 2r_c(s)\}$. 
For $y\in \R^n$ and 
$s_*\leq s \leq s_{e,k}$, we also define 
\[
	\psi(y,s):= 
	\left\{ 
	\begin{aligned}
	&\left( \phi(y,s) - \phi_1\left( \frac{y}{K} \right) \right) 
	\log \frac{2r_c(s)}{|y|} &&\mbox{ if }y\in \R^n\setminus \{0\}, \\
	&0 &&\mbox{ if }y=0. 
	\end{aligned}
	\right.
\]
By \eqref{eq:cut6}, $s_*=(24 K)^2$ and $\phi_*(y)=\phi_1(y/(2K))$, 
we note that 
\begin{equation}\label{eq:phirelation6}
	r_c(s_*)=r_c(s_{e,k})=2K, \quad \phi(\cdot,s_*)=\phi(\cdot,s_{e,k})=\phi_*. 
\end{equation}
Similarly to \eqref{eq:nabphi} and \eqref{eq:phit}, 
we can check that 
\[
	r_c(s) |\nabla \phi(y,s)| 
	+ r_c(s)^2 |\Delta \phi(y,s)|
	+ r_c(s)^2 |\phi_s(y,s)| \leq C \chi_{\Omega_s}(y)
\]
for $y\in \R^n$ and $s_* \leq s \leq s_{e,k}$ 
except possibly at two corners of $r_c(s)$, 
where $C>0$ is independent of $k$ and $K$. 
We observe from $2r_c(s) \leq \sqrt{s}/6$ with \eqref{eq:logsek6} that 
\begin{equation}\label{eq:supppsi6}
	\supp \psi(\cdot,s) \subset \{ y; K \leq |y| \leq 2r_c(s)\}, 
	\quad 
	0\leq  \psi \leq \log \frac{\sqrt{s}}{6K} \leq k\log K. 
\end{equation}
By using the above estimates, 
we give the following comparison estimate:

\begin{lemma}\label{lem:compare6}
Under \eqref{eq:afters6}, there exists $C>0$ 
independent of $k$ and $K$ such that 
\[
	\cM_{\phi_*}^k(s_*)\leq\cM_{\phi_*}^k(s_{e,k})
	+ \frac{C}{K^2}+o(1)
	\quad \mbox{ as }k\to\infty, 
\]
where $o(1)$ has the same meaning as in Lemma \ref{lem:ends6}. 
\end{lemma}

\begin{proof}
In view of \eqref{eq:phirelation6}, 
we define $\cM_\phi^k(s)$ 
by \eqref{eq:locM6} with $\phi_*$ replaced by $\phi$. 
From the same computations as those 
just above \eqref{eq:forupperM}, it follows that 
\[
\begin{aligned}
	-\frac{d\cM_\phi^k}{ds} (s) 
	&\leq \frac{1}{2} \int |y|^2 |\partial_s \tilde u_k|^2 \phi \\
	&\quad + \frac{C}{r_c(s)^2} 
	\int_{\Omega_s} (  |y|^2 |\nabla \tilde u_k|^2 
	+ |y|^2  |\tilde u_k|^{p+1} + |\tilde u_k|^2 
	+ |y|^4 |\partial_s \tilde u_k|^2) dy 
\end{aligned}
\]
except possibly at the two corners of $r_c$, 
where $\int (\cdots) = \int_{\R^n} (\cdots) dy$.  
For $y\in \Omega_s$ and $s_*\leq s \leq s_{e,k}$ 
with $s_*=(24K)^2$, 
we see from \eqref{eq:point6}, \eqref{eq:cut6}, \eqref{eq:disradii6} 
and $p=p_S=2$ that 
$|y|^2 |\tilde u_k (y,s)|^{p+1} \leq 
( Cr_c(s)^{-2} + C(\sqrt{s})^2 s^{-1/(p-1)} k^{-1/2})|\tilde u_k|^2 
\leq C|\tilde u_k|^2$. 
Thus, again by \eqref{eq:point6} and \eqref{eq:cut6} 
with $n=6$ and $|\Omega_s|\leq C r_c(s)^6$, 
\begin{equation}\label{eq:forupperM6}
\begin{aligned}
	-\frac{d\cM_\phi^k}{ds} (s) 
	&\leq 
	\frac{1}{2} \int |y|^2 |\partial_s \tilde u_k|^2 \phi 
	 + \frac{C}{r_c(s)^2} \int_{\Omega_s}  r_c(s)^{-8}  dy \\
	&\quad + \frac{C}{r_c(s)^2} 
	\int_{\Omega_s} s^{-2} \int_{s/2}^s \int_{\R^n} 
	|\partial_s \tilde u_k(y',s')|^2  dy' ds' dy \\
	&\leq 
	\frac{1}{2} \int |y|^2 |\partial_s \tilde u_k|^2 \phi 
	+ \frac{C}{r_c(s)^4} 
	+ \frac{C K^3 k}{s} 
	\int_{s/2}^s \int_{\R^n} 
	|\partial_s \tilde u_k|^2  dy' ds'. 
\end{aligned}
\end{equation}

We see from \eqref{eq:-x4nabutmid} with $n=6$ that 
\begin{equation}\label{eq:y4dis6}
\begin{aligned}
	\frac{1}{2} \frac{d}{ds} 
	\int |y|^4 |\partial_s \tilde u_k|^2 \psi 
	&= 
	- \int |y|^4 \left| \nabla (\partial_s \tilde u_k) 
	+ 4 \frac{y}{|y|^2} \partial_s \tilde u_k \right|^2 \psi  \\
	&\quad 
	+\frac{1}{2} \int |y|^4 |\partial_s\tilde u_k|^2 
	(\psi_s + \Delta \psi + 2p |\tilde u_k|^{p-1} \psi)
	. 
\end{aligned}
\end{equation}
Unlike in the case $n\geq 7$, 
we need to extract a negative contribution 
from the second term on the right-hand side. 
The logarithmic correction in the definition of $\psi$ 
makes this possible. 
Indeed, by considering the following five cases: 
(i) $|y|<K$; 
(ii) $K\leq |y| \leq 2K$; 
(iii) $2K \leq |y| \leq r_c(s)$; 
(iv) $r_c(s)\leq |y| \leq 2r_c(s)$; 
(v) $|y|>2r_c(s)$, we can see that 
\begin{equation}\label{eq:log6}
	|y|^4 (\psi_s + \Delta\psi + 2p |\tilde u_k|^{p-1}\psi )
	\leq -|y|^2 \phi + C_K k + C r_c(s)^2 \chi_{\Omega_s}. 
\end{equation}
Here, (iii) is the most delicate case. 
In this case, \eqref{eq:log6} follows from the facts that 
$\phi=1$, $\psi=\log(2 r_c(s)/|y|)$, 
$|y|^4 |\psi_s| = |y|^4 |r_c'(s)|/r_c(s) \leq |y|^2\phi$, 
$|y|^4 \Delta \psi = - 4 |y|^2 \phi$ and that, 
by \eqref{eq:point6}, \eqref{eq:supppsi6}, 
$|y|^2 \psi \leq Cr_c(s)^2 \leq Cs$ and \eqref{eq:disradii6} with $p=p_S=2$, 
\[
\begin{aligned}
	2p |y|^4 |\tilde u_k|^{p-1} \psi 
	&\leq 
	C \psi 
	+ \frac{C |y|^4 \psi}{s} 
	\left( \int_{s/2}^s \int_{\R^n} 
	|\partial_s \tilde u_k(y',s')|^2  dy' ds' \right)^\frac{p-1}{2}  \\
	&\leq 
	C_K k + \frac{C}{\sqrt{k}} |y|^2 \phi 
	\leq 
	C_K k + 2 |y|^2 \phi. 
\end{aligned}
\]

We see from \eqref{eq:y4dis6}, \eqref{eq:log6} and \eqref{eq:point6} 
with $n=6$ that 
\[
\begin{aligned}
	&\frac{1}{2} \frac{d}{ds} 
	\int |y|^4 |\partial_s \tilde u_k|^2 \psi 
	+ \frac{1}{2} \int |y|^2 |\partial_s\tilde u_k|^2 \phi 
	\leq 
	C_K k \int |\partial_s\tilde u_k|^2 
	+ C r_c(s)^2 \int_{\Omega_s} 
	|\partial_s\tilde u_k|^2 \\
	&\leq
	C_K k \int |\partial_s\tilde u_k|^2
	+ C r_c(s)^{-2} |\Omega_s|
	\left( r_c(s)^{-8}
	+ \frac{1}{s^2} \int_{s/2}^s \int_{\R^n}
	|\partial_{s'}\tilde u_k|^2 dy'ds' \right) \\
	&\leq
	C_K k \int |\partial_s\tilde u_k|^2
	+ \frac{C}{r_c(s)^4}
	+ \frac{CK^3 k}{s} \int_{s/2}^s \int_{\R^n}
	|\partial_{s'}\tilde u_k|^2 dy'ds'. 
\end{aligned}
\]
This together with \eqref{eq:forupperM6} shows that 
\[
\begin{aligned}
	&-\frac{d}{ds} \left( \cM_\phi^k(s) 
	- \frac{1}{2} \int |y|^4 |\partial_s \tilde u_k|^2 \psi  \right) \\
	&\leq 
	C_K k \int |\partial_s\tilde u_k|^2
	+ \frac{C}{r_c(s)^4} 
	+ \frac{C K^3 k}{s} 
	\int_{s/2}^s \int_{\R^n} 
	|\partial_s \tilde u_k|^2  dy' ds' 
\end{aligned}
\]
except possibly at the two corners of $r_c$. 
Therefore, we obtain the following estimate 
corresponding to \eqref{eq:Mphispre}: 
\begin{equation}\label{eq:Mphispre6}
\begin{aligned}
	\cM_\phi^k(s_*) 
	&\leq 
	\frac{1}{2} \int_{\R^n} 
	|y|^4 |\partial_s \tilde u_k(y,s_*)|^2 \psi(y,s_*) dy 
	+ \cM_\phi^k(s_{e,k}) \\
	&\quad 
	+ C_K k \int_{s_*}^{s_{e,k}} \int_{\R^n} |\partial_s\tilde u_k|^2 dyds
	+ C \int_{s_*}^{s_{e,k}} \frac{ds}{r_c(s)^4}  \\
	&\quad 
	+ C K^3 k \int_{s_*}^{s_{e,k}} \frac{1}{s} \int_{s/2}^s \int_{\R^n} 
	|\partial_s \tilde u_k(y',s')|^2  dy' ds' ds. 
\end{aligned}
\end{equation}

The left-hand side of \eqref{eq:Mphispre6} equals 
$\cM_{\phi_*}^k(s_*)$ by \eqref{eq:phirelation6}. 
For the first term on the right-hand side, 
by \eqref{eq:supppsi6} with $s=s_*=(24K)^2$, 
\eqref{eq:point6} and \eqref{eq:disradii6}, we have 
\[
	\frac{1}{2} \int_{\R^n} 
	|y|^4 |\partial_s \tilde u_k(y,s_*)|^2 \psi(y,s_*) dy 
	\leq 
	\frac{C}{K^2} + o(1). 
\]
The second term equals $\cM_{\phi_*}^k(s_{e,k})$ by \eqref{eq:phirelation6}. 
The third term converges to $0$ as $k\to\infty$ 
by the change of variables and \eqref{eq:cheap6}. 
We recall from \eqref{eq:radii6} with $n=6$ that 
the fourth term is bounded by $CK^{-2}$. 
By Fubini's theorem and \eqref{eq:cheap6}, 
the fifth term can be bounded by 
\[
\begin{aligned}
	&C K^3 k \int_0^{s_{e,k}} \frac{1}{s} \int_{s/2}^s \int_{\R^n} 
	|\partial_s \tilde u_k(y',s')|^2  dy' ds' ds \\
	&= 
	C K^3 k \int_0^{s_{e,k}} \int_{\R^n} 
	|\partial_s \tilde u_k(y',s')|^2  
	\int_{s'}^{\min\{ 2s', s_{e,k}\} } 
	\frac{ds}{s} dy'  ds' 
	\to 0 \quad \mbox{ as }k\to\infty. 
\end{aligned}
\]
Hence we obtain the desired estimate. 
\end{proof}

We are now in a position to prove Proposition \ref{pro:noatom6}. 

\begin{proof}[Proof of Proposition \ref{pro:noatom6}]
Since $\kappa =0$ is already proved 
in the first part of Subsection \ref{sec:flow6}, 
we show $\Lambda=0$. 
To obtain a contradiction, suppose that $\Lambda>0$. 
We fix a sufficiently large $K$ 
and extract a subsequence $t_{0,k}$ satisfying \eqref{eq:cheap6}. 
Then, \eqref{eq:afters6} holds, and so 
Lemmas \ref{lem:ends6} and \ref{lem:compare6} 
imply that 
\[
	\frac{\eps}{16n} - \frac{C}{K^2} - o(1)
	\leq 
	\cM_{\phi_*}^k(s_*) 
	\leq 
	\cM_{\phi_*}^k(s_{e,k}) + \frac{C}{K^2} + o(1)
	\leq
	\frac{C'}{K^2} + o(1) 
\]
for sufficiently large $k$, 
where $C,C'>0$ are independent of $k$ and $K$. 
Letting $k\to\infty$, and then $K\to\infty$, 
we obtain $\eps/(16n) \leq 0$, a contradiction. 
Therefore, $\kappa=0$ and $\Lambda=0$. 
The proof is complete. 
\end{proof}

\subsection{Proof of energy collapsing and critical norm blow-up}\label{sec:energy6}
We consider the initial value problem \eqref{eq:ivp}. 
Let us summarize basic properties concerning \eqref{eq:ivp}.

\begin{lemma}\label{lem:wellposed}
Let $n\geq3$, $p=p_S$ and $u_0\in \dot{H}^1(\R^n)$ 
(resp.~$u_0\in L^{p+1}(\R^n)$). 
Then there exists a unique mild solution 
\[
	u\in C([0,T_*); \dot{H}^1(\R^n)) 
	\quad \mbox{(resp.~$u\in C([0,T_*); L^{p+1}(\R^n))$)}
\]
with maximal existence time $0<T_*\leq \infty$. 
This solution $u$ belongs to 
$C^{2,1}(\R^n\times(0,T_*)) 
\cap L^\infty_\loc( (0,T_*); L^\infty(\R^n))$ 
and satisfies \eqref{eq:bddu}.
Moreover, if $T_*<\infty$, then 
blow-up occurs in the sense of \eqref{eq:blowup}. 
\end{lemma}

\begin{proof}
This lemma is standard. 
Existence, uniqueness and regularity follow from 
the same argument as in 
\cite[Theorems 1, 4]{BC96}, 
\cite[Proposition 2.1]{CMR17b} and  
\cite[Proposition 2.2]{Ha26}. 
See also \cite[Proposition 16.1 (i), (ii), Remark 16.2 (i), (ii)]{QS19} 
for maximal existence time. 
\end{proof}

Based on Proposition \ref{pro:noatom6} with Lemma \ref{lem:wellposed}, 
we prove Theorem \ref{th:energy6}. 

\begin{proof}[Proof of Theorem \ref{th:energy6}]
We first consider energy collapsing. 
For $n\geq7$, this follows from the type I estimate 
\eqref{eq:typeI} in Theorem \ref{th:typeI} 
and an adaptation of Du's argument \cite{Du19,Du19e} 
to the whole space. 
We note that the following proof also applies in the case $n\geq7$. 
Indeed, the conclusion of Proposition \ref{pro:noatom6} still holds, 
since $\kappa=0$ by the argument just before \eqref{eq:offaxis6} 
and $\Lambda=0$ by Proposition \ref{pro:exatom}. 
Thus, we focus on the case $n=6$.
Let $n=6$, $p=p_S=2$, $u_0\in \dot{H}^1(\R^n)$ and 
$u$ be the unique solution obtained in Lemma \ref{lem:wellposed}. 
Assume that the maximal existence time $T_*$ is finite. 
In what follows, we write $T=T_*<\infty$. 
Fix $0<\tref<T$. 
To obtain a contradiction, suppose that 
$\inf_{\tref\leq t<T} E(t) > -\infty$. 
Then the energy identity gives \eqref{eq:contraassum6}. 
Since $u$ satisfies \eqref{eq:blowup} by $T<\infty$, 
we can choose $x_j\in \R^n$ and $t_j \uparrow T$ 
such that $|u(x_j,t_j)|\to \infty$ as $j\to\infty$. 
Define $v_j(x,t):= u(x_j + x,t)$. 
By \eqref{eq:bddu} and parabolic regularity, 
a subsequence still denoted by $v_j$ converges to 
a function $v$ in $C^{2,1}_\loc(\R^n\times(0,T))$, 
which satisfies $v_t-\Delta v=|v|^{p-1}v$ in $\R^n\times(0,T)$. 
From Fatou's lemma and \eqref{eq:contraassum6}, 
it follows that 
\[
	\int_{\tref}^T \int_{\R^n} 
	|v_t|^2 dxdt \leq 
	\liminf_{j\to\infty} 
	\int_{\tref}^T \int_{\R^n} |\partial_t v_j|^2 dxdt 
	= \int_{\tref}^T \int_{\R^n} |u_t|^2 dxdt <\infty. 
\]
Therefore, we can apply Proposition \ref{pro:noatom6} to $v$.

Let $h,\eps_1>0$ be the constants 
in Proposition \ref{pro:back6} with $\delta=1$, 
where $h$ and $\eps_1$ depend only on $n$, $A$ and $\delta$.  
Let $\ell>0$ satisfy $\tref + 4\ell^2 < T$. 
Since $\tref + 4\ell^2 < t_j < T$ 
and $\ell^{2/(p-1)} |v_j(0,t_j)| = \ell^{2/(p-1)} |u(x_j, t_j)|>1$ 
for sufficiently large $j$, 
the contrapositive of Proposition \ref{pro:back6} gives 
\[
	\eps_1 < \ell^{-2} \int_{t_j -\ell^2}^{t_j-h \ell^2} 
	\int_{B_\ell(0)} ( |\nabla v_j|^2 + |v_j|^{p+1} ) dxdt. 
\]
Letting $j\to\infty$ with $v_j\to v$ in $C^{2,1}_\loc(\R^n\times(0,T))$ 
yields 
\begin{equation}\label{eq:epsreg6}
\begin{aligned}
	\eps_1 &\leq \ell^{-2} \int_{T -\ell^2}^{T-h \ell^2} 
	\int_{B_\ell(0)} ( |\nabla v|^2 + |v|^{p+1} ) dxdt \\
	&= 
	\int_{-1}^{-h} 
	\int_{B_1(0)} ( |\nabla \tilde v_\ell|^2 + |\tilde v_\ell|^{p+1} ) dyds, 
\end{aligned}
\end{equation}
where $\tilde v_\ell(y,s):=\ell^{2/(p-1)} v(\ell y, T+\ell^2 s)$. 
We apply Proposition \ref{pro:tflow} to $\tilde v_\ell$ 
with the help of Proposition \ref{pro:noatom6}. 
Then, there exists a subsequence still denoted by $\tilde v_\ell$ 
such that 
$|\nabla \tilde v_\ell|^2 dyds \to 0$ 
and $|\tilde v_\ell|^{p+1} dyds \to 0$  
weakly in $\cM(\R^n\times(-\infty,0))$ as $\ell\to0$. 
Hence by letting $\ell\to0$ in \eqref{eq:epsreg6}, 
we obtain $\eps_1\leq 0$, a contradiction. 
Therefore $\inf_{\tref\leq t<T} E(t) = -\infty$, 
and thus 
$\lim_{t\to T} E(t) = -\infty$.  
From the definition of $E$ in \eqref{eq:energy} 
and the Sobolev inequality in \eqref{eq:Sobolevineq}, 
it follows that 
\[
\begin{aligned}
	&\int_{\R^n} |u(x,t)|^{p+1} dx \geq -(p+1) E(t) \to \infty, \\
	&\int_{\R^n} |\nabla u(x,t)|^2 dx 
	\geq S^\frac{2}{n} \left( \int_{\R^n} |u(x,t)|^{p+1} dx 
	\right)^\frac{2}{p+1}  \to \infty, 
\end{aligned}
\]
as $t\to T$. 
In particular, energy collapsing occurs for $n=6$.

Finally, we prove critical norm blow-up 
in almost the same way as the proof of energy collapsing. 
For $n\geq7$, this follows 
from Mizoguchi--Souplet \cite{MS19} and Theorem \ref{th:typeI}. 
Thus, it remains to consider the case $n=6$. 
Let $u_0\in L^{p+1}(\R^n)$ and $0<\tref<T=T_*<\infty$. 
To obtain a contradiction, suppose that there exist 
a constant $M>0$ and a sequence $\tref<t_i'<T$ such that 
$t_i'\uparrow T$ and 
\begin{equation}\label{eq:Mdef6}
	\sup_{i\geq 1} \int_{\R^n} |u(x,t_i')|^{p+1} dx \leq M. 
\end{equation}
As above, we choose $x_j\in \R^n$ and $t_j\uparrow T$ 
such that $|u(x_j,t_j)| \to \infty$ as $j\to\infty$. 
We set $v_j(x,t):=u(x_j+x,t)$ and 
obtain a subsequential limit $v$ in $C^{2,1}_\loc(\R^n\times(0,T))$. 
For each fixed $i$, from Fatou's lemma, the translation invariance of 
the $L^{p+1}(\R^n)$ norm and \eqref{eq:Mdef6}, it follows that 
\begin{equation}\label{eq:Mdefv6}
	\int_{\R^n} |v(x,t_i')|^{p+1} dx 
	\leq 
	\liminf_{j\to\infty} \int_{\R^n} 
	|v_j(x,t_i')|^{p+1} dx 
	\leq M. 
\end{equation}

We derive the following bound for the local dissipation of $v$: 
\begin{equation}\label{eq:locdiss6}
	\int_{\tref}^T \int_{B_1(0)} |v_t|^2 dxdt <\infty. 
\end{equation}
Let $\tilde t>T$ and 
define the Giga--Kohn energy of $v$ centered at $(0,\tilde t)$ by 
\[
	\tilde{\cF}_{(0,\tilde t)}(\tau):=\int_{\R^n}
	\left( \frac{|\nabla v(x,t)|^2}{2} - \frac{|v(x,t)|^{p+1}}{p+1}
	+ \frac{|v(x,t)|^2}{2(p-1)(\tilde t-t)} \right)
	e^{-\frac{|x|^2}{4(\tilde t-t)}} dx
\]
for $\tref \leq t<T$ with $\tau=-\log(\tilde t-t)$. 
We note that the identities in \eqref{eq:gkmono} 
and \eqref{eq:dissiu} still hold for $t\in [\tref,t_i']$ 
with $\tau=-\log(\tilde t-t)$
even in the case $\tilde t>T$. 
Combining these identities 
with the definition of $\tilde \cF_{(0,\tilde t)}$ 
and \eqref{eq:Mdefv6}, we have  
\[
\begin{aligned}
	&\frac{1}{(\tilde t-\tref)^2} e^{-\frac{1}{4(\tilde t-T)}}
	\int_{\tref}^{t_i'} \int_{B_1(0)} 
	\left| (\tilde t-t)v_t(x,t) - \frac{x}{2} \cdot \nabla v(x,t)
	- \frac{v(x,t)}{p-1} \right|^2  dxdt \\
	&\leq 
	\int_{\tref}^{t_i'} \int_{\R^n} 
	\left| v_t - \frac{x}{2(\tilde t-t)} \cdot \nabla v
	- \frac{v}{(p-1)(\tilde t-t)} \right|^2 
	e^{-\frac{|x|^2}{4(\tilde t-t)}} dxdt  \\
	&=
	\tilde \cF_{(0,\tilde t)}(-\log(\tilde t-\tref))
	- \tilde \cF_{(0,\tilde t)}(-\log(\tilde t-t_i')) 
	\leq 
	\tilde \cF_{(0,\tilde t)}(-\log(\tilde t-\tref)) 
	+ \frac{M}{p+1}, 
\end{aligned}
\]
where the right-hand side is finite 
by \eqref{eq:bddu} for $v$ 
and is independent of $t_i'$. 
By letting $i\to\infty$, we see that for $\tilde t>T$, 
\[
	\int_{\tref}^T \int_{B_1(0)} 
	\left| (\tilde t-t) v_t - \frac{x}{2} \cdot \nabla v
	- \frac{v}{p-1} \right|^2  dxdt 
	<\infty. 
\]
Applying this estimate with $\tilde t=T+1, T+2$ and using 
\[
	v_t(x,t) 
	= \left((T+2-t)v_t-\frac{x}{2}\cdot\nabla v-\frac{v}{p-1}\right) 
	- \left((T+1-t)v_t-\frac{x}{2}\cdot\nabla v-\frac{v}{p-1}\right), 
\]
we obtain the desired local dissipation \eqref{eq:locdiss6}.

Since the arguments 
in Subsections \ref{sec:flow6} and \ref{sec:exatom6} are local, 
they still apply with the global dissipation \eqref{eq:contraassum6} 
replaced by the local dissipation \eqref{eq:locdiss6}. 
Indeed, the dissipation integrals can be restricted to $B_1(0)$
and hence to $B_{1/\lambda_k}(0)$ after rescaling by $\lambda_k$, since $H_\lambda$ vanishes outside $B_1(0)$ and \eqref{eq:radiisup6} gives
$\sup_{s_*\leq s\leq s_{e,k}}2\lambda_k r_c(s)\to 0$ 
as $k\to\infty$ for each fixed $K$. 
In particular, we can show that 
$\kappa=0$ and $\Lambda=0$. 
On the other hand, the same argument 
as above yields \eqref{eq:epsreg6} for $v$. 
Then by letting $\ell\to0$ in \eqref{eq:epsreg6} 
along the subsequence in Proposition \ref{pro:tflow}, 
we obtain $\eps_1\leq 0$, a contradiction. 
Hence critical norm blow-up follows.
The proof is complete.
\end{proof}

\section*{Acknowledgments}
H. Miura is supported in part by JSPS KAKENHI (No.~JP23K20803). 
J. Takahashi is supported in part by JSPS KAKENHI 
(No.~JP22H01131, No.~JP22KK0035 and No.~JP23K12998). 
Y. Zhou is supported in part 
by the Fundamental Research Funds 
for the Central Universities 
and by the National Natural Science Foundation 
of China (No.~12671247 and No.~12631008).

\section*{AI usage disclosure}
An LLM generated the first version of the proof. 
We subsequently prompted LLMs to explore shorter routes. 
Once we got a short and accessible route by LLMs, 
we manually wrote out the entire manuscript. 
Then, we revised the manuscript 
with the help of LLMs. 
The authors take full responsibility for the final manuscript.

\end{document}